\documentclass[a4paper,reqno,12pt,oneside]{amsart}
\usepackage{amsmath,amssymb,amsfonts,amsthm,mathtools,array}
\usepackage{geometry}
\usepackage[numbers,sort&compress]{natbib}
\usepackage{xurl}
\usepackage[hidelinks]{hyperref}
\hypersetup{
  pdftitle={Segregated bubbling and multiplicity for a critical Lotka--Volterra system in dimension three},
  pdfauthor={Qing Guo},
  pdfsubject={Critical elliptic systems in dimension three},
  pdfkeywords={Critical Lotka--Volterra system, segregated bubbling solutions, multiplicity, Brezis--Nirenberg problem, Robin function, Lyapunov--Schmidt reduction}
}
\allowdisplaybreaks[4]
\numberwithin{equation}{section}

\newcommand{\dd}{\,d}
\newcommand{\dist}{\operatorname{dist}}

\newtheorem{Thm}{Theorem}[section]
\newtheorem{Prop}[Thm]{Proposition}
\newtheorem{Lem}[Thm]{Lemma}
\newtheorem{Cor}[Thm]{Corollary}
\theoremstyle{definition}
\newtheorem{Ass}[Thm]{Assumption}
\newtheorem{Rem}[Thm]{Remark}

\title[Segregated bubbling and multiplicity]
{Segregated bubbling and multiplicity for a critical Lotka--Volterra system in~dimension~three}

\author{Qing Guo, Wenjing Li, Shiyang Song}
\address{College of Science, Minzu University of China, Beijing 100081, China}
\email{guoqing0117@163.com}
\thanks{Corresponding author: Qing Guo.}


\date{}

\begin{document}

\begin{abstract}
      We study the critical Lotka--Volterra system
      \[
       -\Delta w_{i} - \varepsilon w_{i}
       = \mu_{i}w_{i}^{5} + \beta w_{1}w_{2}
       \quad\text{in }\Omega, \qquad
       w_{i} = 0 \quad\text{on }\partial\Omega, \qquad i = 1, 2,
      \]
      where \(\Omega \subset \mathbb{R}^{3}\) is a smooth bounded connected domain
      and \(\mu_{i} > 0\). Suppose that for some
      \(0 < \varepsilon_{0} < \lambda_{1}(\Omega)\) the Robin function of
      \(-\Delta - \varepsilon_{0}\) vanishes at two distinct nondegenerate
      critical points \(\bar\xi_{1}, \bar\xi_{2}\).
      As \(t = |\varepsilon - \varepsilon_{0}| \to 0\), we construct
      positive solutions for which \(w_{i}\) concentrates at \(\bar\xi_{i}\).
      
      Although the peaks stay apart, the equation for the width \(\rho_{i}\)
      of the \(i\)-th peak contains an interaction term of order
      \(|\beta|\sqrt{\rho_{3-i}}\). We compare it with the Robin function
      at the peak center, of order \(t\), and a term linear in \(\rho_{i}\).
      For fixed \(\beta \neq 0\) and \(\beta(\varepsilon - \varepsilon_{0}) < 0\),
      we obtain \(\rho_{i} \sim C_{i}(t/|\beta|)^{2}\) with \(C_{i} > 0\).
      
      When \(\beta = \gamma\sqrt{t}\) with fixed \(\gamma \neq 0\) and
      both widths are of order \(t\), all three terms contribute at leading
      order. We use topological degree to construct solutions with different
      pairs of widths for the same parameters and concentration points.
      For \(\varepsilon = \varepsilon_{0} - t\) and \(\gamma\) above a positive
      threshold, we obtain at least two solutions.
      For \(\varepsilon = \varepsilon_{0} + t\), assume also that
      \(\mu_{1} = \mu_{2}\), \(\Omega = -\Omega\) and \(\bar\xi_{2} = -\bar\xi_{1}\).
      Then for \(\gamma\) in a suitable bounded open interval of negative
      values, we obtain at least three solutions. One satisfies
      \(w_{2}(x) = w_{1}(-x)\) and \(\rho_{1} = \rho_{2}\).
      The other two satisfy \(\rho_{1} < \rho_{2}\) and \(\rho_{1} > \rho_{2}\),
      respectively.
      \end{abstract}
\maketitle

\section{Introduction and main results}\label{sec:intro}

Let \(\Omega \subset \mathbb{R}^{3}\) be a smooth bounded connected domain.  We consider
\begin{equation}\label{eq:LV-original}
\begin{cases}
-\Delta w_{1} - \varepsilon w_{1} = \mu_{1}w_{1}^{5} + \beta w_{1}w_{2},
   \quad w_{1} > 0,&\text{in }\Omega, \\
-\Delta w_{2} - \varepsilon w_{2} = \mu_{2}w_{2}^{5} + \beta w_{1}w_{2},
   \quad w_{2} > 0,&\text{in }\Omega, \\
w_{1} = w_{2} = 0,&\text{on }\partial\Omega,
\end{cases}
\end{equation}
where \(\mu_{1}, \mu_{2} > 0\), \(\beta \in \mathbb{R}\) and
\(0 < \varepsilon < \lambda_{1}(\Omega)\). Here \(\lambda_{1}(\Omega)\) is the first
Dirichlet eigenvalue of \(-\Delta\). We seek solutions in \(H_{0}^{1}(\Omega)^{2}\) for which
\(w_{1}\) and \(w_{2}\) concentrate at distinct interior points as
\(\varepsilon\) tends to some \(\varepsilon_{0} \in (0, \lambda_{1}(\Omega))\).
We call these solutions segregated.

When \(\beta = 0\), the rescaling \(u = \mu_{i}^{1/4}w_{i}\)
reduces each equation to the Brezis--Nirenberg problem
\[
 -\Delta u - \varepsilon u = u^{5}, \qquad u \in H^{1}_{0}(\Omega), \quad u > 0.
\]
For the existence theory see H.~Brezis and L.~Nirenberg
\cite{BrezisNirenberg83}. Here we are concerned with solutions
whose maxima tend to infinity. M.~Struwe \cite{Struwe84} described
the loss of compactness for bounded Palais--Smale sequences.
The location of the peaks is related to the regular part of
the Green function, as in the work of H.~Brezis and L.~A.~Peletier
\cite{BrezisPeletier89}, O.~Rey \cite{Rey89,Rey90} and Z.-C.~Han
\cite{Han91}. In dimensions \(N \geq 5\), M.~Musso and A.~Pistoia
\cite{MussoPistoia02} used conditions on the Green and Robin
functions to construct several peaks as \(\varepsilon \to 0\).

In dimension three the limiting value of \(\varepsilon\) can be
positive. O.~Druet \cite{Druet02} related the threshold for
scalar minimizers to the Robin function. For the asymptotics
of almost minimizers and of blowing-up solutions we refer to
R.~L.~Frank, T.~K\"onig and H.~Kova\v{r}\'ik
\cite{FrankKonigKovarik21,FrankKonigKovarik24}, and for several
bubbles to T.~K\"onig and P.~Laurain \cite{KonigLaurain25}.
Our starting point is the single peak constructed by M.~del Pino,
J.~Dolbeault and M.~Musso \cite{DelPinoDolbeaultMusso04} at a
nondegenerate critical point where the Robin function vanishes.

The interaction of two peaks depends on whether they belong to the
same component. For the scalar equation, M.~Musso and D.~Salazar \cite{MussoSalazar18}
constructed multiple peaks under a degeneracy condition on a matrix
with Robin values on the diagonal and Green values off the diagonal. In \eqref{eq:LV-original}
we put one peak in each component. The peaks then interact through
\(\beta w_{1}w_{2}\), and we can vary \(\beta\) independently of
\(\varepsilon\).

For cubic Schr\"odinger systems, E.~N.~Dancer, J.~Wei and T.~Weth
\cite{DancerWeiWeth10} studied bounds and multiplicity in dimensions
at most three. The segregated limits studied by B.~Noris,
H.~Tavares, S.~Terracini and G.~Verzini
\cite{NorisTavaresTerraciniVerzini10} arise as competition becomes
strong while solutions remain bounded. In our problem both
components blow up while \(\beta\) remains bounded.

A closer comparison is with critical systems in which the two
components concentrate at distinct points. A.~Pistoia and H.~Tavares
\cite{PistoiaTavares17} obtained such solutions in dimension four
for cubic coupling, including fixed competitive couplings.
A.~Pistoia and N.~Soave \cite{PistoiaSoave18} treated domains with
shrinking holes in dimensions three and four. In dimension three
their construction allows arbitrary fixed couplings and the holes
determine the concentration points. We keep \(\Omega\) fixed.

For Lotka--Volterra interactions, S.~Caputo and G.~Vaira
\cite{CaputoVaira26} studied partial concentration in a semiclassical
system. In the critical case Q.~Guo, A.~Pistoia and S.~Wen
\cite{GuoPistoiaWen26} constructed segregated solutions in dimensions
\(N \geq 4\) with \(\beta \to 0\).

For \eqref{eq:LV-original} the two concentration points stay apart,
but the term \(\beta w_{1}w_{2}\) can still be of the same order as
the scalar terms in the equations for the widths. We ask how this
interaction affects the existence and number of solutions.
For fixed \(\beta \neq 0\), on which side of \(\varepsilon_{0}\)
can we construct segregated solutions? When \(\beta \to 0\), can we
obtain different pairs of peak widths for the same
\((\varepsilon, \beta)\) and the same two concentration points?

\subsection{The concentration points}\label{sec:N3-limiting-geometry}

For \(0 \leq \varepsilon < \lambda_{1}(\Omega)\), let \(G_{\varepsilon}\) be the Dirichlet Green
function of \(-\Delta - \varepsilon\), normalized by
\[
 G_{\varepsilon}(x, y) = \frac{1}{4\pi|x - y|} - H_{\varepsilon}(x, y),
 \qquad g_{\varepsilon}(x) = H_{\varepsilon}(x, x).
\]
In the scalar construction of \cite{DelPinoDolbeaultMusso04},
a peak forms near a nondegenerate critical point where
\(g_{\varepsilon_{0}}\) vanishes. The two
equations in \eqref{eq:LV-original} have the same \(\varepsilon\).
We impose the scalar condition at two points for the same
\(\varepsilon_{0}\).

\begin{Ass}\label{def:N3-data}
For some \(0 < \varepsilon_{0} < \lambda_{1}(\Omega)\) there are
distinct points \(\bar\xi_{1}, \bar\xi_{2} \in \Omega\) such that, for \(i = 1, 2\),
\begin{equation}\label{eq:N3-scalar-data}
 g_{\varepsilon_{0}}(\bar\xi_{i}) = 0,
 \qquad \nabla g_{\varepsilon_{0}}(\bar\xi_{i}) = 0,
 \qquad \det D^{2}g_{\varepsilon_{0}}(\bar\xi_{i}) \neq 0.
\end{equation}
\end{Ass}

The invertible Hessians will determine the displacements of the
centers. To distinguish the two sides of \(\varepsilon_{0}\), we use
the sign of the derivative of the Robin function,
\begin{equation}\label{eq:N3-transversality}
 \kappa_{i} = \left.\partial_{\varepsilon} g_{\varepsilon}(\bar\xi_{i})
 \right|_{\varepsilon = \varepsilon_{0}}
 = -\int_{\Omega}G_{\varepsilon_{0}}(\bar\xi_{i}, z)^{2}\dd z < 0.
\end{equation}
Thus \(g_{\varepsilon}(\bar\xi_{i})\) is positive just below
\(\varepsilon_{0}\) and negative just above it.

To arrange that the two critical values vanish at the same
\(\varepsilon_{0}\),
we join two equal balls by a thin tube. Symmetry ensures that the
Robin function takes the same value at the two critical points.

\begin{Prop}\label{prop:N3-dumbbell-example}
Let \(R > 0\) and \(L > R\).  There exist \(\tau_{0} > 0\) and a family of smooth
connected domains \(\Omega_{\tau}\), \(0 < \tau < \tau_{0}\), obtained by joining the
two balls \(B_{R}(Le_{1})\) and \(B_{R}(-Le_{1})\) by a smooth tube of radius
\(\tau\), such that \(\Omega_{\tau} = -\Omega_{\tau}\) and
there are points \(\xi_{\tau,+}\), \(\xi_{\tau,-}\) and a number
\(0 < \varepsilon_{0, \tau} < \lambda_{1}(\Omega_{\tau})\)
satisfying \eqref{eq:N3-scalar-data} on \(\Omega_{\tau}\) with
\[
 (\bar\xi_{1}, \bar\xi_{2}, \varepsilon_{0})
 = (\xi_{\tau,+}, \xi_{\tau,-}, \varepsilon_{0, \tau}).
\]
As the neck shrinks,
\[
 \xi_{\tau, \pm} \longrightarrow  \pm Le_{1},
 \qquad
 \varepsilon_{0, \tau} \longrightarrow \frac{\pi^{2}}{4R^{2}}
 \quad\text{as }\tau\downarrow0,
\]
and \(\xi_{\tau,-} = -\xi_{\tau,+}\). Thus one may fix any sufficiently thin
member of this family before taking the concentration limit.
\end{Prop}

\subsection{How the coupling affects the peak widths}\label{sec:N3-notation}

Fix the points and parameter of Assumption~\ref{def:N3-data}.
To specify the width and center of each peak we use the Talenti
bubble \cite{Talenti76} of width \(\rho > 0\) and center \(\xi \in \Omega\),
\begin{equation}\label{eq:N3-bubble-definition}
\begin{aligned}
 W_{\rho, \xi}(x)
 &= \alpha_{3}\frac{\rho^{1/2}}
 {(\rho^{2} + |x - \xi|^{2})^{1/2}}
 = \rho^{-1/2}U\left(\frac{x - \xi}{\rho}\right), \\
 U(z)&= \alpha_{3}(1 + |z|^{2})^{-1/2},
 \qquad \alpha_{3} = 3^{1/4}.
\end{aligned}
\end{equation}
It satisfies \(-\Delta W_{\rho, \xi} = W_{\rho, \xi}^{5}\) in
\(\mathbb{R}^{3}\). Its Dirichlet projection solves
\begin{equation}\label{eq:N3-Peps-def}
(-\Delta - \varepsilon)P_{\varepsilon} W_{\rho, \xi} = W_{\rho, \xi}^{5}
\quad\text{in }\Omega,
\qquad P_{\varepsilon} W_{\rho, \xi} = 0\quad\text{on }\partial\Omega.
\end{equation}

We seek solutions of the form
\[
 w_{i} = \mu_{i}^{-1/4}P_{\varepsilon} W_{\rho_{i}, \xi_{i}} + \phi_{i},
 \qquad \phi = (\phi_{1}, \phi_{2}) \in H_{0}^{1}(\Omega)^{2}.
\]
To compare the widths as \(\varepsilon \to \varepsilon_{0}\)
from either side, we set, for \(\varepsilon \neq \varepsilon_{0}\),
\begin{equation}\label{eq:N3-external-parameters}
 \sigma = \varepsilon - \varepsilon_{0}, \qquad
 t = |\sigma|, \qquad s = \operatorname{sgn}\sigma, \qquad
 \gamma = \frac{\beta}{\sqrt{t}}, \qquad h = |\gamma|.
\end{equation}
Here \(i = 1, 2\) indexes the components, \(l = 3 - i\) denotes the other
component, and \(j = 1, 2, 3\) indexes spatial coordinates.

We look for \(\rho_{i} \to 0\) and \(\xi_{i} = \bar\xi_{i} + O(t)\).
At such centers \eqref{eq:N3-scalar-data} and
\eqref{eq:N3-transversality} give
\[
 g_{\varepsilon}(\xi_{i}) = \kappa_{i}\sigma + O(t^{2}),
 \qquad \kappa_{i} < 0.
\]
To obtain the equation for \(\rho_{i}\), we test the \(i\)-th equation
against \(\rho_{i}\partial_{\rho_{i}}P_{\varepsilon}W_{\rho_{i}, \xi_{i}}\)
and divide by \(\rho_{i}\) and a fixed positive constant.
For \(\beta = 0\) the first two terms are \(a_{i}g_{\varepsilon}(\xi_{i})\) and
\(a_{i}\varepsilon\rho_{i}/4\), where we put
\begin{equation}\label{eq:N3-bi-definition}
 a_{i} = \frac{512}{15}\mu_{i}^{-1/4} > 0,
 \qquad b_{i} = \frac{\varepsilon_{0}a_{i}}{4} > 0.
\end{equation}
Their sum vanishes to first order for
\(\sigma > 0\) and \(\rho_{i} \sim -a_{i}\kappa_{i}t/b_{i}\).

For \(\beta \neq 0\), the same test pairs the product \(w_{1}w_{2}\)
with the scale derivative of the \(i\)-th projected bubble.
On compact subsets of \(\Omega \setminus \{\bar\xi_{1}, \bar\xi_{2}\}\), the
leading terms are
\[
 P_{\varepsilon}W_{\rho_{i}, \xi_{i}}
 \sim 4\pi\alpha_{3}\sqrt{\rho_{i}}\,G_{\varepsilon}(x, \xi_{i}),
 \qquad
 \rho_{i}\partial_{\rho_{i}}P_{\varepsilon}W_{\rho_{i}, \xi_{i}}
 \sim 2\pi\alpha_{3}\sqrt{\rho_{i}}\,G_{\varepsilon}(x, \xi_{i}).
\]
Thus \(G_{\varepsilon}(x, \xi_{i})\) occurs once from \(w_{i}\) and
once from the test function. The resulting integral is
\begin{equation}\label{eq:N3-K-definition}
 \mathcal{K}_{\varepsilon}(a, b)
 = \int_{\Omega} G_{\varepsilon}(x, a)^{2}G_{\varepsilon}(x, b)\,dx,
\end{equation}
for \(a \neq b\) in \(\Omega\). With the normalization
\begin{equation}\label{eq:N3-interaction-data}
 J_{\varepsilon}(a, b) =
 \frac{2048\pi3^{1/4}}{15(\mu_{1}\mu_{2})^{1/4}}
       \mathcal{K}_{\varepsilon}(a, b),
\end{equation}
this contribution to leading order is
\(-\beta\sqrt{\rho_{l}}J_{\varepsilon}(\xi_{i}, \xi_{l})\).
The equation for the displacement of \(\xi_{i}\) involves the
derivative of \(J_{\varepsilon}\) in its first argument. Set
\begin{equation}\label{eq:N3-transition-data}
 A_{i} = -a_{i}\kappa_{i} > 0, \qquad
 j_{i} = J_{\varepsilon_{0}}(\bar\xi_{i}, \bar\xi_{l}) > 0, \qquad
 q_{i} = \nabla_{a}J_{\varepsilon_{0}}(\bar\xi_{i}, \bar\xi_{l}) \in \mathbb{R}^{3}.
\end{equation}
Thus \(j_{1}\) and \(j_{2}\) need not be equal even though
\(G_{\varepsilon}(x, y) = G_{\varepsilon}(y, x)\).

For the solutions we construct, these three contributions give
the following equations for the widths,
\[
 b_{i}\rho_{i} - \beta j_{i}\sqrt{\rho_{l}} = s A_{i}t + o(t),
 \qquad i = 1, 2, \quad l = 3 - i.
\]
For fixed \(\beta \neq 0\), balancing \(-\beta j_{i}\sqrt{\rho_{l}}\)
with \(sA_{i}t\) requires \(s\beta < 0\). This gives \(\rho_{l}\) of order
\((t/|\beta|)^{2}\) for both peaks, so \(b_{i}\rho_{i} = o(t)\).
For \(\beta = \gamma\sqrt{t}\) and both widths of order \(t\),
we must retain \(b_{i}\rho_{i}\). Whether more than one
pair of widths is possible now depends on \(\gamma\).

Accordingly, for the two ranges of \(\beta\) we use the variables
\begin{equation}\label{eq:N3-scale-coordinates}
 \ell_{i} = \sqrt{\frac{\rho_{i}}{t}}, \qquad
 \widehat\ell_{i} = \frac{|\beta|\sqrt{\rho_{i}}}{t} = h\ell_{i}
 \quad(\beta \neq 0).
\end{equation}
We use \(\ell_{i}\) for bounded \(h\) and \(\widehat\ell_{i}\)
for large \(h\). In both cases we write
\begin{equation}\label{eq:N3-center-coordinate}
 \eta_{i} = \frac{\xi_{i} - \bar\xi_{i}}{\sigma} \in \mathbb{R}^{3},
 \qquad \xi_{i} = \bar\xi_{i} + \sigma\eta_{i}.
\end{equation}
For the center equations we also need
\[
 H_{i} = D^{2}g_{\varepsilon_{0}}(\bar\xi_{i}), \qquad
 c_{i} = \left.\partial_{\varepsilon}\nabla g_{\varepsilon}(\bar\xi_{i})
 \right|_{\varepsilon = \varepsilon_{0}}.
\]
The two sets of parameters are denoted by
\begin{equation}\label{eq:N3-parameter-vectors}
 p = (\ell_{1}, \ell_{2}, \eta_{1}, \eta_{2}), \qquad
 \widehat{p} = (\widehat\ell_{1}, \widehat\ell_{2}, \eta_{1}, \eta_{2})
 \in (0, \infty)^{2} \times \mathbb{R}^{6}.
\end{equation}

\subsection{Main results}\label{sec:N3-main-results}

We first consider multiplicity when \(\beta\) is of order \(\sqrt{t}\) or smaller.
Fix \(s \in \{-1, 1\}\) and let
\(\varepsilon = \varepsilon_{0} + st\), \(\beta = \gamma\sqrt{t}\).
Substituting \(\rho_{i} = t\ell_{i}^{2}\) in the preceding balance
and dividing by \(t\), we obtain the limiting equations
\(\mathcal{G}_{s, \gamma}(\ell_{1}, \ell_{2}) = 0\), where
\begin{equation}\label{eq:N3-transition-scale-map}
 \mathcal{G}_{s, \gamma}(\ell_{1}, \ell_{2}) =
 \begin{pmatrix}
 b_{1}\ell_{1}^{2} - \gamma j_{1}\ell_{2} - sA_{1}\\
 b_{2}\ell_{2}^{2} - \gamma j_{2}\ell_{1} - sA_{2}
 \end{pmatrix}.
\end{equation}
Including the equations for the centers gives
\(\mathcal{F}_{s, \gamma}(p) = 0\), where
\begin{equation}\label{eq:N3-transition-map}
 \mathcal{F}_{s, \gamma}(p) =
 \begin{pmatrix}
 \mathcal{G}_{s, \gamma}(\ell_{1}, \ell_{2})\\
 s a_{1}(H_{1}\eta_{1} + c_{1}) - \gamma\ell_{2}q_{1}\\
 s a_{2}(H_{2}\eta_{2} + c_{2}) - \gamma\ell_{1}q_{2}
 \end{pmatrix}.
\end{equation}
Given \(\ell_{1}, \ell_{2}\), the last two equations determine
\(\eta_{1}, \eta_{2}\) since \(H_{1}\) and \(H_{2}\) are invertible.
The first two equations are independent of the centers. Thus
the derivative of \(\mathcal{F}_{s, \gamma}\) is block triangular,
and to apply the degree argument we need only check
nondegeneracy of the zeros of \(\mathcal{G}_{s, \gamma}\).

\begin{Prop}\label{prop:N3-transition-classification}
Let \(\bar\xi_{1}, \bar\xi_{2}, \varepsilon_{0}\) be as in Assumption~\ref{def:N3-data}. There exist \(\gamma_{0} > 0\)
and \(\gamma_{*} > 0\) such that the following hold.

\noindent\textup{(i)} For \(s = 1\), there is a \(C^{1}\) branch
\[
 p_{+} \colon (-\gamma_{0}, \infty)
 \longrightarrow (0, \infty)^{2} \times \mathbb{R}^{6}
\]
of nondegenerate zeros of \(\mathcal{F}_{1, \gamma}\). For every
\(\gamma \geq 0\), the first two entries of \(p_{+}(\gamma)\) give the
unique positive zero of \(\mathcal{G}_{1, \gamma}\). In particular,
\begin{equation}\label{eq:N3-scalar-zero}
 p_{+}(0) =
 \left(\sqrt{\frac{A_{1}}{b_{1}}}, \sqrt{\frac{A_{2}}{b_{2}}},
       -H_{1}^{-1}c_{1}, -H_{2}^{-1}c_{2}\right).
\end{equation}

\noindent\textup{(ii)} For \(s = -1\), the map \(\mathcal{G}_{-1, \gamma}\)
has no positive zero for \(\gamma < \gamma_{*}\), one degenerate
positive zero for \(\gamma = \gamma_{*}\), and exactly two nondegenerate
positive zeros for \(\gamma > \gamma_{*}\). The latter give two
\(C^{1}\) branches of nondegenerate zeros of \(\mathcal{F}_{-1, \gamma}\),
\[
 p_{-}^{(m)} \colon (\gamma_{*}, \infty)
 \longrightarrow (0, \infty)^{2} \times \mathbb{R}^{6},
 \qquad m = 1, 2.
\]

For either sign of \(s\), each positive zero of \(\mathcal{G}_{s, \gamma}\)
determines the displacements uniquely by
\begin{equation}\label{eq:N3-transition-position-explicit}
 \eta_{i} = -H_{i}^{-1}c_{i}
 + \frac{\gamma\ell_{3 - i}}{s a_{i}}H_{i}^{-1}q_{i}, \qquad i = 1, 2.
\end{equation}
The corresponding zero of \(\mathcal{F}_{s, \gamma}\) is nondegenerate
if and only if
\begin{equation}\label{eq:N3-transition-determinant}
 4b_{1}b_{2}\ell_{1}\ell_{2} - \gamma^{2}j_{1}j_{2} \neq 0.
\end{equation}
\end{Prop}

Fix \(s\) and \(\gamma\). For all sufficiently small \(t > 0\), a degree
argument gives a positive solution of \eqref{eq:LV-original}
near each nondegenerate zero on the branches above. The rescaled
parameters of the solution converge to that zero. For \(s = -1\) and
\(\gamma > \gamma_{*}\), the two zeros give distinct solutions
because they have different values of \(\ell_{1}\) and
\[
 \sqrt{t}\,\|w_{1}\|_{\infty}
 = 3^{1/4}\mu_{1}^{-1/4}/\ell_{1} + o(1).
\]

\begin{Thm}\label{thm:N3-transition}
Let \(\bar\xi_{1}, \bar\xi_{2}, \varepsilon_{0}\) be as in Assumption~\ref{def:N3-data}. Let \(\beta = \gamma\sqrt{t}\).

\noindent\textup{(i)} Let \(I_{+} \Subset (-\gamma_{0}, \infty)\) be a
compact interval. There exists \(t_{I_{+}} \in
(0, \lambda_{1}(\Omega) - \varepsilon_{0})\) such that for every
\(\gamma \in I_{+}\) and \(0 < t < t_{I_{+}}\), problem
\eqref{eq:LV-original} with \(\varepsilon = \varepsilon_{0} + t\)
has a positive solution \(w_{t, \gamma}\) with
\[
 \rho_{i} = t\ell_{i}^{2}, \qquad
 \xi_{i} = \bar\xi_{i} + t\eta_{i}.
\]
Its parameters \(p_{t, \gamma} = (\ell_{1}, \ell_{2}, \eta_{1}, \eta_{2})\)
and correction \(\phi_{t, \gamma}\) satisfy
\begin{equation}\label{eq:N3-upper-uniform-selection}
 \lim_{t\downarrow 0}\sup_{\gamma \in I_{+}}
 \left(
 |p_{t, \gamma} - p_{+}(\gamma)|
 + \|\phi_{t, \gamma}\|_{H^{1}_{0}(\Omega)^{2}}
 \right) = 0.
\end{equation}

\noindent\textup{(ii)} Let \(I_{-} \Subset (\gamma_{*}, \infty)\) be a
compact interval. There exists \(t_{I_{-}} \in (0, \varepsilon_{0})\)
such that for every \(\gamma \in I_{-}\) and \(0 < t < t_{I_{-}}\),
problem \eqref{eq:LV-original} with \(\varepsilon = \varepsilon_{0} - t\)
has at least two distinct positive solutions \(w_{t, \gamma}^{(m)}\),
\(m = 1, 2\), with
\[
 \rho_{i}^{(m)} = t\bigl(\ell_{i}^{(m)}\bigr)^{2}, \qquad
 \xi_{i}^{(m)} = \bar\xi_{i} - t\eta_{i}^{(m)}.
\]
For each \(m\), the parameters
\(p_{t, \gamma}^{(m)}
 = (\ell_{1}^{(m)}, \ell_{2}^{(m)}, \eta_{1}^{(m)}, \eta_{2}^{(m)})\)
and correction \(\phi_{t, \gamma}^{(m)}\) satisfy
\begin{equation}\label{eq:N3-lower-uniform-selection}
 \lim_{t\downarrow 0}\sup_{\gamma \in I_{-}}
 \left(
 |p_{t, \gamma}^{(m)} - p_{-}^{(m)}(\gamma)|
 + \|\phi_{t, \gamma}^{(m)}\|_{H^{1}_{0}(\Omega)^{2}}
 \right) = 0, \qquad m = 1, 2.
\end{equation}
\end{Thm}

To see what happens for weaker coupling, choose \(I_{+}\) in
Theorem~\ref{thm:N3-transition}\textup{(i)} with zero in its interior.
If \(\beta(t) = o(\sqrt{t})\), then \(\gamma(t) = \beta(t)/\sqrt{t}\)
tends to zero and lies in \(I_{+}\) for small \(t\). The uniform limit
\eqref{eq:N3-upper-uniform-selection} and continuity of \(p_{+}\)
give \(p_{t, \gamma(t)} \to p_{+}(0)\). Hence the widths and centers
have the same first-order expansions as for \(\beta = 0\).

\begin{Cor}\label{cor:N3-perturbative}
Let \(\bar\xi_{1}, \bar\xi_{2}, \varepsilon_{0}\) be as in Assumption~\ref{def:N3-data}. Let
\(\varepsilon = \varepsilon_{0} + t\).

\noindent\textup{(i)} Suppose the prescribed coupling \(\beta(t)\)
satisfies
\begin{equation}\label{eq:N3-perturbative-beta}
 \lim_{t\downarrow 0}\frac{\beta(t)}{\sqrt{t}} = 0.
\end{equation}
There exists \(t_{\beta} > 0\) such that for \(0 < t < t_{\beta}\),
problem \eqref{eq:LV-original} has a positive solution with
\begin{equation}\label{eq:N3-perturbative-asymptotics}
 \rho_{i} = t\frac{A_{i}}{b_{i}} + o(t), \qquad
 \xi_{i} = \bar\xi_{i} - tH_{i}^{-1}c_{i} + o(t).
\end{equation}

\noindent\textup{(ii)} More generally, let \(\omega \colon (0, 1)
\to (0, \infty)\) satisfy \(\omega(t) \to 0\) as \(t \downarrow 0\).
There is \(t_{\omega} > 0\) such that for \(0 < t < t_{\omega}\)
and \(|\beta| \leq \omega(t)\sqrt{t}\) we can choose positive solutions
of \eqref{eq:LV-original} for which \eqref{eq:N3-perturbative-asymptotics}
holds uniformly, that is,
\[
 \lim_{t\downarrow 0}
 \sup_{|\beta| \leq \omega(t)\sqrt{t}}
 \max_{i = 1, 2}
 \left(
 \left|\frac{\rho_{i}}{t} - \frac{A_{i}}{b_{i}}\right|
 + \left|\frac{\xi_{i} - \bar\xi_{i}}{t} + H_{i}^{-1}c_{i}\right|
 \right) = 0.
\]
\end{Cor}

We next keep \(\varepsilon = \varepsilon_{0} + t\) and take
\(\beta = -h\sqrt{t}\) with \(h > 0\). Theorem~\ref{thm:N3-transition}\textup{(i)}
gives a solution for small \(h\). Under the additional assumptions
\(\mu_{1} = \mu_{2}\), \(\Omega = -\Omega\) and
\(\bar\xi_{2} = -\bar\xi_{1}\), the transformation
\[
 (w_{1}(x), w_{2}(x)) \longmapsto (w_{2}(-x), w_{1}(-x))
\]
preserves \eqref{eq:LV-original} and exchanges the two peak widths.
For every fixed \(h > 0\) we construct a solution invariant under
this transformation. For \(h\) in a certain interval we also obtain
two solutions with unequal widths, one from the other by this symmetry.

\begin{Thm}\label{thm:N3-symmetric-competition}
Let \(\bar\xi_{1}, \bar\xi_{2}, \varepsilon_{0}\) be as in Assumption~\ref{def:N3-data}. Suppose that \(\mu_{1} = \mu_{2}\),
\(\Omega = -\Omega\) and \(\bar\xi_{2} = -\bar\xi_{1}\).
Then \(A_{1} = A_{2} =: A\), \(b_{1} = b_{2} =: b\) and
\(j_{1} = j_{2} =: j\). Let
\(\varepsilon = \varepsilon_{0} + t\) and \(\beta = -h\sqrt{t}\)
with \(h \geq 0\). The limiting equations for the scales are
\[
 b\ell_{1}^{2} + hj\ell_{2} = A, \qquad
 b\ell_{2}^{2} + hj\ell_{1} = A.
\]
For equal scales they reduce to \(b\ell^{2} + hj\ell = A\).
Denote the unique positive root by \(\ell_{0}(h)\) and define
\(h_{0}, h_{1}\) by
\begin{equation}\label{eq:N3-symmetric-root}
 \ell_{0}(h) = \frac{\sqrt{h^{2}j^{2} + 4Ab} - hj}{2b},
 \qquad h_{0} = \frac{\sqrt{Ab}}{j},
 \qquad h_{1} = \frac{2\sqrt{Ab}}{\sqrt{3}\,j}.
\end{equation}

\noindent\textup{(i)} For every compact interval \(I \subset [0, \infty)\)
there is \(t_{I} > 0\) such that, for each \(h \in I\) and
\(0 < t < t_{I}\), problem \eqref{eq:LV-original} has a positive solution
satisfying \(w_{2}(x) = w_{1}(-x)\) and
\[
 \rho_{1} = \rho_{2} = t\ell_{0}(h)^{2} + o_{I}(t), \qquad
 \xi_{2} = -\xi_{1}.
\]
The centers of this solution satisfy
\[
 \xi_{i} = \bar\xi_{i}
 - tH_{i}^{-1}\left(c_{i} + \frac{h\ell_{0}(h)}{a_{i}}q_{i}\right)
 + o_{I}(t).
\]

\noindent\textup{(ii)} For every compact interval
\(I \Subset (h_{0}, h_{1})\), we can choose \(t_{I} > 0\) so that
for each \(h \in I\) and \(0 < t < t_{I}\) there are at least three
distinct positive solutions of \eqref{eq:LV-original}, counted as
ordered pairs \((w_{1}, w_{2})\). Besides the solution in \textup{(i)},
two solutions have unequal widths with the respective expansions
\begin{equation}\label{eq:N3-asymmetric-scales}
 \begin{aligned}
 (\rho_{1}, \rho_{2}) &= t\bigl(\ell_{+}(h)^{2}, \ell_{-}(h)^{2}\bigr) + o_{I}(t), \\
 (\rho_{1}, \rho_{2}) &= t\bigl(\ell_{-}(h)^{2}, \ell_{+}(h)^{2}\bigr) + o_{I}(t),
 \end{aligned}
\end{equation}
where
\begin{equation}\label{eq:N3-asymmetric-roots}
 \ell_{\pm}(h) = \frac{hj \pm \sqrt{4Ab - 3h^{2}j^{2}}}{2b}.
\end{equation}
For each of these two solutions, the corresponding ordering
in \eqref{eq:N3-asymmetric-scales} determines the displacements by
\[
 \xi_{i} = \bar\xi_{i} - tH_{i}^{-1}
 \left(c_{i} + \frac{h}{a_{i}}\sqrt{\frac{\rho_{3 - i}}{t}}\,q_{i}\right)
 +o_{I}(t).
\]

At \(h = h_{0}\) and \(h = h_{1}\), \textup{(i)} still gives the
symmetric solution. For each solution in \textup{(i)} and
\textup{(ii)}, the correction
\(\phi = (\phi_{1}, \phi_{2})\) satisfies
\[
 \lim_{t\downarrow 0}\sup_{h \in I}\|\phi\|_{H_{0}^{1}(\Omega)^{2}} = 0,
 \qquad \phi_{i} = w_{i} - \mu_{i}^{-1/4}P_{\varepsilon}W_{\rho_{i}, \xi_{i}}.
\]
\end{Thm}

For example, fix a symmetric dumbbell domain \(\Omega_{\tau}\)
from Proposition~\ref{prop:N3-dumbbell-example} with sufficiently
small neck radius \(\tau\). If \(\mu_{1} = \mu_{2}\), then for
\(\varepsilon = \varepsilon_{0, \tau} + t\) and \(\beta = -h\sqrt{t}\),
Theorem~\ref{thm:N3-symmetric-competition}\textup{(ii)} gives at least
three solutions on this fixed domain for small \(t > 0\), uniformly
for \(h\) in any compact subinterval of \((h_{0}, h_{1})\).

We return to the question of which side of \(\varepsilon_{0}\)
allows a fixed coupling \(\beta \neq 0\). Since \(h = |\beta|/\sqrt{t} \to \infty\), the
estimates on compact intervals of \(h\) no longer suffice. In terms
of \(\widehat\ell_{i}\), the scalar contribution
\(b_{i}\rho_{i}/t = b_{i}\widehat\ell_{i}^{2}/h^{2}\) tends to zero
for bounded \(\widehat\ell_{i}\). For \(\sigma\beta < 0\) the remaining
equations for the widths are \(j_{i}\widehat\ell_{3 - i} = A_{i}\) in
the limit. Solving these equations and then the two linear
equations for the displacements gives
\begin{equation}\label{eq:N3-strong-limit-data}
 \widehat{p}_{0} =
 \left(\frac{A_{2}}{j_{2}}, \frac{A_{1}}{j_{1}},
 H_{1}^{-1}\left(\frac{\kappa_{1}}{j_{1}}q_{1} - c_{1}\right),
 H_{2}^{-1}\left(\frac{\kappa_{2}}{j_{2}}q_{2} - c_{2}\right)\right).
\end{equation}
To estimate the parameters uniformly even when \(h\) is large
but fixed, we retain the term \(b_{i}\widehat\ell_{i}^{2}/h^{2}\).
Substituting \(\gamma = -sh\), \(\ell_{i} = \widehat\ell_{i}/h\)
and \(r = h^{-2} = t/\beta^{2}\) into \eqref{eq:N3-transition-map}
gives
\begin{equation}\label{eq:N3-strong-limiting-map}
 \mathcal{H}_{s, r}(\widehat{p}) =
 \begin{pmatrix}
 b_{1}r\widehat\ell_{1}^{2} + s(j_{1}\widehat\ell_{2} - A_{1})\\
 b_{2}r\widehat\ell_{2}^{2} + s(j_{2}\widehat\ell_{1} - A_{2})\\
 s\bigl[a_{1}(H_{1}\eta_{1} + c_{1}) + \widehat\ell_{2}q_{1}\bigr]\\
 s\bigl[a_{2}(H_{2}\eta_{2} + c_{2}) + \widehat\ell_{1}q_{2}\bigr]
 \end{pmatrix}.
\end{equation}
For \(h > 0\) the two maps are related by
\begin{equation}\label{eq:N3-map-coordinate-relation}
 \mathcal{H}_{s, h^{-2}}(\widehat{p})
 = \mathcal{F}_{s, -s h}
       (\widehat\ell_{1}/h, \widehat\ell_{2}/h, \eta_{1}, \eta_{2}).
\end{equation}
At \(r = 0\) this map has the zero \(\widehat{p}_{0}\). We first
continue it to small \(r > 0\), then estimate the parameters of
solutions of \eqref{eq:LV-original} relative to this branch.

\begin{Thm}\label{thm:N3-strong}
Let \(\bar\xi_{1}, \bar\xi_{2}, \varepsilon_{0}\) be as in Assumption~\ref{def:N3-data}.

\noindent\textup{(i)} There exist \(Q_{0} > 1\), a bounded product neighborhood
\(\mathcal{U} \Subset (0, \infty)^{2} \times \mathbb{R}^{6}\)
of \(\widehat{p}_{0}\) and two \(C^{1}\) maps
\(\widehat{p}_{s} \colon [0, Q_{0}^{-2}] \to \mathcal{U}\),
\(s = \pm 1\), such that
\begin{equation}\label{eq:N3-strong-limiting-branch}
 \mathcal{H}_{s, r}(\widehat{p}_{s}(r)) = 0,
 \qquad \widehat{p}_{s}(0) = \widehat{p}_{0}.
\end{equation}
These zeros of \(\mathcal{H}_{s, r}\) are nondegenerate and locally
unique, with a common radius of uniqueness for both signs and
all \(0 \leq r \leq Q_{0}^{-2}\).

\noindent\textup{(ii)} For every \(B > 0\) there exists
\begin{equation}\label{eq:N3-strong-sigma-threshold}
 0 < \sigma_{B} < \min\left\{\varepsilon_{0},
 \lambda_{1}(\Omega) - \varepsilon_{0},
 \left(\frac{B}{Q_{0}}\right)^{2}\right\}
\end{equation}
such that \eqref{eq:LV-original} has a positive solution whenever
\begin{equation}\label{eq:N3-strong-sector}
 \varepsilon = \varepsilon_{0} + \sigma, \qquad
 0 < t = |\sigma| < \sigma_{B}, \qquad
 \sigma\beta < 0, \qquad Q_{0}\sqrt{t} \leq |\beta| \leq B.
\end{equation}
We can choose these solutions so that their parameters
\(\widehat{p}_{\sigma, \beta} \in \mathcal{U}\) and
corrections \(\phi_{\sigma, \beta} = (\phi_{1}, \phi_{2})\) satisfy
\begin{equation}\label{eq:N3-strong-uniform-selection}
 |\widehat{p}_{\sigma, \beta} - \widehat{p}_{s}(t/\beta^{2})|
 + \|\phi_{\sigma, \beta}\|_{H_{0}^{1}(\Omega)^{2}} = o(1)
\end{equation}
as \(t \downarrow 0\), uniformly for both signs \(s = \operatorname{sgn}\sigma\)
and all \(\beta\) in \eqref{eq:N3-strong-sector}.

\noindent\textup{(iii)} If \(h = |\beta|/\sqrt{t} \to \infty\) as \(t \downarrow 0\)
in \eqref{eq:N3-strong-sector}, then \(t/\beta^{2} \to 0\).
For the solutions in \textup{(ii)}, \eqref{eq:N3-strong-limiting-branch}
and \eqref{eq:N3-strong-uniform-selection} give
\begin{equation}\label{eq:N3-strong-scale}
 \begin{gathered}
 \widehat{p}_{\sigma, \beta} \to \widehat{p}_{0}, \\
 \rho_{i} = \left(\frac{t}{|\beta|}\right)^{2}
       \left(\frac{A_{3 - i}^{2}}{j_{3 - i}^{2}} + o(1)\right), \\
 \xi_{i} = \bar\xi_{i} + \sigma H_{i}^{-1}\left(\frac{\kappa_{i}}{j_{i}}q_{i} - c_{i}\right) + o(t).
 \end{gathered}
\end{equation}
\end{Thm}

In particular, for any fixed \(\beta \neq 0\), take \(B \geq |\beta|\).
Then \(h \to \infty\), so we obtain solutions for all sufficiently
small \(t > 0\) with
\[
 \varepsilon =
 \begin{cases}
 \varepsilon_{0} + t & \text{if } \beta < 0, \\
 \varepsilon_{0} - t & \text{if } \beta > 0,
 \end{cases}
 \qquad
 \frac{\rho_{i}}{t^{2}} \longrightarrow
 \frac{A_{3 - i}^{2}}{\beta^{2}j_{3 - i}^{2}}.
\]

Under the symmetry assumptions of
Theorem~\ref{thm:N3-symmetric-competition}, we can now treat
\(\varepsilon = \varepsilon_{0} + t\) and the entire interval
\(-B \leq \beta \leq 0\). Part \textup{(i)} of that theorem covers
\(0 \leq h \leq Q_{0}\). For \(h \geq Q_{0}\) we impose the same
symmetry in the new variables, namely
\(\widehat\ell_{1} = \widehat\ell_{2}\) and \(\eta_{2} = -\eta_{1}\).

\begin{Cor}\label{cor:N3-symmetric-rectangle}
Under the hypotheses of Theorem~\ref{thm:N3-symmetric-competition},
for every \(B > 0\) there is \(t_{B} > 0\) such that for
\[
 \varepsilon = \varepsilon_{0} + t, \qquad
 0 < t < t_{B}, \qquad -B \leq \beta \leq 0,
\]
problem \eqref{eq:LV-original} has a positive solution with
\(w_{2}(x) = w_{1}(-x)\), \(\rho_{2} = \rho_{1}\) and \(\xi_{2} = -\xi_{1}\).
These solutions can be chosen so that, for \(i = 1, 2\),
\begin{equation}\label{eq:N3-symmetric-all-ratios}
 \lim_{t \downarrow 0}\ \sup_{-B \leq \beta \leq 0}
 \left|\frac{\rho_{i}}{t\ell_{0}(|\beta|/\sqrt{t})^{2}} - 1\right| = 0.
\end{equation}
Moreover, as \(t \downarrow 0\),
\[
 \xi_{i} = \bar\xi_{i} + O_{B}(t), \qquad
 \|(\phi_{1}, \phi_{2})\|_{H_{0}^{1}(\Omega)^{2}} = o(1)
\]
uniformly for \(-B \leq \beta \leq 0\).
\end{Cor}

\begin{Rem}\label{rem:N3-crossover}
For \(0 \leq h \leq Q_{0}\), \(\ell_{0}(h)\) is bounded away
from zero, so an error \(o(t)\) in the width suffices for
\eqref{eq:N3-symmetric-all-ratios}. For \(h \to \infty\), however,
\(t\ell_{0}(h)^{2} = o(t)\). In the variables of
Theorem~\ref{thm:N3-strong}, the positive root of the symmetric
scale equation \(br\widehat\ell^{2} + j\widehat\ell = A\) is
\[
 h\ell_{0}(h) =
 \frac{2A}{j + \sqrt{j^{2} + 4Ab/h^{2}}}
 \longrightarrow \frac{A}{j}.
\]
It is bounded away from zero for \(h \geq Q_{0}\). Thus in this
range an \(o(1)\) error in \(\widehat\ell_{i}\) gives a relative
error \(o(1)\) in the width since
\[
 \frac{\rho_{i}}{t\ell_{0}(h)^{2}}
 = \left(\frac{\widehat\ell_{i}}{h\ell_{0}(h)}\right)^{2}.
\]
\end{Rem}

The widths and centers above are parameters of the projected
bubbles. To see how the two components of the solution separate,
we rescale both of them about \(\xi_{i}\) by the same width \(\rho_{i}\).

\begin{Cor}\label{cor:N3-local-profile}
On a fixed domain let \((w_{1}, w_{2})\) be any of the solution
families constructed above.
For \(i = 1, 2\), \(l = 3 - i\) and every compact set
\(K \subset \mathbb{R}^{3}\), we have
\begin{equation}\label{eq:N3-local-profile}
 \rho_{i}^{1/2}w_{i}(\xi_{i} + \rho_{i}z)
 \longrightarrow \mu_{i}^{-1/4}U(z), \qquad
 \rho_{i}^{1/2}w_{l}(\xi_{i} + \rho_{i}z) \longrightarrow 0
 \quad\text{in } C^{1}(K)
\end{equation}
as \(t \downarrow 0\). The convergence is uniform on the compact intervals
of \(\gamma\) and \(h\) in Theorems~\ref{thm:N3-transition}
and~\ref{thm:N3-symmetric-competition}, respectively, including
the range \(|\beta| \leq \omega(t)\sqrt{t}\) of
Corollary~\ref{cor:N3-perturbative} in the first case.
For fixed \(B\) it is also uniform in \eqref{eq:N3-strong-sector} and for
\(-B \leq \beta \leq 0\) in Corollary~\ref{cor:N3-symmetric-rectangle}.
\end{Cor}

\noindent\textbf{Determining the peak centers.}
For \(\beta \neq 0\), the cross derivatives of the nonlinearities
in \eqref{eq:LV-original} are \(\beta w_{1}\) and \(\beta w_{2}\).
These are unequal in general, so the two nonlinearities cannot
be the partial derivatives of a single potential in \((w_{1}, w_{2})\).
We test each equation directly against the derivatives of its
projected bubble. For component
\(i\) we use
\[
 \rho_{i}\partial_{\rho_{i}}P_{\varepsilon}W_{\rho_{i}, \xi_{i}},
 \qquad
 \rho_{i}\partial_{\xi_{i, j}}P_{\varepsilon}W_{\rho_{i}, \xi_{i}},
 \qquad j = 1, 2, 3,
\]
and solve for \(\phi\) in the orthogonal complement of these eight
directions. To determine the widths we divide the first projection
by \(\rho_{i}\). To find the displacements of the centers we have
to divide the other three by \(\rho_{i}^{2}\).

To see why the extra factor matters, consider the equation
for \(\xi_{i, j}\). After division it contains, up to a constant,
\[
 \frac{\beta}{\rho_{i}}\int_{\Omega}
 \phi_{l}\,\partial_{\xi_{i, j}}
 \left[\bigl(P_{\varepsilon} W_{\rho_{i}, \xi_{i}}\bigr)^{2}\right]\dd x.
\]
The energy bound \(\|\phi_{l}\|_{6} \leq Ct\sqrt{\rho_{i}}\)
and H\"older's inequality give only \(O(t)\) for fixed \(\beta \neq 0\).
An error of this size would affect the coefficient of \(t\)
in the expansion of \(\xi_{i}\). On a small fixed ball about \(\xi_{i}\),
the other center stays a positive distance away, so
\(P_{\varepsilon}W_{\rho_{l},\xi_{l}} = O(\sqrt{\rho_{l}})\).
There we can use the equation for \(\phi_{l}\) to bound
\(\|\phi_{l}\|_{\infty}\) by \(Ct\sqrt{\rho_{i}}\).
Combining this interior estimate
with the energy bound outside the ball gives
\(O(t^{2}(1 + |\log t|)) = o(t)\).

Weighted estimates for the remaining terms then give uniform
convergence of the reduced equations, after division by \(t\),
to \(\mathcal{F}_{s, \gamma}\) or \(\mathcal{H}_{s, r}\) on compact sets
of the reduced variables. The degree on a small ball about each
nondegenerate zero is therefore unchanged. For the symmetric
solution at \(h = h_{1}\) the scale equations are degenerate in the
direction \((1,-1)\). Restricting to \(w_{2}(x) = w_{1}(-x)\) leaves
one width and one center. In these four variables the derivative
is invertible since \(2b\ell_{0}(h) + hj > 0\) and \(H_{1}\) is invertible.

\noindent\textbf{Organization of the paper.}
In Section~2 we compute the parameter derivative of the Robin function,
expand the scalar projections and examine the
obstruction at \(\varepsilon = 0\). In Section~3 we solve the projected
system, estimate the correction and prove positivity. Section~4
combines these bounds with the interaction integral to derive the
scale and position equations. In Section~5 we solve the reduced
equations and identify the local profiles.
Appendix~A treats the dumbbell examples and the first eigenvalue.
Appendix~B contains the radial integrals and differentiated scalar
estimates. Appendices~C and D give the weighted Green estimates,
the multiplier bounds and the estimates involving the correction.
Appendix~E treats differentiation of the interaction integral.

\section{Green-function expansions and the scalar three-dimensional bubble}
\label{sec:green-scalar}

For \(\varepsilon = \varepsilon_{0}+\sigma\) and
\(\xi_{i} = \bar\xi_{i}+O(t)\), \eqref{eq:N3-scalar-data} gives
\(\rho g_{\varepsilon}(\xi_{i}) = O(\rho t)\).
When \(\rho\) is comparable to \(t\), the scalar energy must
therefore be expanded through order \(\rho^{2}\).
Unless otherwise specified, the estimates are uniform
for \(\varepsilon\) in a fixed compact interval
\[
 I_{0} = [\varepsilon_{0} - \delta_*, \varepsilon_{0} + \delta_*] \Subset (0, \lambda_{1}(\Omega)),
\]
and for centers in a fixed compact set \(\Omega_{0} \Subset \Omega\)
with \(|\xi_{1} - \xi_{2}| \geq d_{0} > 0\) when two centers occur. We choose
\(d_{0} <\operatorname{dist}(\Omega_{0}, \partial\Omega)\) and decrease
\(\delta_*\) when necessary. The notation \(O_*(a_{\rho})\)
bounds both the remainder and the parameter derivatives specified in
the same statement by \(Ca_{\rho}\).

\subsection{Functional setting and parameter dependence}

On \(H^{1}_{0}(\Omega)\) put
\begin{equation}\label{eq:N3-energy-product}
 (u, v)_{\varepsilon} := \int_{\Omega}
 \bigl(\nabla u\cdot\nabla v - \varepsilon uv\bigr),
 \qquad \|u\|_{\varepsilon}^{2} := (u, u)_{\varepsilon}.
\end{equation}
The Poincar\'e inequality gives, for \(\varepsilon \in I_{0}\),
\[
 \left(1 - \frac{\varepsilon}{\lambda_{1}(\Omega)}\right)\|\nabla u\|_{2}^{2}
 \leq \|u\|_{\varepsilon}^{2} \leq \|\nabla u\|_{2}^{2}.
\]
In particular, \(\|\cdot\|_{\varepsilon}\) is uniformly equivalent to
\(\|\nabla\cdot\|_{2}\). The Dirichlet inverse
\(I_{\varepsilon}^*:H^{-1}(\Omega) \rightarrow H^{1}_{0}(\Omega)\)
of \(-\Delta - \varepsilon\) is characterized by
\begin{equation}\label{eq:N3-Istar-definition}
 (I_{\varepsilon}^*f, v)_{\varepsilon} = \langle f, v\rangle_{H^{-1}, H^{1}_{0}}
 \quad\text{for every }v \in H^{1}_{0}(\Omega).
\end{equation}
For \(f \in L^{6/5}(\Omega)\), taking \(v = I_{\varepsilon}^*f\) and using
H\"older's and Sobolev's inequalities gives
\[
 \|v\|_{\varepsilon}^{2} = \int_{\Omega}fv
 \leq \|f\|_{6/5}\|v\|_{6}
 \leq C\|f\|_{6/5}\|v\|_{\varepsilon},
 \qquad
 \|I_{\varepsilon}^*f\|_{\varepsilon} \leq C\|f\|_{6/5}.
\]
For pairs we use the product norms
\[
 \|(u_{1}, u_{2})\|_{\varepsilon}^{2} = \|u_{1}\|_{\varepsilon}^{2} + \|u_{2}\|_{\varepsilon}^{2},
 \qquad
 \|(f_{1}, f_{2})\|_{H^{-1}}^{2}
 = \|f_{1}\|_{H^{-1}}^{2} + \|f_{2}\|_{H^{-1}}^{2}.
\]

\begin{Lem}
\label{lem:N3-robin-parameter}
The map \((\varepsilon, x) \mapsto g_{\varepsilon}(x)\) is \(C^{2}\) on
\((0, \lambda_{1}(\Omega)) \times \Omega\). For \(0 < \varepsilon < \lambda_{1}(\Omega)\)
and distinct \(x, y \in \Omega\),
\begin{equation}\label{eq:N3-Green-parameter-derivative}
 \partial_{\varepsilon} G_{\varepsilon}(x, y)
 = \int_{\Omega} G_{\varepsilon}(x, z)G_{\varepsilon}(z, y)\,\dd z.
\end{equation}
Moreover, for every \(x \in \Omega\),
\begin{equation}\label{eq:robin-derivative}
 \partial_{\varepsilon} g_{\varepsilon}(x)
 = -\int_{\Omega} G_{\varepsilon}(x, z)^{2}\,\dd z < 0.
\end{equation}
In particular, every zero of \(g_{\varepsilon}(x)\), with \(x\) fixed, is transverse
with respect to \(\varepsilon\).
\end{Lem}
\begin{proof}
Fix \(x \in \Omega\) and distinct \(\varepsilon_{1}, \varepsilon_{2} \in (0, \lambda_{1}(\Omega))\).
Write \(L_{\tau} = -\Delta - \tau\). Since
\(L_{\varepsilon_{j}}G_{\varepsilon_{j}}(x, \cdot) = \delta_{x}\), subtraction gives
\[
 L_{\varepsilon_{1}}\bigl(G_{\varepsilon_{1}}(x, \cdot) - G_{\varepsilon_{2}}(x, \cdot)\bigr)
 = (\varepsilon_{1} - \varepsilon_{2})G_{\varepsilon_{2}}(x, \cdot).
\]
Since \(\int_{|z - x| < 1}|x - z|^{-2}\,dz = 4\pi\),
\(G_{\varepsilon_{2}}(x, \cdot) \in L^{2}(\Omega)\).
The difference has zero boundary values, so Green representation gives
\begin{equation}\label{eq:N3-finite-resolvent-identity}
 G_{\varepsilon_{1}}(x, y) - G_{\varepsilon_{2}}(x, y)
 = (\varepsilon_{1} - \varepsilon_{2})
 \int_{\Omega} G_{\varepsilon_{1}}(y, z)G_{\varepsilon_{2}}(x, z)\,\dd z.
\end{equation}

Applying the \(L^{2}\) bound
\(\|L_{\varepsilon_{1}}^{-1}\| \leq (\lambda_{1}(\Omega)-\varepsilon_{1})^{-1}\)
to the difference gives
\[
 \|G_{\varepsilon_{1}}(x, \cdot) - G_{\varepsilon_{2}}(x, \cdot)\|_{2}
 \leq \frac{|\varepsilon_{1} - \varepsilon_{2}|}{\lambda_{1}(\Omega) - \varepsilon_{1}}
       \|G_{\varepsilon_{2}}(x, \cdot)\|_{2}.
\]
Thus \(G_{\varepsilon_{1}}(y, \cdot) \rightarrow G_{\varepsilon_{2}}(y, \cdot)\) in \(L^{2}\)
for every \(y \in \Omega\). Dividing \eqref{eq:N3-finite-resolvent-identity}
by \(\varepsilon_{1} - \varepsilon_{2}\) and passing to the limit gives
\eqref{eq:N3-Green-parameter-derivative} for \(y \neq x\), by symmetry.

The integral in \eqref{eq:N3-finite-resolvent-identity}, as a function of \(y\),
belongs to \(H^{2}(\Omega) \subset C(\overline{\Omega})\) since it equals
\(L_{\varepsilon_{1}}^{-1}G_{\varepsilon_{2}}(x, \cdot)\).
On the left the two terms containing \(\Gamma(x - y) = (4\pi|x - y|)^{-1}\)
cancel. Hence letting \(y \rightarrow x\) gives
\begin{equation}\label{eq:N3-robin-finite-difference}
 \frac{g_{\varepsilon_{1}}(x) - g_{\varepsilon_{2}}(x)}{\varepsilon_{1} - \varepsilon_{2}}
 = -\int_{\Omega}
   G_{\varepsilon_{1}}(x, z)G_{\varepsilon_{2}}(x, z)\,\dd z.
\end{equation}
Letting \(\varepsilon_{1} \to \varepsilon_{2} = \varepsilon\)
gives \eqref{eq:robin-derivative} by \(L^{2}\) convergence.
The inequality is strict since \(G_{\varepsilon}(x, \cdot)\) has a pole at \(x\).

For the spatial derivatives we separate the pole. Set
\[
 \Phi_{\varepsilon}(z) = \frac{\cos(\sqrt\varepsilon\,|z|)}{4\pi|z|},
 \qquad B_{\varepsilon}(x, y) = \Phi_{\varepsilon}(x - y) - G_{\varepsilon}(x, y).
\]
For \(r > 0\), \(L_{\varepsilon}(v(r)/r) = -(v'' + \varepsilon v)/r\).
Thus \(L_{\varepsilon}\Phi_{\varepsilon} = 0\) off the origin. Since
\(\Phi_{\varepsilon} - \Gamma = O(|z|)\) has bounded gradient near zero,
the outward flux of \(-\nabla\Phi_{\varepsilon}\) through \(\partial B(0, r)\)
tends to \(1\). Thus \(L_{\varepsilon}\Phi_{\varepsilon} = \delta_{0}\), and
\[
 (-\Delta_{x} - \varepsilon)B_{\varepsilon}(x, y) = 0\quad\hbox{in }\Omega,
 \qquad B_{\varepsilon}(x, y) = \Phi_{\varepsilon}(x - y)\quad\hbox{on }\partial\Omega.
\]
For \(y\) in a compact subset of \(\Omega\), the boundary data depend
smoothly on \((\varepsilon, y)\). Since \(\varepsilon < \lambda_{1}(\Omega)\),
Dirichlet estimates and differentiation in these parameters give
joint \(C^{2}\) regularity of \(B_{\varepsilon}\) in the interior. Consequently
\[
 g_{\varepsilon}(y)
 = \lim_{x \rightarrow y}\bigl(\Gamma(x - y) - \Phi_{\varepsilon}(x - y)
    + B_{\varepsilon}(x, y)\bigr)
 = B_{\varepsilon}(y, y)
\]
is \(C^{2}\) in \((\varepsilon, y)\).
\end{proof}

\begin{Rem}
\label{rem:N3-configuration-scope}
For each \(x \in \Omega\), the Robin value \(g_{0}(x)\) is positive by the
maximum principle. Let \(\varphi_{1}\) be the positive first Dirichlet
eigenfunction with \(\|\varphi_{1}\|_{2} = 1\). Green representation gives
\(\int_{\Omega} G_{\varepsilon}(x, z)\varphi_{1}(z)\,dz
= \varphi_{1}(x)/(\lambda_{1}(\Omega) - \varepsilon)\). By
\eqref{eq:robin-derivative} and the Cauchy--Schwarz inequality,
\[
 -\partial_{\varepsilon} g_{\varepsilon}(x) \geq
 \frac{\varphi_{1}(x)^{2}}{(\lambda_{1}(\Omega) - \varepsilon)^{2}}.
\]
Integration shows that \(g_{\varepsilon}(x) \rightarrow -\infty\) as
\(\varepsilon\uparrow\lambda_{1}(\Omega)\). Hence there is a unique
\(\varepsilon_*(x) \in (0, \lambda_{1}(\Omega))\) with \(g_{\varepsilon_*(x)}(x) = 0\).
The implicit function theorem gives \(\varepsilon_* \in C^{2}(\Omega)\) and
\begin{align}
 \nabla\varepsilon_*(x)
 &= -\frac{\nabla_{x}g_{\varepsilon_*(x)}(x)}
 {\partial_{\varepsilon} g_{\varepsilon_*(x)}(x)},
 \label{eq:N3-epsilon-star-gradient}\\
 D^{2}\varepsilon_*(x)
 &= -\frac{D_{x}^{2}g_{\varepsilon_*(x)}(x)}
 {\partial_{\varepsilon} g_{\varepsilon_*(x)}(x)}
 \quad\text{at every critical point of }\varepsilon_*.
 \label{eq:N3-epsilon-star-Hessian}
\end{align}
Thus Assumption~\ref{def:N3-data} is equivalent to requiring two distinct
nondegenerate critical points of \(\varepsilon_*\) with the same critical value.
Equality of the two values is automatic when the points are exchanged by an
isometry of \(\Omega\).
\end{Rem}

\subsection{The regular part at the diagonal}

The term proportional to \(|x-y|\) in \(H_{\varepsilon}(x, y)\)
is not differentiable at \(x = y\), but stays fixed when both
arguments are translated by the same vector.

\begin{Lem}
\label{lem:N3-H-diagonal}
There exist \(r_{0} > 0\) and symmetric kernels \(K_{\varepsilon}\), defined in a fixed
neighborhood of the diagonal of \(\Omega_{0} \times \Omega_{0}\), such that
\begin{equation}\label{eq:N3-H-decomposition}
 H_{\varepsilon}(x, y) = \frac{\varepsilon}{8\pi}|x - y| + K_{\varepsilon}(x, y).
\end{equation}
For every \(0 < \alpha < 1\), the kernels \(K_{\varepsilon}\) and their first two
\(\varepsilon\)-derivatives are uniformly bounded in \(C^{2, \alpha}\) on this
neighborhood.  In particular, the map
\[
 (\varepsilon, \xi)\longmapsto g_{\varepsilon}(\xi)
\]
is \(C^{2}\) on \(I_{0} \times \Omega_{0}\).

For \(\xi \in \Omega_{0}\) and \(|x - \xi| \leq r_{0}\), define
\[
 R_{\varepsilon}(x, \xi)
 := K_{\varepsilon}(x, \xi) - g_{\varepsilon}(\xi)
   -\frac{1}{2}\nabla g_{\varepsilon}(\xi)\cdot(x - \xi).
\]
Then
\begin{equation}\label{eq:N3-H-local-Taylor}
\begin{aligned}
 H_{\varepsilon}(x, \xi)
 = {}&g_{\varepsilon}(\xi)
 +\frac{1}{2}\nabla g_{\varepsilon}(\xi)\cdot(x - \xi)
 +\frac{\varepsilon}{8\pi}|x - \xi| + R_{\varepsilon}(x, \xi), \\
 |R_{\varepsilon}(x, \xi)|
 &\leq C|x - \xi|^{2},
 \qquad
 |\nabla_{x}R_{\varepsilon}(x, \xi)|
 \leq C|x - \xi|.
\end{aligned}
\end{equation}
Moreover, for \(|h| \leq r_{0}\), with \(h\) held fixed when \(\xi\)
is differentiated,
\begin{equation}\label{eq:N3-H-Taylor-parameter-remainder}
 \left|\nabla_{\xi}\bigl[R_{\varepsilon}(\xi + h, \xi)\bigr]\right|
 \leq C|h|^{2}.
\end{equation}
\end{Lem}

\begin{proof}
Choose a smooth set \(\Omega_{1}\) and \(r_{0} > 0\) so that
\[
 \Omega_{0} \Subset \Omega_{1} \Subset \Omega,
 \qquad
 \{x:\operatorname{dist}(x, \Omega_{0}) \leq 2r_{0}\} \Subset \Omega_{1}.
\]
Recall \(B_{\varepsilon} = \Phi_{\varepsilon} - G_{\varepsilon}\) from the proof of
Lemma~\ref{lem:N3-robin-parameter}. For \(x \in \partial\Omega\),
\(y \in \Omega_{1}\), the distance \(|x - y|\) is bounded away from zero.
Thus all \(y\)-derivatives of the boundary values \(\Phi_{\varepsilon}(x - y)\)
are uniformly bounded, also after two \(\varepsilon\)-derivatives.
Taking difference quotients in the Dirichlet problem gives
\[
 (-\Delta_{x} - \varepsilon)\partial_{y}^{\beta}\partial_{\varepsilon}^{m}B_{\varepsilon}
 = \begin{cases}
  0, & m = 0, \\
  m\partial_{y}^{\beta}\partial_{\varepsilon}^{m - 1}B_{\varepsilon}, & m = 1, 2.
 \end{cases}
\]
Since \(\max I_{0} < \lambda_{1}(\Omega)\), successive Dirichlet estimates
give uniform bounds for all spatial derivatives of
\(\partial_{\varepsilon}^{m}B_{\varepsilon}\) on \(\Omega_{1} \times \Omega_{1}\).

It remains to expand \(H_{\varepsilon} - B_{\varepsilon} = \Gamma - \Phi_{\varepsilon}\).
For \(r = |z|\),
\begin{equation}\label{eq:N3-cosine-diagonal-expansion}
 \Gamma(z) - \Phi_{\varepsilon}(z)
 = \frac{1 - \cos(\sqrt\varepsilon\,r)}{4\pi r}
 = \frac{\varepsilon}{8\pi}r + q_{\varepsilon}(z),
\end{equation}
where \(q_{\varepsilon}(z) = |z|^{3}a(\varepsilon, |z|^{2})\) with \(a\) smooth,
by the cosine series. Hence \eqref{eq:N3-H-decomposition} holds with
\(K_{\varepsilon}(x, y) = B_{\varepsilon}(x, y) + q_{\varepsilon}(x - y)\).
Both terms are symmetric, and \(|z|^{3} \in C^{2, \alpha}_{\rm loc}(\mathbb{R}^{3})\)
gives the required regularity for \(m = 0, 1, 2\).

Write \(D_{1}\) and \(D_{2}\) for the gradients in \(x\) and \(y\), respectively.
Differentiating \(g_{\varepsilon}(\xi) = K_{\varepsilon}(\xi, \xi)\) and using symmetry gives
\begin{equation}\label{eq:N3-K-diagonal-gradient}
 D_{1}K_{\varepsilon}(\xi, \xi) = D_{2}K_{\varepsilon}(\xi, \xi)
 = \frac{1}{2}\nabla g_{\varepsilon}(\xi).
\end{equation}
For \(h = x - \xi\), Taylor's formula and
\(q_{\varepsilon}(0) = |\nabla q_{\varepsilon}(0)| = 0\) give
\[
 R_{\varepsilon}(\xi + h, \xi) = q_{\varepsilon}(h)
 + \int_{0}^{1}(1 - t)h^{T}D_{11}^{2}B_{\varepsilon}(\xi + th, \xi)h\,\dd t.
\]
At fixed \(h\), a center derivative annihilates \(q_{\varepsilon}(h)\)
and replaces \(D_{11}^{2}B_{\varepsilon}\) by
\((D_{1} + D_{2})D_{11}^{2}B_{\varepsilon}\), which is bounded. Thus both
\(R_{\varepsilon}(\xi + h, \xi)\) and its center derivative are \(O(|h|^{2})\),
as in \eqref{eq:N3-H-Taylor-parameter-remainder}. For the gradient in
\eqref{eq:N3-H-local-Taylor}, \eqref{eq:N3-K-diagonal-gradient} gives
\[
 |\nabla_{x} R_{\varepsilon}(x, \xi)|
 = |D_{1}K_{\varepsilon}(x, \xi) - D_{1}K_{\varepsilon}(\xi, \xi)|
 \leq C|h|.
\]
\end{proof}

\begin{Lem}\label{lem:N3-Green-bounds}
For multi-indices \(\alpha, \beta\) with \(|\alpha| + |\beta| \leq 2\),
\[
 |\partial_{x}^{\alpha}\partial_{y}^{\beta} G_{\varepsilon}(x, y)|
 \leq C|x - y|^{-1 - |\alpha| - |\beta|}, \qquad x \neq y,
\]
uniformly for \(\varepsilon \in I_{0}\). If \(|x - y| \geq d_{0}\), then
\(\partial_{x}^{\alpha}\partial_{y}^{\beta}\partial_{\varepsilon} G_{\varepsilon}\)
is also uniformly bounded for \(|\alpha| + |\beta| \leq 2\).
Moreover, \(G_{\varepsilon}(x, y) > 0\) for distinct \(x, y \in \Omega\).
\end{Lem}

\begin{proof}
The maximum principle gives
\(0 < G_{0}(x, y) \leq (4\pi|x - y|)^{-1}\).
Hence \(\sup_{x \in \Omega}\|G_{0}(x, \cdot)\|_{2} < \infty\).
Applying \eqref{eq:N3-finite-resolvent-identity} with \(\varepsilon_{2} = 0\)
and using the \(L^{2}\) resolvent bound, we obtain
\[
 \begin{aligned}
 \|G_{\varepsilon}(x, \cdot)\|_{2}
 &\leq \left(1 + \frac{\varepsilon}{\lambda_{1}(\Omega) - \varepsilon}\right)
       \|G_{0}(x, \cdot)\|_{2} \leq C, \\
 |G_{\varepsilon}(x, y) - G_{0}(x, y)|
 &\leq \varepsilon\|G_{0}(x, \cdot)\|_{2}\|G_{\varepsilon}(y, \cdot)\|_{2} \leq C.
 \end{aligned}
\]
Let \(d = |x - y|\). On the product of the two balls of radius \(d/4\)
about \(x\) and \(y\), intersected with \(\Omega\) in each variable,
\(|G_{\varepsilon}| \leq C/d\). Rescaling by \(d\) replaces
\(-\Delta - \varepsilon\) by \(-\Delta - d^{2}\varepsilon\).
Applying interior or zero-Dirichlet boundary estimates first in
\(x\) and then in \(y\) gives a factor \(d^{-1}\) per derivative.
For \(d \geq d_{0}\), \eqref{eq:N3-Green-parameter-derivative} gives
\[
 |\partial_{\varepsilon}G_{\varepsilon}(x, y)|
 \leq \|G_{\varepsilon}(x, \cdot)\|_{2}\|G_{\varepsilon}(y, \cdot)\|_{2} \leq C .
\]
Apply the same estimates to
\((-\Delta_{x} - \varepsilon)\partial_{\varepsilon}G_{\varepsilon} = G_{\varepsilon}\)
and its counterpart in \(y\). Positivity follows from the maximum principle,
since \(\varepsilon < \lambda_{1}(\Omega)\).
\end{proof}

\subsection{A second-order expansion of the projected bubble}

The width and center derivatives of \(W_{\rho, \xi}\) solve
\(-\Delta\psi = 5W_{\rho, \xi}^{4}\psi\) in \(\mathbb{R}^{3}\).
We normalize them and their projections by setting
\begin{equation}\label{eq:N3-single-bubble-kernels}
\begin{aligned}
 \psi_{\rho, \xi}^{k}(x)&= \rho\,\partial_{p_{k}}W_{\rho, \xi}(x), \\
 Z_{\rho, \xi}^{k}(x)&= \rho\,\partial_{p_{k}}
                   (P_{\varepsilon} W_{\rho, \xi})(x),
 \qquad k = 0, 1, 2, 3.
\end{aligned}
\end{equation}
Here \(p_{0} = \rho\) and \(p_{j} = \xi_{j}\) for \(j = 1, 2, 3\).
Unless specified otherwise, we differentiate at fixed \(x, \varepsilon\)
before setting \(x = \xi+\rho z\). For bubble \(i\) write
\(Z_{i}^{k} = Z_{\rho_{i}, \xi_{i}}^{k}\) and
\(\psi_{i}^{k} = \psi_{\rho_{i}, \xi_{i}}^{k}\).

Recall \(U = W_{1, 0}\) and \(\alpha_{3} = 3^{1/4}\) from
\eqref{eq:N3-bubble-definition}, and put
\[
 \gamma_{3} = 4\pi\alpha_{3}.
\]
Since \(H_{\varepsilon} = \Gamma\) on \(\partial\Omega\), the term
\(-\gamma_{3}\rho^{1/2}H_{\varepsilon}(\cdot, \xi)\) cancels the leading boundary value
\(\alpha_{3}\rho^{1/2}/|x - \xi|\) of \(W_{\rho, \xi}\).
In the interior, \((-\Delta - \varepsilon)H_{\varepsilon} = -\varepsilon\Gamma\).
By \eqref{eq:N3-Peps-def}, for \(z = (x - \xi)/\rho\),
\[
 (-\Delta - \varepsilon)\bigl(P_{\varepsilon}W_{\rho, \xi} - W_{\rho, \xi}
             +\gamma_{3}\rho^{1/2}H_{\varepsilon}(\cdot, \xi)\bigr)
 = \varepsilon\rho^{-1/2}\left(U(z) - \frac{\alpha_{3}}{|z|}\right).
\]
For this source we use the radial correction of del Pino,
Dolbeault and Musso \cite[Lemma~2.2]{DelPinoDolbeaultMusso04},
also used in \cite[Lemma~2.2]{MussoSalazar18}.

For each \(\varepsilon \in I_{0}\), let \(D_{\varepsilon}\) be the unique radial
distributional solution, bounded at the origin and vanishing at infinity, of
\begin{equation}\label{eq:N3-D-equation}
\begin{cases}
 -\Delta D_{\varepsilon}(z)
 = \varepsilon\alpha_{3}\left((1 + |z|^{2})^{-1/2} - |z|^{-1}\right),
   &z \in \mathbb{R}^{3}, \\
 D_{\varepsilon}(z) \longrightarrow 0,&|z| \longrightarrow \infty.
\end{cases}
\end{equation}
Write \(D_{\varepsilon}(z) = d_{\varepsilon}(r)\) with \(r = |z|\).
Boundedness at zero excludes a term proportional to \(1/r\).
Integrating \eqref{eq:N3-D-equation} over \(B(0, r)\) and using the
condition at infinity gives
\begin{equation}\label{eq:N3-D-radial-representation}
\begin{aligned}
 r^{2}d_{\varepsilon}'(r)
 &= \varepsilon\alpha_{3}\int_{0}^{r}
 \left(s - \frac{s^{2}}{\sqrt{1 + s^{2}}}\right)\,ds, \\
 d_{\varepsilon}(r)&= -\int_{r}^{\infty} d_{\varepsilon}'(t)\,dt.
\end{aligned}
\end{equation}
Evaluating these integrals gives
\begin{equation}\label{eq:N3-D-explicit}
 D_{\varepsilon}(r) = \frac{\varepsilon\alpha_{3}}{2}
 \left(r - \sqrt{1 + r^{2}} - \frac{\operatorname{arsinh}r}{r}\right),
 \qquad r > 0,
 \qquad D_{\varepsilon}(0) = -\varepsilon\alpha_{3}.
\end{equation}
The quotient \((\operatorname{arsinh}r)/r\) is smooth and even near zero.
Hence \(D_{\varepsilon}(z) - (\varepsilon\alpha_{3}/2)|z|\) is smooth at the origin.
For the decay at infinity, use
\[
 0 \leq s - \frac{s^{2}}{\sqrt{1 + s^{2}}}
 = \frac{s}{\sqrt{1 + s^{2}}\bigl(\sqrt{1 + s^{2}} + s\bigr)}
 \leq \min\left\{s, \frac{1}{2s}\right\}.
\]
Thus \eqref{eq:N3-D-radial-representation} gives
\(|d_{\varepsilon}'(r)| \leq C\) for \(0 < r \leq 1\) and
\(r^{2}|d_{\varepsilon}'(r)| \leq C(1 + \log r)\) for \(r \geq 1\).
Integrating from \(r\) to infinity yields
\begin{equation}\label{eq:N3-D-decay}
 |D_{\varepsilon}(z)| \leq C\frac{1 + \log(2 + |z|)}{1 + |z|},
 \qquad
 |\nabla D_{\varepsilon}(z)| \leq C\frac{1 + \log(2 + |z|)}{(1 + |z|)^{2}}
 \quad (z \neq 0).
\end{equation}
In particular, \(D_{\varepsilon}\) is globally Lipschitz.  Since the integrand in
\eqref{eq:N3-D-radial-representation} equals \(s + O(s^{2})\) as
\(s\downarrow0\),
\begin{equation}\label{eq:N3-D-origin-cusp}
 D_{\varepsilon}(z) = D_{\varepsilon}(0) + \frac{\varepsilon\alpha_{3}}{2}|z| + O(|z|^{2}).
\end{equation}
As \(\gamma_{3} = 4\pi\alpha_{3}\), the terms in \(|z|\) cancel in
\(\rho^{3/2}D_{\varepsilon}(z)-\gamma_{3}\rho^{1/2}H_{\varepsilon}(\xi+\rho z, \xi)\),
so this difference is differentiable even at \(z = 0\).

\begin{Lem}
\label{lem:N3-second-projection}
Fix \(0 < \vartheta < 1/2\).  Uniformly for
\(\varepsilon \in I_{0}\), \(\xi \in \Omega_{0}\), and \(0 < \rho < \rho_{0}\),
\begin{equation}\label{eq:N3-second-projection}
\begin{aligned}
 P_{\varepsilon} W_{\rho, \xi}(x)
= {}&W_{\rho, \xi}(x) - \gamma_{3}\rho^{1/2}H_{\varepsilon}(x, \xi)
 +\rho^{3/2}D_{\varepsilon}\!\left(\frac{x - \xi}{\rho}\right)\\
 &+\rho^{5/2 - \vartheta}
 \Theta_{\rho, \xi, \varepsilon}(x).
\end{aligned}
\end{equation}
For \(j = 0, 1, 2\), \(|\alpha| \leq 1\), and \(j + |\alpha| \leq 2\),
\begin{equation}\label{eq:N3-Theta-derivatives}
 \sup_{x \in \Omega}
 \left|(\rho\partial_{\rho})^{j}\partial_{\xi}^{\alpha}
 \Theta_{\rho, \xi, \varepsilon}(x)\right| \leq C_\vartheta.
\end{equation}
In particular, if \(K \subset \overline\Omega\) is compact and
\(\operatorname{dist}(K, \xi) \geq d > 0\), then in \(C^{1}(K)\),
\begin{align}
 P_{\varepsilon} W_{\rho, \xi}(x)
 &= \gamma_{3}\rho^{1/2}G_{\varepsilon}(x, \xi) + O(\rho^{3/2}),
 \label{eq:N3-P-tail-detailed}\\
 \rho\partial_{\rho} P_{\varepsilon} W_{\rho, \xi}(x)
 &= \frac{\gamma_{3}}{2}\rho^{1/2}G_{\varepsilon}(x, \xi) + O(\rho^{3/2}),
 \label{eq:N3-Z0-tail-detailed}\\
 \rho\partial_{\xi_{j}}P_{\varepsilon} W_{\rho, \xi}(x)
 &= \gamma_{3}\rho^{3/2}\partial_{\xi_{j}}G_{\varepsilon}(x, \xi)
 +O(\rho^{5/2 - \vartheta}).
 \label{eq:N3-Zj-tail-detailed}
\end{align}
\end{Lem}

\begin{proof}
Set \(\pi_{\rho, \xi} = P_{\varepsilon} W_{\rho, \xi} - W_{\rho, \xi}\).  Since
\(-\Delta W_{\rho, \xi} = W_{\rho, \xi}^{5}\),
\begin{equation}\label{eq:N3-pi-equation}
 (-\Delta - \varepsilon)\pi_{\rho, \xi} = \varepsilon W_{\rho, \xi}
 \quad\hbox{in }\Omega,
 \qquad
 \pi_{\rho, \xi} = -W_{\rho, \xi}
 \quad\hbox{on }\partial\Omega.
\end{equation}
To separate the two corrections, put
\[
 \begin{aligned}
 D_{1, \rho, \xi}(x)&= \rho D_{\varepsilon}\!\left(\frac{x - \xi}{\rho}\right), \\
 S_{\rho, \xi}(x)&= \rho^{-1/2}\pi_{\rho, \xi}(x)
 +\gamma_{3}H_{\varepsilon}(x, \xi) - D_{1, \rho, \xi}(x).
 \end{aligned}
\]
Equation \eqref{eq:N3-D-equation} and the identity
\(\gamma_{3}\Gamma(x - \xi) = \alpha_{3}|x - \xi|^{-1}\) give
\[
 (-\Delta - \varepsilon)D_{1, \rho, \xi}
 = \varepsilon\rho^{-1}U\!\left(\frac{x - \xi}{\rho}\right)
 -\varepsilon\gamma_{3}\Gamma(x - \xi) - \varepsilon D_{1, \rho, \xi}.
\]
Together with \eqref{eq:N3-pi-equation} and
\((-\Delta - \varepsilon)H_{\varepsilon} = -\varepsilon\Gamma\), this yields
\begin{equation}\label{eq:N3-S-equation}
 (-\Delta - \varepsilon)S_{\rho, \xi} = \varepsilon D_{1, \rho, \xi}
 \quad\hbox{in }\Omega.
\end{equation}
On \(\partial\Omega\) we have \(H_{\varepsilon} = \Gamma\), so
\[
 S_{\rho, \xi}(x) =
 \alpha_{3}\left(\frac{1}{|x - \xi|} - \frac{1}{\sqrt{|x - \xi|^{2} + \rho^{2}}}\right)
 -D_{1, \rho, \xi}(x).
\]
The difference in parentheses is \(O(\rho^{2})\) because
\(\xi \in \Omega_{0} \Subset \Omega\). By \eqref{eq:N3-D-decay},
\begin{equation}\label{eq:N3-S-boundary}
 \|S_{\rho, \xi}\|_{L^{\infty}(\partial\Omega)}
 \leq C\rho^{2}(1 + |\log\rho|).
\end{equation}
Since \(D_{\varepsilon} \in L^{p}(\mathbb{R}^{3})\) for \(p > 3\), rescaling gives
\begin{equation}\label{eq:N3-D1-Lp}
 \|D_{1, \rho, \xi}\|_{L^{p}(\Omega)}
 \leq \rho^{1 + 3/p}\|D_{\varepsilon}\|_{L^{p}(\mathbb{R}^{3})}
 \leq C_{p}\rho^{1 + 3/p}.
\end{equation}
The Dirichlet inverse maps \(L^{p}\) uniformly into
\(W^{2, p} \subset L^{\infty}\) for \(p > 3/2\).
Both \(S_{\rho, \xi}-\varepsilon I_{\varepsilon}^{*}D_{1, \rho, \xi}\)
and \(1+\varepsilon I_{\varepsilon}^{*}1\) solve the homogeneous
equation with boundary values \(S_{\rho, \xi}\) and \(1\), respectively.
Comparison and \eqref{eq:N3-S-boundary}--\eqref{eq:N3-D1-Lp} give
\[
 \|S_{\rho, \xi}\|_{\infty}
 \leq C_{p}\bigl(\rho^{1 + 3/p} + \rho^{2}(1 + |\log\rho|)\bigr),
 \qquad p > 3.
\]
Choosing \(3 < p < 3/(1 - \vartheta)\) gives \(1 + 3/p > 2 - \vartheta\) and hence
\begin{equation}\label{eq:N3-S-Linf}
 \|S_{\rho, \xi}\|_{\infty} \leq C_\vartheta\rho^{2 - \vartheta}.
\end{equation}
Multiplying the definition of \(S_{\rho, \xi}\) by \(\rho^{1/2}\)
proves \eqref{eq:N3-second-projection} for zero parameter derivatives.

Put \(\mathcal{L}_{\rho} = \rho\partial_{\rho}\) and \(z = (x - \xi)/\rho\).
At fixed \(x\), almost everywhere,
\[
 \begin{aligned}
 \mathcal{L}_{\rho}^{j}D_{1, \rho, \xi}
 &= \rho(1 - z\cdot\nabla)^{j}D_{\varepsilon}(z), &&j = 0, 1, 2, \\
 \partial_{\xi_{k}}\mathcal{L}_{\rho}^{j}D_{1, \rho, \xi}
 &= -\partial_{z_{k}}\bigl[(1 - z\cdot\nabla)^{j}D_{\varepsilon}(z)\bigr],
 &&j = 0, 1.
 \end{aligned}
\]
By \eqref{eq:N3-D-explicit} the first bound in \eqref{eq:N3-D-decay}
holds for \((1-z\cdot\nabla)^{j}D_{\varepsilon}\) for \(j = 0, 1, 2\),
the gradient bound for \(j = 0, 1\). A center derivative costs \(1/\rho\)
but improves integrability to \(p > 3/2\). Since \(dx = \rho^{3}\,dz\),
\begin{align}
 \|\mathcal{L}_{\rho}^{j}D_{1, \rho, \xi}\|_{L^{p}(\Omega)}
 &\leq C_{p}\rho^{1 + 3/p},
 &&j = 0, 1, 2, \quad p > 3,
 \label{eq:N3-D1-rho-derivative-Lp}\\
 \|\partial_{\xi_{k}}\mathcal{L}_{\rho}^{j}D_{1, \rho, \xi}\|_{L^{p}(\Omega)}
 &\leq C_{p}\rho^{3/p},
 &&j = 0, 1, \quad p > \frac{3}{2}.
 \label{eq:N3-D1-xi-Lp}
\end{align}
On \(\partial\Omega\), \(|z| \geq d_{0}/\rho\). Thus the radial terms
above are \(O(\rho^{2}(1 + |\log\rho|))\) by \eqref{eq:N3-D-explicit},
while the difference of reciprocal distances in \(S_{\rho, \xi}\)
is \(O(\rho^{2})\) even after differentiation. Hence
\begin{equation}\label{eq:N3-S-boundary-derivatives}
 \|\partial_{\xi}^{\alpha}\mathcal{L}_{\rho}^{j}S_{\rho, \xi}\|_{L^{\infty}(\partial\Omega)}
 \leq C\rho^{2}(1 + |\log\rho|),
 \qquad j + |\alpha| \leq 2, \quad |\alpha| \leq 1.
\end{equation}
For \(j \leq 1\) the profiles \((1 - z\cdot\nabla)^{j}D_{\varepsilon}\)
are Lipschitz, so at fixed \(\rho\) their translation difference quotients
converge in every finite \(L^{p}(\Omega)\) to the weak derivatives.
The boundary values are smooth in \(\xi\). Applying the Dirichlet estimate
to the differentiated equation \eqref{eq:N3-S-equation} gives
\[
 \begin{aligned}
 \|\partial_{\xi}^{\alpha}\mathcal{L}_{\rho}^{j}S_{\rho, \xi}\|_{\infty}
 &\leq C_{p}\left(\|\partial_{\xi}^{\alpha}\mathcal{L}_{\rho}^{j}D_{1, \rho, \xi}\|_{p}
                 + \rho^{2}(1 + |\log\rho|)\right)\\
 &\leq C_{p}\left(\rho^{1 - |\alpha| + 3/p} + \rho^{2}(1 + |\log\rho|)\right)
 \end{aligned}
\]
by \eqref{eq:N3-D1-rho-derivative-Lp}--\eqref{eq:N3-S-boundary-derivatives}.
Taking \(3/(1 + |\alpha|) < p < 3/(1 + |\alpha| - \vartheta)\) yields
\begin{equation}\label{eq:N3-S-parameter-derivatives}
 \|\partial_{\xi}^{\alpha}\mathcal{L}_{\rho}^{j}S_{\rho, \xi}\|_{\infty}
 \leq C_\vartheta\rho^{2 - \vartheta},
 \qquad j + |\alpha| \leq 2, \quad |\alpha| \leq 1.
\end{equation}
Since \(\Theta_{\rho, \xi, \varepsilon} = \rho^{\vartheta - 2}S_{\rho, \xi}\),
\eqref{eq:N3-Theta-derivatives} follows by the product rule.
For \(|\alpha| = 0\) this choice gives \(p > 3\).
Thus on each \(\Omega_{1} \Subset \Omega\) the interior \(W^{2, p}\) estimate gives, for \(j = 0, 1\),
\[
 \|\nabla_{x}\mathcal{L}_{\rho}^{j} S_{\rho, \xi}\|_{L^{\infty}(\Omega_{1})}
 \leq C_{\vartheta, \Omega_{1}}\rho^{2 - \vartheta}.
\]

Near \(K\), where \(|x - \xi| \geq d/2\), \eqref{eq:N3-D-explicit} yields
the bound \(C\rho^{2}(1 + |\log\rho|)\) for the source in \eqref{eq:N3-S-equation}
and for the \(C^{2}\) norm of the boundary data, also after
\(\mathcal{L}_{\rho}\) or \(\nabla_{\xi}\).
Local \(W^{2, p}\) estimates up to the boundary with \(p > 3\)
and \eqref{eq:N3-S-parameter-derivatives} now give
\[
 \|S_{\rho, \xi}\|_{C^{1}(K)}
 +\|\mathcal{L}_{\rho}S_{\rho, \xi}\|_{C^{1}(K)}
 +\|\nabla_{\xi}S_{\rho, \xi}\|_{C^{1}(K)} \leq C\rho^{2 - \vartheta}.
\]
On the same set,
\[
 W_{\rho, \xi}
 = \gamma_{3}\rho^{1/2}\Gamma(\cdot - \xi) + O_{C^{1}(K)}(\rho^{5/2}).
\]
The remainder has the same bound after \(\mathcal{L}_{\rho}\) or
\(\partial_{\xi_{j}}\), by \eqref{eq:N3-bubble-definition}.
Combining these estimates with \eqref{eq:N3-D-explicit} gives
\eqref{eq:N3-P-tail-detailed}--\eqref{eq:N3-Zj-tail-detailed}.
\end{proof}

Differentiating at fixed \(x\) in \eqref{eq:N3-single-bubble-kernels}
gives the rescaled functions
\[
 \Psi^{0}(z) = -\frac{1}{2}U(z) - z\cdot\nabla U(z)
 = \frac{\alpha_{3}(|z|^{2} - 1)}{2(1 + |z|^{2})^{3/2}},
 \qquad
 \Psi^{j}(z) = -\partial_{j}U(z), \quad j = 1, 2, 3.
\]
Then
\(\psi_{\rho, \xi}^{k}(\xi + \rho z) = \rho^{-1/2}\Psi^{k}(z)\)
for \(k = 0, 1, 2, 3\).  Lemmas~\ref{lem:N3-H-diagonal}
and~\ref{lem:N3-second-projection} imply, for \(|z| \leq r_{0}/\rho\),
\begin{align}
 P_{\varepsilon} W_{\rho, \xi}(\xi + \rho z)
= {}&\rho^{-1/2}U(z) - \gamma_{3}\rho^{1/2}g_{\varepsilon}(\xi)
 -\frac{\gamma_{3}}{2}\rho^{3/2}\nabla g_{\varepsilon}(\xi)\cdot z
 \nonumber\\
 &-\frac{\gamma_{3}\varepsilon}{8\pi}\rho^{3/2}|z|
 +\rho^{3/2}D_{\varepsilon}(z)
 +O\bigl(\rho^{5/2 - \vartheta}(1 + |z|^{2})\bigr),
 \label{eq:N3-core-P-expansion}\\
 Z_{\rho, \xi}^{0}(\xi + \rho z)
= {}&\rho^{-1/2}\Psi^{0}(z) - \frac{\gamma_{3}}{2}\rho^{1/2}g_{\varepsilon}(\xi)
 +\rho^{3/2}\mathcal{D}_{0, \varepsilon, \xi}(z)
 \nonumber\\
 &+O\bigl(\rho^{5/2 - \vartheta}(1 + |z|^{2})\bigr),
 \label{eq:N3-core-Z0-expansion}\\
 Z_{\rho, \xi}^{j}(\xi + \rho z)
= {}&\rho^{-1/2}\Psi^{j}(z)
 -\rho^{3/2}\left[\gamma_{3}(D_{2}H_{\varepsilon})_{j}(\xi + \rho z, \xi)
 +\partial_{j}D_{\varepsilon}(z)\right]
 \nonumber\\
 &+O\bigl(\rho^{5/2 - \vartheta}(1 + |z|)\bigr),
 \label{eq:N3-core-Zj-expansion}
\end{align}
where, with \(D_{\varepsilon}\) given by \eqref{eq:N3-D-explicit},
\[
 \mathcal{D}_{0, \varepsilon, \xi}(z)
 = \tfrac{3}{2}D_{\varepsilon}(z) - z\cdot\nabla D_{\varepsilon}(z)
  -\tfrac{\gamma_{3}}{4}\nabla g_{\varepsilon}(\xi)\cdot z
  -\tfrac{\gamma_{3}\varepsilon}{16\pi}|z|.
\]
At \(z = 0\) we interpret \(z\cdot\nabla D_{\varepsilon}(z)\) by continuity,
since \(rD_{\varepsilon}'(r) \rightarrow 0\) as \(r\downarrow 0\).
In the scale derivative the \(O(\rho^{2}|z|^{2})\) Taylor remainder of
\(H_{\varepsilon}(\xi + \rho z, \xi)\) contributes
\(O(\rho^{5/2}|z|^{2})\), as allowed in \eqref{eq:N3-core-Z0-expansion}.
In the translation derivative the second argument of \(H_{\varepsilon}\)
varies at fixed \(x\). Thus, for \(z \neq 0\),
\[
 \begin{aligned}
 &\gamma_{3}(D_{2}H_{\varepsilon})_{j}(\xi + \rho z, \xi) + \partial_{j}D_{\varepsilon}(z)\\
 &\qquad = \gamma_{3}(D_{2}K_{\varepsilon})_{j}(\xi + \rho z, \xi)
 +\left(d_{\varepsilon}'(|z|) - \frac{\varepsilon\alpha_{3}}{2}\right)\frac{z_{j}}{|z|}.
 \end{aligned}
\]
By \eqref{eq:N3-D-radial-representation},
\(d_{\varepsilon}'(|z|) - \varepsilon\alpha_{3}/2 = O(|z|)\).
Thus the bracket in \eqref{eq:N3-core-Zj-expansion} extends continuously
to \(z = 0\), with value \((\gamma_{3}/2)\partial_{j}g_{\varepsilon}(\xi)\).
In \(\mathcal{D}_{0, \varepsilon, \xi}\) the linear radial terms cancel since
\((3/2 - 1)\varepsilon\alpha_{3}/2 = \gamma_{3}\varepsilon/(16\pi)\).
Together with \eqref{eq:N3-D-explicit} this gives
\[
 |\mathcal{D}_{0, \varepsilon, \xi}(z)| \leq C(1 + |z|), \qquad
 |\nabla_{z}\mathcal{D}_{0, \varepsilon, \xi}(z)| \leq C .
\]

\subsection{Integral estimates and the approximate kernel}

If \((\ell_{1}, \ell_{2})\) or \((\widehat\ell_{1}, \widehat\ell_{2})\)
stays in a compact subset of \((0, \infty)^{2}\), both widths are
comparable to \(\rho = \max\{\rho_{1}, \rho_{2}\}\).
Taking \(2r_{0} < d_{0}\), we have \(P_{\varepsilon}W_{\rho_{l}, \xi_{l}}
= O(\rho^{1/2})\) on \(B(\xi_{i}, r_{0})\) for \(l \ne i\)
by \eqref{eq:N3-P-tail-detailed}.

\begin{Lem}
\label{lem:N3-integral-estimates}
Assume \(c_{0}\rho \leq \rho_{i} \leq C_{0}\rho\), \(i = 1, 2\), and
\(|\xi_{1} - \xi_{2}| \geq d_{0}\).  Put
\(L_{\rho} = 1 + |\log\rho|\).  Then
\begin{align}
 \|P_{\varepsilon} W_{\rho_{i}, \xi_{i}}\|_{3}
 +\|Z_{i}^{0}\|_{3}
 &\leq C\rho^{1/2}L_{\rho}^{1/3},
 \label{eq:N3-L3-estimates}\\
 \|P_{\varepsilon} W_{\rho_{i}, \xi_{i}}\|_{q}
 +\|Z_{i}^{0}\|_{q}
 &\leq C_{q}\rho^{1/2}, \qquad 1 \leq q < 3,
 \label{eq:N3-Lq-below3}\\
 \|Z_{i}^{j}\|_{3/2}
 &\leq C\rho^{3/2}L_{\rho}^{2/3},
 \qquad
 \|Z_{i}^{j}\|_{6/5} \leq C\rho^{3/2},
 \label{eq:N3-translation-Lp-sharp}
\end{align}
for \(j = 1, 2, 3\).  If \(l \neq i\), then
\begin{align}
 \|P_{\varepsilon} W_{\rho_{l}, \xi_{l}}Z_{i}^{0}\|_{6/5}
 +\|P_{\varepsilon} W_{\rho_{i}, \xi_{i}}Z_{i}^{0}\|_{6/5}
 &\leq C\rho,
 \label{eq:N3-product-scale-Lp}\\
 \|P_{\varepsilon} W_{\rho_{l}, \xi_{l}}Z_{i}^{j}\|_{6/5}
 &\leq C\rho^{2},
 \label{eq:N3-product-trans-smooth}\\
 \int_{B(\xi_{i}, r_{0})}
 |P_{\varepsilon} W_{\rho_{i}, \xi_{i}}Z_{i}^{j}|
 &\leq C\rho^{2}L_{\rho},
 \label{eq:N3-product-trans-L1}\\
 \|P_{\varepsilon} W_{\rho_{i}, \xi_{i}}Z_{i}^{j}\|_{L^{6/5}(\Omega \setminus B(\xi_{i}, r_{0}))}
 &\leq C\rho^{2}.
 \label{eq:N3-product-trans-away}
\end{align}
Moreover, for the single-bubble kernels in
\eqref{eq:N3-single-bubble-kernels},
\begin{equation}\label{eq:N3-kernel-defect-o1}
 \left\|5(P_{\varepsilon} W_{\rho, \xi})^{4}Z_{\rho, \xi}^{k}
 -5W_{\rho, \xi}^{4}\psi_{\rho, \xi}^{k}\right\|_{6/5} = o(1),
 \qquad k = 0, 1, 2, 3.
\end{equation}
Finally,
\begin{equation}\label{eq:N3-Gram-detailed}
 (Z_{i}^{h}, Z_{i}^{k})_{\varepsilon} = m_{h}\delta_{hk} + o(1),
 \qquad m_{h} = 5\int_{\mathbb{R}^{3}}U^{4}(\Psi^{h})^{2} > 0,
\end{equation}
whereas \((Z_{i}^{h}, Z_{l}^{k})_{\varepsilon} = o(1)\) for \(i \ne l\).
With the normalization in \eqref{eq:N3-single-bubble-kernels},
radial integration gives
\begin{equation}\label{eq:N3-Gram-explicit}
 m_{0} = m_{1} = m_{2} = m_{3} = \frac{15\sqrt3\,\pi^{2}}{64}.
\end{equation}
\end{Lem}

\begin{proof}
The pointwise bounds following from Lemma~\ref{lem:N3-second-projection} are
\begin{equation}\label{eq:N3-basic-pointwise}
\begin{aligned}
 |P_{\varepsilon} W_{\rho, \xi}(x)| + |Z_{\rho, \xi}^{0}(x)|
 &\leq C\frac{\rho^{1/2}}{\rho + |x - \xi|}, \\
 |Z_{\rho, \xi}^{j}(x)|
 &\leq C\frac{\rho^{3/2}}{(\rho + |x - \xi|)^{2}}
 +C\rho^{3/2}.
\end{aligned}
\end{equation}
Both logarithms in \eqref{eq:N3-L3-estimates} and
\eqref{eq:N3-translation-Lp-sharp} come from
\[
 \int_{0}^{\operatorname{diam}(\Omega)}\frac{r^{2}}{(\rho + r)^{3}}\,dr
 \leq C + \int_{\rho}^{\operatorname{diam}(\Omega)}\frac{dr}{r}
 \leq C L_{\rho}.
\]
Its prefactor is \(C\rho^{3/2}\) for the cubes of the projected bubble
and scale kernel, and \(C\rho^{9/4}\) for \(|Z_{i}^{j}|^{3/2}\).
For \eqref{eq:N3-Lq-below3} and the \(L^{6/5}\) bound on \(Z_{i}^{j}\),
the powers of \(\rho + r\) in the denominator are \(q < 3\) and
\(12/5 < 3\), respectively, so the radial integrals are bounded.

H\"older's inequality with both factors in \(L^{12/5}\) gives
\eqref{eq:N3-product-scale-Lp} by \eqref{eq:N3-Lq-below3}.
If \(l \neq i\), use \(|P_{\varepsilon}W_{\rho_{l}, \xi_{l}}| \leq C\rho^{1/2}\)
in \(B(\xi_{i}, r_{0})\) and \(|Z_{i}^{j}| \leq C\rho^{3/2}\) outside it.
Adding the bounds on the two regions gives \eqref{eq:N3-product-trans-smooth},
\[
 \|P_{\varepsilon}W_{\rho_{l}, \xi_{l}}Z_{i}^{j}\|_{6/5}
 \leq C\rho^{1/2}\|Z_{i}^{j}\|_{6/5}
 +C\rho^{3/2}\|P_{\varepsilon}W_{\rho_{l}, \xi_{l}}\|_{6/5}
 \leq C\rho^{2}.
\]
At the same center \eqref{eq:N3-basic-pointwise} gives
\(|P_{\varepsilon}W_{\rho_{i}, \xi_{i}}Z_{i}^{j}|
 \leq C\rho^{2}(\rho + |x - \xi_{i}|)^{-3}\).
The preceding logarithmic integral yields \eqref{eq:N3-product-trans-L1}
inside the ball, and \(|x - \xi_{i}| \geq r_{0}\) gives
\eqref{eq:N3-product-trans-away} outside.

For \eqref{eq:N3-kernel-defect-o1}, set \(x = \xi + \rho z\) and
extend the rescaled functions by zero outside \(\rho^{-1}(\Omega - \xi)\).
By \eqref{eq:N3-core-P-expansion}--\eqref{eq:N3-core-Zj-expansion},
\[
 \rho^{5/2}\bigl((P_{\varepsilon}W_{\rho, \xi})^{4}Z_{\rho, \xi}^{k}
   - W_{\rho, \xi}^{4}\psi_{\rho, \xi}^{k}\bigr)(\xi+\rho z)
 \longrightarrow 0
\]
on fixed balls. Both products are bounded by \(C(1 + |z|)^{-5}\)
by \eqref{eq:N3-basic-pointwise}. Dominated convergence applies
in \(L^{6/5}\), whose norm is unchanged since \(dx = (\rho^{5/2})^{6/5}\,dz\).

Applying \(\rho_{i}\partial_{p_{h}}\) to \eqref{eq:N3-Peps-def}
and testing with \(Z_{l}^{k}\) gives, by \eqref{eq:N3-single-bubble-kernels},
\[
 \begin{aligned}
 (Z_{i}^{h}, Z_{l}^{k})_{\varepsilon}
 &= 5\int_{\Omega} W_{\rho_{i}, \xi_{i}}^{4}\psi_{i}^{h} Z_{l}^{k}\\
 &= 5\int_{\rho_{i}^{-1}(\Omega - \xi_{i})}
 U^{4}\Psi^{h}\,\rho_{i}^{1/2}Z_{l}^{k}(\xi_{i} + \rho_{i} z)\,dz.
 \end{aligned}
\]
By comparability of the scales and separation of the centers,
\(\rho_{i}^{1/2}Z_{l}^{k}(\xi_{i} + \rho_{i} z)\) is uniformly bounded
and converges to \(\delta_{il}\Psi^{k}(z)\). Since \(U^{4}\Psi^{h} \in L^{1}\),
the limit of the integral is \(5\delta_{il}\int_{\mathbb{R}^{3}}U^{4}\Psi^{h}\Psi^{k}\),
which vanishes for \(h \neq k\) by parity.
\end{proof}

\subsection{The scalar reduced energy to second order}

Let \(U_{\rho, \xi} = P_{\varepsilon} W_{\rho, \xi}\). For \(v \in H^{1}_{0}(\Omega)\), set
\[
 \mathcal{E}_{\varepsilon}(v) = \frac{1}{2}\|v\|_{\varepsilon}^{2} - \frac{1}{6}\int_{\Omega} v^{6}.
\]
Del Pino, Dolbeault and Musso derived the scalar energy expansion with
its differentiated remainder \cite[Lemma~2.1]{DelPinoDolbeaultMusso04},
also given in \cite[Lemma~2.4]{MussoSalazar18}. We evaluate its
coefficients for our normalization of the Green function. When
\(\gamma \neq 0\) is fixed and both widths are comparable to \(t\),
the \(\varepsilon\rho^{2}\) term contributes to the scale projection at
the same order as the interaction.

\begin{Prop}
\label{prop:N3-scalar-energy}
For every \(0 < \vartheta < 1/2\), uniformly for
\(\varepsilon \in I_{0}\), \(\xi \in \Omega_{0}\), and \(\rho \rightarrow 0\),
\begin{equation}\label{eq:N3-scalar-energy-expansion}
 \mathcal{E}_{\varepsilon}(U_{\rho, \xi})
 = \mathcal{A}_{0} + \mathcal{A}_{1}\rho g_{\varepsilon}(\xi) + \mathcal{A}_{2}\varepsilon\rho^{2}
 -\mathcal{A}_{3}\rho^{2}g_{\varepsilon}(\xi)^{2}
 +O_*(\rho^{3 - \vartheta}),
\end{equation}
where
\begin{align}
 \mathcal{A}_{0}&= \frac{1}{3}\int_{\mathbb{R}^{3}}U^{6}
      = \frac{\sqrt3\,\pi^{2}}{4},
 \label{eq:N3-A0}\\
 \mathcal{A}_{1}&= 2\pi3^{1/4}\int_{\mathbb{R}^{3}}U^{5}
      = 8\sqrt3\,\pi^{2},
 \label{eq:N3-A1}\\
 \mathcal{A}_{2}&= \frac{3^{1/4}}2\int_{\mathbb{R}^{3}}
 \left[U(z)\left(\frac{1}{|z|} - \frac{1}{\sqrt{1 + |z|^{2}}}\right)
 +\frac{1}{2}U(z)^{5}|z|\right]dz
      = \sqrt3\,\pi^{2},
 \label{eq:N3-A2}\\
 \mathcal{A}_{3}&= 40\pi^{2} 3^{1/2}\int_{\mathbb{R}^{3}}U^{4}
      = 120\sqrt3\,\pi^{4}.
 \label{eq:N3-A3}
\end{align}
Here \(O_*\) means that
\begin{equation}\label{eq:N3-energy-remainder-derivatives}
 \left|(\rho\partial_{\rho})^{j}\partial_{\xi}^{\alpha}
 O_*(\rho^{3 - \vartheta})\right|
 \leq C\rho^{3 - \vartheta},
 \qquad j + |\alpha| \leq 2,
 \quad j = 0, 1, 2,
 \quad |\alpha| \leq 1.
\end{equation}
\end{Prop}

\begin{proof}
We use Lemma~\ref{lem:N3-second-projection} with \(\vartheta/4\) so that
the logarithms from radial integration are absorbed in \(\rho^{3 - \vartheta}\).
Write \(W = W_{\rho, \xi}\) and \(\pi = U_{\rho, \xi} - W\).
Testing \eqref{eq:N3-Peps-def} with \(U_{\rho, \xi}\) yields
\[
 \mathcal{E}_{\varepsilon}(U_{\rho, \xi})
 = \frac{1}{2}\int_{\Omega}W^{5}(W + \pi)
   -\frac{1}{6}\int_{\Omega}(W + \pi)^{6}.
\]
Collecting the terms of degree at most two in \(\pi\) gives
\begin{equation}\label{eq:N3-energy-decomposition}
\begin{aligned}
 \mathcal{E}_{\varepsilon}(U_{\rho, \xi})
= {}&\frac{1}{3}\int_{\mathbb{R}^{3}}W^{6}
 -\frac{1}{2}\int_{\Omega} W^{5}\pi
 -\frac{5}{2}\int_{\Omega} W^{4}\pi^{2} + \mathcal{R}_{1},
\end{aligned}
\end{equation}
where
\begin{equation}\label{eq:N3-R1-energy}
 |(\rho\partial_{\rho})^{j}\partial_{\xi}^{\alpha}\mathcal{R}_{1}|
 \leq C\rho^{3 - \vartheta},
 \qquad j + |\alpha| \leq 2,
 \quad |\alpha| \leq 1.
\end{equation}
To verify \eqref{eq:N3-R1-energy}, write
\[
 \mathcal{R}_{1} = -\frac{1}{3}\int_{\mathbb{R}^{3} \setminus \Omega}W^{6}
 -\frac{1}{6}\sum_{k = 3}^{6}\binom{6}{k}\int_{\Omega}W^{6 - k}\pi^{k}.
\]
Outside \(\Omega\), \(W^{6}\) and its indicated derivatives are bounded by
\(C\rho^{3}|x - \xi|^{-6}\). On \(\Omega \setminus B(\xi, r_{0})\),
both \(W\) and \(\pi\) are \(O(\rho^{1/2})\), also after differentiation
at fixed \(x\). Thus all exterior integrals, including the surface term
on \(\partial B(\xi, r_{0})\) from a center derivative, are \(O(\rho^{3})\).

In the ball keep \(h = x - \xi\) fixed. Then
\((\nabla_{x} + \nabla_{\xi})W = 0\), \(|(\rho\partial_{\rho})^{j}W| \leq CW\)
and \(|(\rho\partial_{\rho})^{j}(\nabla_{x} + \nabla_{\xi})^{\alpha}\pi|
\leq C\rho^{1/2}\) by the bounds on \(S_{\rho, \xi}\) and its interior
gradient in Lemma~\ref{lem:N3-second-projection}.
Hence the integrals for \(3 \leq k \leq 6\) and their derivatives are bounded by
\[
 C\int_{B(\xi, r_{0})}(\rho^{3/2}W^{3} + \rho^{3})
 \leq C\rho^{3}(1 + |\log\rho|).
\]

Outside \(B(\xi, r_{0})\), the linear term is again \(O_{*}(\rho^{3})\).
Inside, set \(x = \xi+\rho z\). Since
\(\int_{|z| \leq r_{0}/\rho}zU^{5}\,dz = 0\),
the gradient term in \eqref{eq:N3-core-P-expansion} drops out and we obtain
\begin{equation}\label{eq:N3-A-intermediate}
\begin{aligned}
 \int_{\Omega} W^{5}\pi
= {}&-\gamma_{3}\rho g_{\varepsilon}(\xi)
       \int_{\mathbb{R}^{3}}U^{5}\\
 &+\rho^{2}\int_{\mathbb{R}^{3}}U^{5}(z)
 \left[D_{\varepsilon}(z) - \frac{\gamma_{3}\varepsilon}{8\pi}|z|\right]dz
 +\mathcal{R}_{2}.
\end{aligned}
\end{equation}
Here \(\mathcal{R}_{2}\) includes the tails added in extending the integrals to
\(\mathbb{R}^{3}\), and
\begin{equation}\label{eq:N3-R2-energy}
 |(\rho\partial_{\rho})^{j}\partial_{\xi}^{\alpha}\mathcal{R}_{2}|
 \leq C\rho^{3 - \vartheta},
 \qquad j + |\alpha| \leq 2,
 \quad |\alpha| \leq 1.
\end{equation}
Indeed, \(U(r) \leq C/r\) and \(D_{\varepsilon}\) is bounded, so the tails contribute
\[
 O\left(\rho\int_{r_{0}/\rho}^{\infty}r^{-3}\,dr
       +\rho^{2}\int_{r_{0}/\rho}^{\infty}r^{-2}\,dr\right)
 = O(\rho^{3}).
\]
The same orders hold after two scale derivatives because
\(\rho\partial_{\rho}(r_{0}/\rho) = -r_{0}/\rho\),
\(r|U'| \leq CU\) and \(r|d_{\varepsilon}'| \leq C\).
Only the coefficients of these exterior integrals depend on \(\xi\).
Inside the ball differentiate at fixed \(h = x-\xi\) before setting
\(h = \rho z\). Then \eqref{eq:N3-H-Taylor-parameter-remainder}
bounds the center derivative of \(R_{\varepsilon}(\xi+h, \xi)\) by \(C|h|^{2}\).
Since the second moment of \(U^{5}\) on \(|z| \leq r_{0}/\rho\) is
\(O(1 + |\log\rho|)\) and \(\int_{\Omega}W^{5} = O(\rho^{1/2})\),
the two errors in the ball from \(R_{\varepsilon}\) and \(S_{\rho, \xi}\),
including the indicated derivatives, are bounded by
\[
 C\rho^{3}\int_{|z| \leq r_{0}/\rho}|z|^{2}U^{5}\,dz
 + C\rho^{5/2 - \vartheta/4}\int_{\Omega}W^{5}
 \leq C_{\vartheta}\rho^{3 - \vartheta}.
\]

To compute the coefficient of \(\rho^{2}\), use \(-\Delta U = U^{5}\)
and \eqref{eq:N3-D-equation} on \(r < |z| < R\).
The boundary terms in Green's identity are bounded by
\[
 4\pi |z|^{2}\bigl(U|d_{\varepsilon}'| + |U'|\,|d_{\varepsilon}|\bigr)
 \leq \begin{cases}
  Cr^{2}, & |z| = r \leq 1, \\
  C(1 + \log R)/R, & |z| = R \geq 1,
 \end{cases}
\]
by \eqref{eq:N3-D-decay}. Passing to the limit gives
\begin{equation}\label{eq:N3-D-identity}
 \int_{\mathbb{R}^{3}}U^{5}D_{\varepsilon}
 = -\varepsilon\alpha_{3}\int_{\mathbb{R}^{3}}
 U(z)\left(\frac{1}{|z|} - \frac{1}{\sqrt{1 + |z|^{2}}}\right)dz.
\end{equation}
Together with \eqref{eq:N3-A-intermediate}, this gives the
coefficient \(\mathcal{A}_{2}\) in the energy.

For the quadratic term we have
\begin{equation}\label{eq:N3-C-energy}
 \int_{\Omega} W^{4}\pi^{2} = \gamma_{3}^{2}\rho^{2}g_{\varepsilon}(\xi)^{2}
 \int_{\mathbb{R}^{3}}U^{4} + \mathcal{R}_{3},
\end{equation}
where \(\mathcal{R}_{3}\) satisfies the same bound as \(\mathcal{R}_{2}\)
in \eqref{eq:N3-R2-energy}. In the ball \eqref{eq:N3-second-projection}
and \eqref{eq:N3-H-Taylor-parameter-remainder} give
\(\pi + \gamma_{3}\rho^{1/2}g_{\varepsilon}(\xi)
 = O_*(\rho^{1/2}(\rho + |h|))\) at fixed \(h\).
Since \(\pi - \gamma_{3}\rho^{1/2}g_{\varepsilon}(\xi) = O_*(\rho^{1/2})\),
factoring the difference of squares gives
\[
 \begin{aligned}
 &\int_{B(\xi, r_{0})} W^{4}
      \bigl(\pi^{2} - \gamma_{3}^{2}\rho g_{\varepsilon}(\xi)^{2}\bigr)\\
 &\qquad = O_*\left(\rho^{3}
     \int_{|z| \leq r_{0}/\rho}(1 + |z|)U^{4}\,dz\right)\\
 &\qquad = O_*(\rho^{3}(1 + |\log\rho|)).
 \end{aligned}
\]
The remaining tail \(\rho^{2}\int_{|z| > r_{0}/\rho}U^{4}\,dz\)
is \(O_*(\rho^{3})\) by the same radial estimate as above.

Substituting \eqref{eq:N3-A-intermediate} and \eqref{eq:N3-C-energy}
into \eqref{eq:N3-energy-decomposition} and using
\(\gamma_{3} = 4\pi3^{1/4}\), we obtain
\eqref{eq:N3-scalar-energy-expansion} with
\eqref{eq:N3-A0}--\eqref{eq:N3-A3}.  The integrand in
\eqref{eq:N3-A2} is positive, hence \(\mathcal{A}_{2} > 0\).  The derivative estimates
follow from \eqref{eq:N3-R1-energy}, \eqref{eq:N3-R2-energy}, and their
analogues for \(\mathcal{R}_{3}\).
\end{proof}

For the \(i\)-th equation of \eqref{eq:LV-original} without coupling,
the approximation and its residual are
\[
 \mathcal{W}_{i} = \mu_{i}^{-1/4}U_{\rho_{i}, \xi_{i}},
 \qquad
 \mathcal{S}_{i} = \mathcal{W}_{i} - I_{\varepsilon}^*(\mu_{i}\mathcal{W}_{i}^{5}).
\]
For \(v \in H^{1}_{0}(\Omega)\), \eqref{eq:N3-Istar-definition} gives
\[
 (\mathcal{S}_{i}, v)_{\varepsilon}
 = \mu_{i}^{-1/4}\mathcal{E}_{\varepsilon}'(U_{\rho_{i}, \xi_{i}})[v].
\]
Taking \(v = Z_{i}^{k}\) yields
\[
 (\mathcal{S}_{i}, Z_{i}^{0})_{\varepsilon}
 = \mu_{i}^{-1/4}\rho_{i}\partial_{\rho_{i}}
 \mathcal{E}_{\varepsilon}(U_{\rho_{i}, \xi_{i}}),
 \qquad
 (\mathcal{S}_{i}, Z_{i}^{j})_{\varepsilon}
 = \mu_{i}^{-1/4}\rho_{i}\partial_{\xi_{i, j}}
 \mathcal{E}_{\varepsilon}(U_{\rho_{i}, \xi_{i}}),
\]
by the chain rule.

\begin{Cor}
\label{cor:N3-scalar-projections}
With \(m_{k}\) as in \eqref{eq:N3-Gram-detailed}, the constants in
\eqref{eq:N3-bi-definition} satisfy
\begin{equation}\label{eq:N3-scalar-constants}
 a_{i} = \frac{\mu_{i}^{-1/4}\mathcal{A}_{1}}{m_{0}}
     = \frac{\mu_{i}^{-1/4}\mathcal{A}_{1}}{m_{j}},
 \qquad
 \frac{a_{i}}{4} = \frac{2\mu_{i}^{-1/4}\mathcal{A}_{2}}{m_{0}}.
\end{equation}
Indeed, \eqref{eq:N3-A1}--\eqref{eq:N3-A2} and
\eqref{eq:N3-Gram-explicit} give
\begin{equation}\label{eq:N3-scalar-constants-explicit}
 a_{i} = \frac{512}{15}\mu_{i}^{-1/4},
 \qquad \frac{a_{i}}{4} = \frac{128}{15}\mu_{i}^{-1/4}.
\end{equation}
Thus the scale and translation equations have the same coefficient
\(a_{i}\). By \eqref{eq:N3-transition-data} and \eqref{eq:N3-scalar-zero},
\(A_{i}/b_{i} = -4\kappa_{i}/\varepsilon_{0}\), independently of \(\mu_{i}\).
Uniformly as \(\rho_{i} \rightarrow 0\) and \(g_{\varepsilon}(\xi_{i}) \rightarrow 0\),
\begin{align}
 \rho_{i}^{-1}m_{0}^{-1}(\mathcal{S}_{i}, Z_{i}^{0})_{\varepsilon}
 &= a_{i} g_{\varepsilon}(\xi_{i}) + \frac{a_{i}}{4}\varepsilon\rho_{i}
 +O\bigl(\rho_{i} g_{\varepsilon}(\xi_{i})^{2} + \rho_{i}^{2 - \vartheta}\bigr),
 \label{eq:N3-scalar-scale-full}\\
 \rho_{i}^{-2}m_{j}^{-1}(\mathcal{S}_{i}, Z_{i}^{j})_{\varepsilon}
 &= a_{i}\bigl(\nabla g_{\varepsilon}(\xi_{i})\bigr)_{j}
 +O\bigl(\rho_{i}|g_{\varepsilon}(\xi_{i})|\,|\nabla g_{\varepsilon}(\xi_{i})|
       +\rho_{i}^{2 - \vartheta}\bigr).
 \label{eq:N3-scalar-position-full}
\end{align}
Both errors are \(o(|\sigma|)\) if \(\xi_{i} = \bar\xi_{i} + O(|\sigma|)\)
and \(\rho_{i} = O(|\sigma|)\).
\end{Cor}

\begin{proof}
The two normalizations reduce the energy derivatives to
\(\partial_{\rho_{i}}\) and \(\rho_{i}^{-1}\partial_{\xi_{i, j}}\), respectively,
up to the constant factors \(\mu_{i}^{-1/4}/m_{k}\).
Applying them to \(-\mathcal{A}_{3}\rho_{i}^{2}g_{\varepsilon}(\xi_{i})^{2}\) gives
the first error in each formula, and \eqref{eq:N3-energy-remainder-derivatives}
gives the second. For bounded \(\eta_{i}\), we have
\(\xi_{i} = \bar\xi_{i} + \sigma\eta_{i}\).
By \eqref{eq:N3-scalar-data} and Lemma~\ref{lem:N3-H-diagonal},
\(g_{\varepsilon}(\xi_{i}), \nabla g_{\varepsilon}(\xi_{i}) = O(|\sigma|)\).
Thus for \(\rho_{i} = O(|\sigma|)\) the errors are
\(O(|\sigma|^{3} + |\sigma|^{2-\vartheta})\).
If \(\ell_{i}\) is bounded then \(\rho_{i} = |\sigma|\ell_{i}^{2} = O(|\sigma|)\).
If \(h \geq Q > 0\) and \(\widehat\ell_{i}\) is bounded, then
\(\rho_{i} = |\sigma|h^{-2}\widehat\ell_{i}^{2} \leq C Q^{-2}|\sigma|\).
\end{proof}

\subsection{The scale projections at zero spectral parameter}

As \(\varepsilon \to 0\), \(g_{\varepsilon}\) stays positive
on compact subsets of \(\Omega\). The interaction cannot cancel its
contribution to the scale equations, even for noncomparable widths.

\begin{Prop}\label{prop:N3-obstruction}
Let \(0 \leq \varepsilon_{n} \rightarrow 0\), let \(|\beta_{n}| \leq B\), and let
\(\xi_{i, n}\) remain in a fixed compact subset of \(\Omega\), with
\(|\xi_{1, n} - \xi_{2, n}| \geq d > 0\) and \(\rho_{i, n} \rightarrow 0\).  Set
\[
 \mathcal{W}_{i, n} = \mu_{i}^{-1/4}P_{\varepsilon_{n}}W_{\rho_{i, n}, \xi_{i, n}},
 \qquad
 Z_{i, n}^{0} = \rho_{i, n}\partial_{\rho_{i, n}}
 P_{\varepsilon_{n}}W_{\rho_{i, n}, \xi_{i, n}}.
\]
Define the residual of this approximate pair by
\[
 \mathcal{R}_{i, n} = \mathcal{W}_{i, n} - I_{\varepsilon_{n}}^*\bigl(
 \mu_{i}\mathcal{W}_{i, n}^{5} + \beta_{n}\mathcal{W}_{i, n}\mathcal{W}_{l, n}\bigr),
 \qquad l \neq i.
\]
Then, with \(a_{i} > 0\) and \(m_{0} > 0\) defined in
\eqref{eq:N3-scalar-constants} and \eqref{eq:N3-Gram-detailed},
\[
 \rho_{i, n}^{-1}m_{0}^{-1}
 \bigl(\mathcal{R}_{i, n}, Z_{i, n}^{0}\bigr)_{\varepsilon_{n}}
 = a_{i} g_{\varepsilon_{n}}(\xi_{i, n}) + o(1),
\]
uniformly for \(i = 1, 2\). Both projections stay bounded away from
zero for large \(n\). Thus no correction which changes each normalized
projection by \(o(1)\) can turn this pair into a solution of
\eqref{eq:LV-original}.
\end{Prop}

\begin{proof}[Proof of Proposition~\ref{prop:N3-obstruction}]
Proposition~\ref{prop:N3-scalar-energy} extends to
\(0 \leq \varepsilon \leq \varepsilon_{*} < \lambda_{1}(\Omega)\).
Indeed, the coercivity constant is at least
\(1-\varepsilon_{*}/\lambda_{1}(\Omega) > 0\),
\(\cos(\sqrt{\varepsilon}\,r)\) is analytic in \(\varepsilon\) at zero,
and \(D_{\varepsilon}\) is linear in \(\varepsilon\).
Put \(\mathcal{S}_{i, n} = \mathcal{W}_{i, n}
 - I_{\varepsilon_{n}}^*(\mu_{i}\mathcal{W}_{i, n}^{5})\).
Since \(g_{\varepsilon_{n}}(\xi_{i, n})\) is bounded, the scale derivative in
\eqref{eq:N3-scalar-energy-expansion} gives
\[
 \begin{aligned}
 \rho_{i, n}^{-1}m_{0}^{-1}
 (\mathcal{S}_{i, n}, Z_{i, n}^{0})_{\varepsilon_{n}}
 &= \frac{\mu_{i}^{-1/4}}{m_{0}}\partial_{\rho_{i, n}}
 \mathcal{E}_{\varepsilon_{n}}(U_{\rho_{i, n}, \xi_{i, n}})\\
 &= a_{i} g_{\varepsilon_{n}}(\xi_{i, n}) + O(\rho_{i, n}).
 \end{aligned}
\]

On \(\Omega \cap B(\xi_{i, n}, d/3)\) we have
\(|\mathcal{W}_{l, n}| \leq C\rho_{l, n}^{1/2}\) for \(l \neq i\), and
\[
 \int_{\Omega}|\mathcal{W}_{i, n}Z_{i, n}^{0}|
 \leq \|\mathcal{W}_{i, n}\|_{2}\|Z_{i, n}^{0}\|_{2}
 \leq C\rho_{i, n}
\]
by \eqref{eq:N3-basic-pointwise}. On the complement,
\(|\mathcal{W}_{i, n}Z_{i, n}^{0}| \leq C\rho_{i, n}\), while
\(\|\mathcal{W}_{l, n}\|_{1} \leq C\rho_{l, n}^{1/2}\).
Thus, independently of \(\rho_{l, n}/\rho_{i, n}\),
\[
 \rho_{i, n}^{-1}
 \left|\int_{\Omega}
 \mathcal{W}_{i, n}\mathcal{W}_{l, n}Z_{i, n}^{0}\right|
 \leq C\rho_{l, n}^{1/2}.
\]
Multiplication by \(|\beta_{n}| \leq B\) gives \(o(1)\), as required.

Finally \(H_{0}(\cdot, y)\) is harmonic with boundary values
\(\Gamma(\cdot - y) > 0\), so \(g_{0}(y) = H_{0}(y, y) > 0\).
By continuity up to \(\varepsilon = 0\) and compactness of the center set,
\(\min_{i}g_{\varepsilon_{n}}(\xi_{i, n}) \geq c > 0\) for all large \(n\).
Since \(a_{i} > 0\), an \(o(1)\) correction to the normalized equations
cannot cancel either scale projection.
\end{proof}

\section{The projected equation: energy and weighted estimates}
\label{sec:projection-aux}

\subsection{The choice of parameters and the projected equation}

Return to \(\varepsilon = \varepsilon_{0}+\sigma\), \(t = |\sigma| > 0\).
We first fix the widths and centers in
\eqref{eq:N3-scale-coordinates}--\eqref{eq:N3-center-coordinate}.
For \(0 < c_{0} < C_{0}\) and \(B, Q > 0\) consider
\begin{align}
 \mathcal{P}_{1}:\quad
 &\rho_{i} = t\ell_{i}^{2},
 \quad c_{0} \leq \ell_{i} \leq C_{0},
 \quad \xi_{i} = \bar\xi_{i} + \sigma\eta_{i},
 \quad |\eta_{i}| \leq C_{0},
 \quad |\beta| \leq C_{0}|\sigma|^{1/2};
 \label{eq:N3-box-ct}\\
 \mathcal{P}_{2}(B, Q):\quad
 &\rho_{i} = (t/|\beta|)^{2}\widehat\ell_{i}^{2},
 \quad c_{0} \leq \widehat\ell_{i} \leq C_{0},
 \quad \xi_{i} = \bar\xi_{i} + \sigma\eta_{i},
 \quad |\eta_{i}| \leq C_{0}, \nonumber\\
 &0 < |\beta| \leq B,
 \quad \operatorname{sgn}\sigma = -\operatorname{sgn}\beta,
 \quad h = \frac{|\beta|}{|\sigma|^{1/2}} \geq Q.
 \label{eq:N3-box-strong}
\end{align}
In the critical box \(\mathcal{P}_{1}\), all three terms of the
width equations can be comparable when \(|\beta|\) is of order
\(\sqrt t\), but \(\beta = o(\sqrt t)\) is also allowed.
In the strong box \(\mathcal{P}_{2}(B, Q)\), \(h\) may tend to
infinity. The widths satisfy
\begin{align}
 c_*|\sigma| \leq \rho_{i} \leq C_*|\sigma|
 &\quad\hbox{in }\mathcal{P}_{1},
 \label{eq:N3-box-rho-ct-bounds}\\
 c_*(t/|\beta|)^{2} \leq \rho_{i} \leq C_*(t/|\beta|)^{2}
 &\quad\hbox{in }\mathcal{P}_{2}(B, Q).
 \label{eq:N3-box-rho-strong-bounds}
\end{align}
In the strong box,
\begin{equation}\label{eq:N3-strong-box-relations}
 (t/|\beta|)^{2} = \frac{|\sigma|}{h^{2}}
 \leq Q^{-2}|\sigma|.
\end{equation}
The upper bound \(|\beta| \leq B\) also gives
\begin{equation}\label{eq:N3-strong-rho-two-sided-sigma}
 c_{B}|\sigma|^{2} \leq \rho_{i} \leq C_{Q}|\sigma|,
 \qquad i = 1, 2,
\end{equation}
with constants depending on the box. In both cases
\(\delta = \max\{\rho_{1}, \rho_{2}\}\) satisfies
\begin{equation}\label{eq:N3-delta-rho-bounds}
 c_*\rho_{i} \leq \delta \leq C_*\rho_{i},
 \qquad i = 1, 2.
\end{equation}
Write \(W_{i} = W_{\rho_{i}, \xi_{i}}\) and
\(\mathcal{W}_{i} = \mu_{i}^{-1/4}P_{\varepsilon} W_{i}\). Since the sign of the
corrected approximation is not yet known, we start with the truncated system
\begin{equation}\label{eq:N3-truncated-detailed}
 -\Delta w_{i} - \varepsilon w_{i} = \mu_{i}(w_{i}^+)^{5} + \beta w_{i}^+w_{l}^+,
 \qquad l \neq i.
\end{equation}
Here \(w_{i} \in H^{1}_{0}(\Omega)\) and \(w_{i}^{+} = \max\{w_{i}, 0\}\).
After applying the Dirichlet inverse we write the residual as
\begin{equation}\label{eq:N3-residual-operator-detailed}
 \mathcal{E}_{i}(v) = v_{i} - I_{\varepsilon}^*
 \left(\mu_{i}(v_{i}^+)^{5} + \beta v_{i}^+v_{l}^+\right).
\end{equation}
For the projected modes \(Z_{i}^{k}\) in \eqref{eq:N3-single-bubble-kernels}, put
\[
 K_{i} =\operatorname{span}\{Z_{i}^{0}, Z_{i}^{1}, Z_{i}^{2}, Z_{i}^{3}\},
 \qquad
 K_{i}^\perp  = \{v \in H^{1}_{0}(\Omega):(v, Z_{i}^{k})_{\varepsilon} = 0,
 \ k = 0, 1, 2, 3\},
\]
and denote the respective orthogonal projections for the inner product
\eqref{eq:N3-energy-product} by \(\Pi_{i}\) and \(\Pi_{i}^\perp \).
Writing \(K^\perp = K_{1}^\perp \times K_{2}^\perp \),
\(\Pi^\perp = (\Pi_{1}^\perp , \Pi_{2}^\perp )\) and
\(\mathcal{W} = (\mathcal{W}_{1}, \mathcal{W}_{2})\), we first solve
\[
 \Pi^{\perp}\mathcal{E}(\mathcal{W} + \phi) = 0, \qquad \phi \in K^{\perp}.
\]
The remaining equations require the residual to be orthogonal to
each \(Z_{i}^{k}\) in its component. Since \(\mathcal{W}_{i} > 0\) in
\(\Omega\), we take as the linear part of the projected equation
\begin{equation}\label{eq:N3-linear-operator-detailed}
 \mathcal{L}_{i}(\phi)
 = \Pi_{i}^\perp \Big[\phi_{i} - I_{\varepsilon}^*\big(5\mu_{i}\mathcal{W}_{i}^{4}\phi_{i}
 +\beta\mathcal{W}_{l}\phi_{i} + \beta\mathcal{W}_{i}\phi_{l}\big)\Big].
\end{equation}
For \(m, n \in \{1, 2\}\), H\"older's inequality and
\eqref{eq:N3-Lq-below3} give
\[
 \|\beta\mathcal{W}_{m}\phi_{n}\|_{6/5}
 \leq |\beta|\|\mathcal{W}_{m}\|_{12/5}\|\phi_{n}\|_{12/5}
 \leq C|\beta|\delta^{1/2}\|\phi_{n}\|_{\varepsilon}.
\]
In \(\mathcal{P}_{1}\) both \(|\beta|\) and \(\delta^{1/2}\)
are \(O(t^{1/2})\), while in \(\mathcal{P}_{2}(B, Q)\) we have
\(\delta^{1/2} \leq Ct/|\beta|\). Thus \(|\beta|\delta^{1/2} \leq Ct\)
even when \(\beta \ne 0\) is fixed.

\subsection{Uniform invertibility in the energy space}

\begin{Lem}
\label{lem:N3-projected-inverse}
For each of the boxes \eqref{eq:N3-box-ct} and
\eqref{eq:N3-box-strong}, there exist \(c, \sigma_{0} > 0\) such that
\begin{equation}\label{eq:N3-energy-inverse-estimate}
 \|\mathcal{L}(\phi)\|_{\varepsilon} \geq c\|\phi\|_{\varepsilon},
 \qquad \phi \in K^\perp ,
 \qquad 0 < |\sigma| < \sigma_{0}.
\end{equation}
Consequently \(\mathcal{L}:K^\perp  \rightarrow K^\perp \) has a uniformly bounded
inverse. In the strong box the constants may depend on \(B, Q\).
\end{Lem}

\begin{proof}
Suppose that \eqref{eq:N3-energy-inverse-estimate} fails in one of
the two boxes. Choose admissible parameters with
\(0 < |\sigma_{n}| \rightarrow 0\) and \(\phi_{n} \in K_{n}^{\perp}\) such that
\[
 \|\phi_{n}\|_{\varepsilon_{n}} = 1,
 \qquad \|\mathcal{L}_{n}\phi_{n}\|_{\varepsilon_{n}} = o(1).
\]
Suppress \(n\) and decompose the scalar residual along \(K_{i}\)
and its orthogonal complement,
\[
 \phi_{i} - I_{\varepsilon}^{*}(5\mu_{i}\mathcal{W}_{i}^{4}\phi_{i})
 = \sum_{h = 0}^{3}c_{i, h}Z_{i}^{h} + I_{\varepsilon}^{*}f_{i},
 \qquad I_{\varepsilon}^{*}f_{i} \in K_{i}^{\perp}.
\]
Projecting onto \(K_{i}^\perp \) and using \eqref{eq:N3-linear-operator-detailed}, we find
\[
 I_{\varepsilon}^{*}f_{i} = \mathcal{L}_{i}(\phi)
 +\Pi_{i}^{\perp}I_{\varepsilon}^{*}
 \bigl(\beta(\mathcal{W}_{l}\phi_{i} + \mathcal{W}_{i}\phi_{l})\bigr).
\]
Hence \eqref{eq:N3-Istar-definition} and the coupling estimate give
\[
 \langle f_{i}, Z_{i}^{k}\rangle = 0, \qquad
 \|f_{i}\|_{H^{-1}} \leq C\|I_{\varepsilon}^{*}f_{i}\|_{\varepsilon}
 \leq C\bigl(\|\mathcal{L}(\phi)\|_{\varepsilon} + t\bigr) = o(1).
\]
Applying \(-\Delta-\varepsilon\) gives
\begin{equation}\label{eq:N3-inverse-PDE}
 (-\Delta - \varepsilon)\phi_{i} - 5\mu_{i}\mathcal{W}_{i}^{4}\phi_{i}
 = \sum_{h = 0}^{3}c_{i, h}(-\Delta - \varepsilon)Z_{i}^{h} + f_{i}.
\end{equation}
Since \(5\int_{\Omega} W_{i}^{4}\psi_{i}^{k}\phi_{i}
= (\phi_{i}, Z_{i}^{k})_{\varepsilon} = 0\), testing by \(Z_{i}^{k}\) gives
\[
 \sum_{h = 0}^{3}c_{i, h}(Z_{i}^{h}, Z_{i}^{k})_{\varepsilon}
 = -5\int_{\Omega}
 \bigl[(P_{\varepsilon}W_{i})^{4}Z_{i}^{k} - W_{i}^{4}\psi_{i}^{k}\bigr]\phi_{i}.
\]
The right side is \(o(1)\|\phi_{i}\|_{6} = o(1)\) by
\eqref{eq:N3-kernel-defect-o1}. Inverting the Gram matrix in
\eqref{eq:N3-Gram-detailed} yields
\begin{equation}\label{eq:N3-inverse-multipliers-zero}
 c_{i, h} = o(1), \qquad h = 0, 1, 2, 3.
\end{equation}
Testing \eqref{eq:N3-inverse-PDE} instead by \(\phi_{i}\) eliminates
the multipliers. Summing over \(i\) and restoring the index \(n\), we get
\begin{equation}\label{eq:N3-inverse-energy-identity}
 1 = 5\sum_{i = 1}^{2}\mu_{i}
 \int_{\Omega}\mathcal{W}_{i, n}^{4}\phi_{i, n}^{2} + o(1).
\end{equation}

Rescale about each \(\xi_{i, n}\) by setting
\(\widetilde\phi_{i, n}(z)
= \rho_{i, n}^{1/2}\phi_{i, n}(\xi_{i, n} + \rho_{i, n}z)\)
and extend by zero. Since
\(\|\nabla\widetilde\phi_{i, n}\|_{2} = \|\nabla\phi_{i, n}\|_{2} \leq C\),
we may assume that \(\widetilde\phi_{i, n}\) converges weakly to
\(\widetilde\phi_{i}\) in \(D^{1, 2}(\mathbb{R}^{3})\).
By \eqref{eq:N3-basic-pointwise}, \(|P_{\varepsilon_{n}}W_{i, n}| \leq CW_{i, n}\),
so \eqref{eq:N3-inverse-energy-identity} gives
\[
 1 \leq C\sum_{i = 1}^{2}\int_{\mathbb{R}^{3}}
             U^{4}\widetilde\phi_{i, n}^{2} + o(1).
\]
To pass this lower bound to the weak limits, we prove compactness
in \(L^{2}(U^{4}\,dz)\) by stereographic projection. With
\(F(z) = (2/(1+|z|^{2}))^{1/2}\), the metric on \(\mathbb{S}^{3}\)
is \(F^{4}|dz|^{2}\) and its volume element is \(F^{6}\,dz\).
Since \(U^{4} = \tfrac{3}{4}F^{4}\) and \(-\Delta F = \tfrac{3}{4}F^{5}\),
integration by parts gives
\[
\begin{aligned}
 \int_{\mathbb{R}^{3}}|\nabla(Fv)|^{2}
 &= \int_{\mathbb{S}^{3}}\bigl(|\nabla_{\mathbb{S}^{3}}v|^{2}
                                 + \tfrac{3}{4}v^{2}\bigr), \\
 \int_{\mathbb{R}^{3}} U^{4}(Fv)^{2}
 &= \tfrac{3}{4}\int_{\mathbb{S}^{3}}v^{2}.
\end{aligned}
\]
We first take smooth \(v\) vanishing near the north pole.
These functions are dense in \(H^{1}(\mathbb{S}^{3})\). Indeed, a cutoff
equal to zero within distance \(r\) of the pole and one beyond \(2r\),
with gradient bounded by \(C/r\), has Dirichlet integral \(O(r)\).
Multiplying by this cutoff approximates every smooth function in \(H^{1}\).
Since the corresponding \(Fv\) exhaust \(C_{c}^{\infty}(\mathbb{R}^{3})\),
the first identity extends \(v \mapsto Fv\) to an isomorphism from
\(H^{1}(\mathbb{S}^{3})\) onto \(D^{1, 2}(\mathbb{R}^{3})\).
Write \(\widetilde\phi_{i, n} = Fv_{i, n}\) and \(\widetilde\phi_{i} = Fv_{i}\).
Then \(v_{i, n}\rightharpoonup v_{i}\) in \(H^{1}(\mathbb{S}^{3})\). By compactness
on the sphere, the second identity gives
\[
 \int_{\mathbb{R}^{3}}U^{4}|\widetilde\phi_{i, n} - \widetilde\phi_{i}|^{2}
 = \tfrac{3}{4}\|v_{i, n} - v_{i}\|_{L^{2}(\mathbb{S}^{3})}^{2} \longrightarrow 0.
\]
Thus \(1 \leq C\sum_{i}\int_{\mathbb{R}^{3}}U^{4}\widetilde\phi_{i}^{2}\), and at least
one \(\widetilde\phi_{i}\) is nonzero.

For \(\chi \in C_{c}^{\infty}(\mathbb{R}^{3})\), test
\eqref{eq:N3-inverse-PDE} by
\(\rho_{i, n}^{-1/2}\chi((x-\xi_{i, n})/\rho_{i, n})\),
supported in \(\Omega\) for large \(n\) since
\(\operatorname{dist}(\xi_{i, n}, \partial\Omega) \geq d_{0}\).
Its Dirichlet norm is \(\|\nabla\chi\|_{2}\), so the right side tends
to zero by \eqref{eq:N3-inverse-multipliers-zero} and
\(\|f_{i, n}\|_{H^{-1}} = o(1)\). Since
\(\varepsilon_{n}\rho_{i, n}^{2} \rightarrow 0\) and
\(\rho_{i, n}^{1/2}P_{\varepsilon_{n}}W_{i, n}(\xi_{i, n} + \rho_{i, n}z)
\rightarrow U(z)\) locally uniformly by \eqref{eq:N3-core-P-expansion},
we obtain
\[
 -\Delta\widetilde\phi_{i} = 5U^{4}\widetilde\phi_{i},
 \qquad
 \int_{\mathbb{R}^{3}} U^{4}\Psi^{k}\widetilde\phi_{i} = 0,
 \quad k = 0, 1, 2, 3.
\]
The second relation follows from the rescaled orthogonality conditions
and weak convergence in \(L^{6}\), since \(U^{4}\Psi^{k} \in L^{6/5}\).

Since \(U^{4}\widetilde\phi_{i} \in L^{6/5}(\mathbb{R}^{3})\), density allows
arbitrary test functions in \(D^{1, 2}(\mathbb{R}^{3})\). Polarizing the
two identities for \(Fv\), we obtain the scalar kernel equation on the
sphere \cite{BianchiEgnell91,Rey90} and the four moment conditions
\[
 -\Delta_{\mathbb{S}^{3}}v_{i} + \tfrac{3}{4}v_{i} = \tfrac{15}{4}v_{i},
 \qquad \int_{\mathbb{S}^{3}}v_{i}\,(\Psi^{k}/F) = 0.
\]
The functions \(\Psi^{k}/F\) are nonzero multiples of
\((|z|^{2}-1)/(1+|z|^{2})\) and \(2z_{j}/(1+|z|^{2})\).
These four coordinates on \(\mathbb{S}^{3}\) span the eigenspace
of \(-\Delta_{\mathbb{S}^{3}}\) for \(3\). Since \(v_{i}\) belongs
to this space and is orthogonal to it, both weak limits are zero,
a contradiction.

At fixed positive scales the coefficients in
\eqref{eq:N3-linear-operator-detailed} are bounded. Compactness of
\(H^{1}_{0}(\Omega) \hookrightarrow L^{2}(\Omega)\) makes \(\mathcal{L}\) a compact
perturbation of the identity on \(K^{\perp}\). Its Fredholm index is
zero, so injectivity gives surjectivity.
The uniform bound follows from \eqref{eq:N3-energy-inverse-estimate}.
\end{proof}

\subsection{A weighted estimate for the correction}\label{sec:N3-weighted-notation}

The translation equations require, in particular, an \(o(t)\)
bound near \(\xi_{i}\) on
\[
 \rho_{i}^{-2}\int_{B(\xi_{i}, r)}\mathcal{W}_{i}^{3}\phi_{i}^{2}|Z_{i}^{j}|
 \leq C\rho_{i}^{-2}\|\phi_{i}\|_{6}^{2},
\]
where \(r > 0\) is fixed and we used H\"older's inequality and the uniform \(L^{6}\)
bounds for \(\mathcal{W}_{i}\) and \(Z_{i}^{j}\).
For \(\rho_{i}\) of order \(t\), even \(\|\phi_{i}\|_{6} = O(t^{3/2})\)
would give only \(O(t)\). We seek a pointwise bound near \(\xi_{i}\).
For the scalar multibubble problem,
Musso and Salazar proved a weighted inverse estimate
\cite[Section~3, Proposition~3.1]{MussoSalazar18}. Here the two bubbles
belong to different equations, so near \(\xi_{i}\) we must also estimate
the term \(\beta\mathcal{W}_{i}\phi_{l}\) with \(l \neq i\).

Rescale both components by \(\delta = \max\{\rho_{1}, \rho_{2}\}\) and set
\[
 \Omega_{\delta} = \delta^{-1}\Omega,
 \qquad \zeta_{i} = \delta^{-1}\xi_{i},
 \qquad \varrho_{i} = \rho_{i}/\delta.
\]
Thus \(c_* \leq \varrho_{i} \leq 1\) for a constant \(c_* > 0\) determined by the
fixed parameter boxes, while
\(|\zeta_{1} - \zeta_{2}| \geq d_{0}/\delta\).  For
\(y \in \Omega_{\delta}\), set
\begin{equation}\label{eq:N3-weight-definition}
 \varpi_{i}(y) = \frac{1}{1 + |y - \zeta_{i}|},
 \qquad \varpi(y) = \varpi_{1}(y) + \varpi_{2}(y).
\end{equation}
Since \(\Omega\) is bounded, \(c\delta \leq \varpi \leq 2\). Fix
\begin{equation}\label{eq:N3-nu-range}
 0 < \nu < \frac{1}{4}.
\end{equation}
For vector functions \(\psi = (\psi_{1}, \psi_{2})\) and
\(f = (f_{1}, f_{2})\) on \(\Omega_{\delta}\), define
\begin{align}
 \|\psi\|_*
 &= \sum_{i = 1}^{2}\sup_{\Omega_{\delta}}
 \left(\varpi^{-\nu}|\psi_{i}|
       +\varpi^{-1 - \nu}|\nabla\psi_{i}|\right),
 \label{eq:N3-star-norm}\\
 \|f\|_{**}
 &= \sum_{i = 1}^{2}\sup_{\Omega_{\delta}}
 \varpi^{-2 - \nu}|f_{i}|.
 \label{eq:N3-starstar-norm}
\end{align}
For a source \(f\) and correction \(\phi\) on \(\Omega\), the
corresponding functions on \(\Omega_{\delta}\) are
\[
 \widetilde{f}_{i}(y) = \delta^{5/2}f_{i}(\delta y),
 \qquad
 \psi_{i}(y) = \delta^{1/2}\phi_{i}(\delta y).
\]

\begin{Lem}
\label{lem:N3-weighted-inverse}
Let \(f_{i} \in H^{-1}(\Omega)\) have a representative for which
\(\|\widetilde{f}\|_{**} < \infty\).  If \(\phi \in K^\perp \) solves
\begin{equation}\label{eq:N3-linear-forced-projected}
 \mathcal{L}(\phi) = \Pi^\perp I_{\varepsilon}^*f,
\end{equation}
then
\begin{equation}\label{eq:N3-weighted-linear-estimate}
 \|\phi\|_{\varepsilon} \leq C\|f\|_{H^{-1}},
 \qquad
 \|\psi\|_* \leq C\|\widetilde{f}\|_{**}.
\end{equation}
The constant is uniform in each box, with possible dependence on
\(B, Q\) in the strong box.
\end{Lem}

\begin{proof}
The first bound follows from Lemma~\ref{lem:N3-projected-inverse}.
For the second, write \eqref{eq:N3-linear-forced-projected} in
\(\Omega_{\delta}\) as
\begin{equation}\label{eq:N3-rescaled-linear-PDE}
\begin{aligned}
 -\Delta\psi_{i} - \varepsilon\delta^{2}\psi_{i} - 5\mu_{i}V_{i}^{4}\psi_{i}
 -\beta\delta^{3/2}(V_{l}\psi_{i} + V_{i}\psi_{l})
 = \widetilde{f}_{i} + \sum_{k = 0}^{3}c_{i}^{k}Y_{i}^{k},
\end{aligned}
\end{equation}
where
\[
 V_{i}(y) = \delta^{1/2}\mathcal{W}_{i}(\delta y),
 \qquad
 \mathcal{Z}_{i}^{k}(y) = \delta^{1/2}Z_{i}^{k}(\delta y),
 \qquad
 Y_{i}^{k}(y) = \delta^{5/2}
 [(-\Delta - \varepsilon)Z_{i}^{k}](\delta y).
\]
For fixed scales all coefficients and the right-hand side are bounded.
Since \(\psi_{i} \in L^{6}\), Dirichlet regularity gives
\(\psi_{i} \in W^{2, 6}(\Omega_{\delta})\), and hence \(\|\psi\|_* < \infty\).
By \eqref{eq:N3-basic-pointwise}, the equation for \(Z_{i}^{k}\) and
the Green representation for \(\mathcal{W}_{i}\),
\begin{equation}\label{eq:N3-rescaled-profile-bounds}
 |V_{i}| + |\mathcal{Z}_{i}^{k}| \leq C\varpi_{i},
 \qquad |\nabla V_{i}| \leq C\varpi_{i}^{2},
 \qquad |Y_{i}^{k}| \leq C\varpi_{i}^{5}.
\end{equation}
Indeed, for \(R = |y - \zeta_{i}| > 2\), Lemma~\ref{lem:N3-Green-bounds}
and a split at \(|y - z| = R/2\) give
\[
\begin{aligned}
 |\nabla V_{i}(y)|
 &\leq C\int_{\mathbb{R}^{3}}\frac{\varpi_{i}(z)^{5}}{|y - z|^{2}}\,dz\\
 &\leq CR^{-5}\int_{|y - z| < R/2}\frac{dz}{|y - z|^{2}}
      + CR^{-2}\int_{\mathbb{R}^{3}}\varpi_{i}(z)^{5}\,dz
 \leq C(R^{-4} + R^{-2}).
\end{aligned}
\]
For \(R \leq 2\) the same integral is uniformly bounded.

To estimate the multipliers, test \eqref{eq:N3-rescaled-linear-PDE}
by \(\mathcal{Z}_{i}^{k}\). Since
\(\int_{\Omega_{\delta}}Y_{i}^{k}\psi_{i} = 0\), the diagonal term becomes
\[
 -\int_{\Omega_{\delta}}
 (5\mu_{i} V_{i}^{4}\mathcal{Z}_{i}^{k} - Y_{i}^{k})\psi_{i}.
\]
After translation by \(\zeta_{i}\), the difference in parentheses
tends locally uniformly to zero by the projection expansions. Its
bound \(C(1 + |y - \zeta_{i}|)^{-5}\) is integrable, so this term is
\(o(1)\|\psi\|_*\) by dominated convergence. For the coupling and the
source, respectively, we use
\[
 \int_{\Omega_{\delta}}\varpi^{2 + \nu}\,dy
 \leq C\int_{0}^{C/\delta}(1 + r)^{-\nu}\,dr \leq C\delta^{\nu - 1},
 \qquad
 \int_{\Omega_{\delta}}\varpi^{3 + \nu}\,dy \leq C_{\nu}.
\]
Indeed \(V_{i}, |\mathcal{Z}_{i}^{k}| \leq C\varpi\), so
\[
\begin{aligned}
 |\beta|\delta^{3/2}\int_{\Omega_{\delta}}
 |V_{l}\psi_{i} + V_{i}\psi_{l}|\,|\mathcal{Z}_{i}^{k}|
 &\leq C|\beta|\delta^{1/2 + \nu}\|\psi\|_*, \\
 \int_{\Omega_{\delta}}|\widetilde{f}_{i}\mathcal{Z}_{i}^{k}|
 &\leq C\|\widetilde{f}\|_{**}.
\end{aligned}
\]
Since \(\int_{\Omega_{\delta}}Y_{i}^{h}\mathcal{Z}_{i}^{k}
= (Z_{i}^{h}, Z_{i}^{k})_{\varepsilon}\), inversion of the Gram matrix in
\eqref{eq:N3-Gram-detailed} yields
\begin{equation}\label{eq:N3-weighted-multiplier-estimate}
 \sum_{i, k}|c_{i}^{k}|
 \leq C\left(\|\widetilde{f}\|_{**} + o(1)\|\psi\|_*\right).
\end{equation}

To control \(\|\psi\|_{*}\) by \(\|\widetilde f\|_{**}\) and
the suprema of \(|\psi_{i}|\) near \(\zeta_{i}\), use the rescaled
Green function. By Lemma~\ref{lem:N3-Green-bounds},
\[
 G_{\varepsilon, \delta}(y, z) = \delta G_{\varepsilon}(\delta y, \delta z),
 \qquad
 0 < G_{\varepsilon, \delta}(y, z) \leq \frac{C}{|y - z|},
 \qquad
 |\nabla_{y}G_{\varepsilon, \delta}(y, z)| \leq \frac{C}{|y - z|^{2}}.
\]
For \(a = \zeta_{i}\), \(\alpha = 1, 2\) and \(R = |y - a| > 1\), translate
by \(a\) and dilate by \(R\) to get
\[
 \int_{\mathbb{R}^{3}}\frac{dz}{|y - z|^{\alpha}(1 + |z - a|)^{2 + \nu}}
 \leq R^{1 - \alpha - \nu}
 \int_{\mathbb{R}^{3}}\frac{dz}{|(y - a)/R - z|^{\alpha}|z|^{2 + \nu}}.
\]
By rotation invariance the last integral is independent of \((y - a)/R\). It is finite at the poles
since \(\alpha, 2 + \nu < 3\), and at infinity since
\(\alpha + 2 + \nu > 3\). For \(R \leq 1\), split at \(|z - a| = 2\)
to obtain a uniform bound. As
\(\varpi^{2 + \nu} \leq C\sum_{i}\varpi_{i}^{2 + \nu}\), we obtain
\begin{equation}\label{eq:N3-weighted-Green-convolution}
\begin{aligned}
 \int_{\Omega_{\delta}}G_{\varepsilon, \delta}(y, z)\varpi(z)^{2 + \nu}\,dz
 &\leq C\varpi(y)^{\nu}, \\
 \int_{\Omega_{\delta}}|\nabla_{y}G_{\varepsilon, \delta}(y, z)|
       \varpi(z)^{2 + \nu}\,dz
 &\leq C\varpi(y)^{1 + \nu}.
\end{aligned}
\end{equation}
To apply \eqref{eq:N3-weighted-Green-convolution} to
\(V_{i}^{4}\psi_{i}\), fix \(R > 1\) and take \(t\) small so that
\(B_{R}(\zeta_{i}) \subset \Omega_{\delta}\).
By \eqref{eq:N3-rescaled-profile-bounds},
\[
 \varpi^{-2 - \nu}V_{i}^{4}|\psi_{i}|
 \leq C\begin{cases}
  \varpi_{i}^{2 - \nu}|\psi_{i}|,& |y - \zeta_{i}| \leq R, \\
  \varpi_{i}^{2}\|\psi\|_*,& |y - \zeta_{i}| > R.
 \end{cases}
\]
Here \(\varpi_{i}^{2 - \nu} \leq 1\) everywhere and
\(\varpi_{i}^{2} \leq R^{-2}\) off the ball. Also \(\varpi \geq c\delta\), so
\[
 |\beta|\delta^{3/2}|V_{l}\psi_{i} + V_{i}\psi_{l}|
 \leq C|\beta|\delta^{1/2}\varpi^{2 + \nu}\|\psi\|_*.
\]
Moreover \(|Y_{i}^{k}| \leq C\varpi^{2 + \nu}\). By Green representation,
\eqref{eq:N3-weighted-multiplier-estimate} and
\eqref{eq:N3-weighted-Green-convolution},
\[
 \|\psi\|_* \leq C\left(\|\widetilde{f}\|_{**}
     +\sum_{i = 1}^{2}\sup_{B_{R}(\zeta_{i})}|\psi_{i}|\right)
     +C\bigl(R^{-2} + |\beta|\delta^{1/2} + o(1)\bigr)\|\psi\|_*.
\]
Choose \(R\) large and then \(t\) small so that the last term is at most
\(\|\psi\|_*/2\).

If the weighted estimate fails, normalize a sequence so that
\(0 < t_{n} \rightarrow 0\), \(\|\psi_{n}\|_* = 1\) and
\(\|\widetilde{f}_{n}\|_{**} \rightarrow 0\). Along a subsequence the
last estimate gives, for some \(i\),
\[
 \sup_{B_{R}(0)}|\psi_{i, n}(\zeta_{i, n} + \cdot)| \geq c > 0.
\]
Translate by \(\zeta_{i, n}\) and take \(\varrho_{i, n} \rightarrow \varrho \in [c_*, 1]\).
Both components are bounded, the multipliers tend to zero by
\eqref{eq:N3-weighted-multiplier-estimate}, and
\[
 \varepsilon_{n}\delta_{n}^{2} + |\beta_{n}|\delta_{n}^{3/2} = o(1),
 \qquad
 \mu_{i}V_{i, n}^{4}(\zeta_{i, n} + y) \longrightarrow W_{\varrho, 0}^{4}(y)
\]
locally uniformly by the profile expansion. Interior \(W^{2, p}\) estimates
for \eqref{eq:N3-rescaled-linear-PDE} with \(p > 3\) give, along a further
subsequence, convergence of the translated component in
\(C^{1}_{\rm loc}(\mathbb{R}^{3})\) to a nonzero solution of
\[
 -\Delta\psi = 5W_{\varrho, 0}^{4}\psi \quad\hbox{in }\mathbb{R}^{3}.
\]
Since \(|\zeta_{l, n} - \zeta_{i, n}| \rightarrow \infty\), the star norm gives
\(|\psi(y)| + (1 + |y|)|\nabla\psi(y)| \leq C(1 + |y|)^{-\nu}\).
Since \(V_{l, n}(\zeta_{i, n} + \cdot)\) tends to zero, each local limit of
the other component is harmonic with the same decay, hence zero.

Since \(2\nu < 1\), this decay alone does not give finite
Dirichlet energy. To apply Lemma~\ref{lem:N3-projected-inverse},
put \(f = 5W_{\varrho, 0}^{4}\psi\).
Then \(|f(y)| \leq C(1 + |y|)^{-4 - \nu}\), so \(f \in L^{1} \cap L^{6/5}\).
For \(|y| > 2\) and \(\alpha = 1, 2\), splitting at \(|y - z| = |y|/2\)
gives
\[
 \int_{\mathbb{R}^{3}}\frac{|f(z)|}{|y - z|^{\alpha}}\,dz
 \leq C|y|^{-4 - \nu}|y|^{3 - \alpha}
       + C|y|^{-\alpha}\|f\|_{1} \leq C|y|^{-\alpha}.
\]
Thus \(\psi - (4\pi|\cdot|)^{-1}*f\) is harmonic and vanishes at
infinity, hence is zero. The two bounds give \(\psi \in L^{6}\) and
\(\nabla\psi \in L^{2}\), as required.

Finally, \(Y_{i, n}^{k}(\zeta_{i, n} + y)
= 5W_{\varrho_{i, n}, 0}^{4}(y)\psi_{\varrho_{i, n}, 0}^{k}(y)\).
The translated products \(Y_{i, n}^{k}\psi_{i, n}\), extended by zero,
are bounded by \(C(1 + |y|)^{-5}\) for \(k = 0\) and by
\(C(1 + |y|)^{-6}\) for \(k = 1, 2, 3\). Thus passing to the limit in
\(\int_{\Omega_{\delta_{n}}}Y_{i, n}^{k}\psi_{i, n} = 0\) gives
\[
 \int_{\mathbb{R}^{3}}5W_{\varrho, 0}^{4}\psi_{\varrho, 0}^{k}\psi = 0,
 \qquad k = 0, 1, 2, 3.
\]
After the change of variables \(y = \varrho z\),
\(\varrho^{1/2}\psi(\varrho z)\) satisfies the kernel equation and
the four orthogonality conditions of Lemma~\ref{lem:N3-projected-inverse}.
Hence \(\psi = 0\), contradicting the lower bound on \(B_{R}(0)\).
\end{proof}

\subsection{Residual estimates}

The residual \(\mathcal{E}(\mathcal{W})\) requires two estimates
because the coupling contributes different powers of \(\delta\) in
the two norms of Lemma~\ref{lem:N3-weighted-inverse}. For the energy
estimate put
\begin{align}
 e_{\rm E}
 := {}&\sum_{i = 1}^{2}
 \left[\rho_{i}|g_{\varepsilon}(\xi_{i})|
 +\rho_{i}^{2}\bigl(1 + |\nabla g_{\varepsilon}(\xi_{i})|\bigr)\right]
 +|\beta|(\rho_{1}\rho_{2})^{1/2},
 \label{eq:N3-rhat-detailed}\\
 L_{3} := {}&1 + |\log\rho_{1}| + |\log\rho_{2}|.
 \label{eq:N3-log-detailed}
\end{align}
Since \(\xi_{i} = \bar\xi_{i} + \sigma\eta_{i}\), \eqref{eq:N3-scalar-data}
and Lemma~\ref{lem:N3-H-diagonal} give
\(|g_{\varepsilon}(\xi_{i})| + |\nabla g_{\varepsilon}(\xi_{i})| \leq C|\sigma|\).
In the critical box, \(\delta \leq Ct\) and \(|\beta| \leq C\sqrt{t}\), so
\begin{equation}\label{eq:N3-orders-ct}
 e_{\rm E} = O(|\sigma|^{3/2}).
\end{equation}
In \(\mathcal{P}_{2}(B, Q)\), there are constants
\(c, C > 0\), independent of the parameter pair, such that
\(c (t/|\beta|)^{2} \leq \delta \leq C (t/|\beta|)^{2}\), and
\begin{equation}\label{eq:N3-orders-strong}
 e_{\rm E} = O(|\beta|\delta) + O(|\sigma|\delta + \delta^{2})
 = O\left(\frac{|\sigma|^{2}}{|\beta|}\right)
 = O_{Q}(|\sigma|^{3/2}) = o(|\sigma|).
\end{equation}
Moreover, \eqref{eq:N3-strong-rho-two-sided-sigma} gives
\(L_{3} \leq C_{B, Q}(1 + |\log|\sigma||)\).  Consequently, in the critical box
and in every fixed strong box,
\begin{equation}\label{eq:N3-rhat-log-small}
 L_{3}e_{\rm E} = o(|\sigma|)
\end{equation}
uniformly in the prescribed external parameters.

For the rescaled source put
\begin{equation}\label{eq:N3-eta-definition}
 e_{\rm W}
 = \delta\sum_{i = 1}^{2}|g_{\varepsilon}(\xi_{i})|
 +\delta^{2}\left(1 + \sum_{i = 1}^{2}|\nabla g_{\varepsilon}(\xi_{i})|\right)
 +|\beta|\delta^{3/2 - \nu}.
\end{equation}
Since \(\delta \leq Ct\) and \(|\beta|\delta^{1/2} \leq Ct\), the first
two terms are \(O(t\delta)\) and the last is \(O(t\delta^{1 - \nu})\).
Thus
\begin{equation}\label{eq:N3-eta-orders}
 e_{\rm W} =
 \begin{cases}
 O(|\sigma|^{2 - \nu}),&\mathcal{P}_{1}, \\
 O\bigl(|\sigma|\delta^{1 - \nu}\bigr),&\mathcal{P}_{2}(B, Q).
 \end{cases}
\end{equation}
In the strong box, each fixed \(B, Q\) gives constants \(c, C > 0\),
uniform in the parameter pair, for which
\[
 c|\sigma| \leq |\beta|\delta^{1/2} \leq C|\sigma|.
\]

In the original variables write
\(\mathcal{E}_{i}(\mathcal{W}) = I_{\varepsilon}^{*}F_{i}\), where
\begin{equation}\label{eq:N3-source-F}
 F_{i} = (-\Delta - \varepsilon)\mathcal{W}_{i}-
 \mu_{i}\mathcal{W}_{i}^{5} - \beta\mathcal{W}_{i}\mathcal{W}_{l}.
\end{equation}

\begin{Lem}
\label{lem:N3-residual-bounds}
Uniformly in \(\mathcal{P}_{1}\) and, for every fixed \(B, Q\), in
\(\mathcal{P}_{2}(B, Q)\),
\begin{equation}\label{eq:N3-F-Hminus1}
 \|F\|_{H^{-1}(\Omega)} \leq Ce_{\rm E},
\end{equation}
and, with \(\widetilde{F}_{i}(y) = \delta^{5/2}F_{i}(\delta y)\),
\begin{equation}\label{eq:N3-F-starstar}
 \|\widetilde{F}\|_{**} \leq Ce_{\rm W}.
\end{equation}
The map \(\Pi^\perp I_{\varepsilon}^*:H^{-1}(\Omega)^{2} \rightarrow K^\perp \)
is uniformly bounded. With \(f = F\) in Lemma~\ref{lem:N3-weighted-inverse},
\eqref{eq:N3-F-starstar} gives \(\|\psi\|_* \leq Ce_{\rm W}\) for the
rescaled solution of the forced linear problem.
\end{Lem}

\begin{proof}
Separate the two terms by writing
\(F_{i} = F_{i}^{\rm sc} - \beta\mathcal{W}_{i}\mathcal{W}_{l}\),
where \(F_{i}^{\rm sc} = \mu_{i}^{-1/4}(W_{i}^{5} - (P_{\varepsilon}W_{i})^{5})\)
by \eqref{eq:N3-Peps-def}.
For \(x = \delta y\) in a fixed ball about \(\xi_{i}\), we have
\(|x - \xi_{i}| = \delta|y - \zeta_{i}|\). By \eqref{eq:N3-H-local-Taylor},
\eqref{eq:N3-second-projection} and the boundedness of \(D_{\varepsilon}\),
\[
\begin{aligned}
 \delta^{1/2}|(P_{\varepsilon} W_{i} - W_{i})(\delta y)|
 &\leq C\delta |H_{\varepsilon}(\delta y, \xi_{i})| + C\delta^{2}\\
 &\leq C\delta|g_{\varepsilon}(\xi_{i})|
         + C\delta^{2}(1 + |y - \zeta_{i}|).
\end{aligned}
\]
Outside the ball the left side is \(O(\delta)\) and
\(\delta \leq C\delta^{2}(1 + |y - \zeta_{i}|)\). Both rescaled profiles
are bounded by \(C\varpi_{i}\). Factoring the difference of fifth powers
and using \((1 + |y - \zeta_{i}|)\varpi_{i}^{4} = \varpi_{i}^{3}\), we get
\[
 |\widetilde{F}_{i}^{\rm sc}|
 \leq C\bigl(\delta |g_{\varepsilon}(\xi_{i})|\varpi_{i}^{4} + \delta^{2}\varpi_{i}^{3}\bigr).
\]
Since \(3\cdot 6/5 > 3\) and \(0 < \varpi_{i} \leq 1\), we have
\(\|\varpi_{i}^{4}\|_{6/5} \leq \|\varpi_{i}^{3}\|_{6/5} \leq C\).
Scaling back and using \(c_*\delta \leq \rho_{i}\), we find
\[
 \|F_{i}^{\rm sc}\|_{6/5} = \|\widetilde{F}_{i}^{\rm sc}\|_{6/5}
 \leq C(\rho_{i}|g_{\varepsilon}(\xi_{i})| + \rho_{i}^{2}).
\]
Also \(\varpi_{i}^{4} \leq \varpi_{i}^{3} \leq \varpi^{2 + \nu}\), whence
\begin{equation}\label{eq:N3-rescaled-scalar-source-pointwise}
 |\widetilde{F}_{i}^{\rm sc}(y)|
 \leq C\left[\delta|g_{\varepsilon}(\xi_{i})| + \delta^{2}
 (1 + |\nabla g_{\varepsilon}(\xi_{i})|)\right]\varpi(y)^{2 + \nu}.
\end{equation}

For the coupling term, H\"older's inequality and
\eqref{eq:N3-Lq-below3} give
\[
 \|\mathcal{W}_{i}\mathcal{W}_{l}\|_{6/5}
 \leq \|\mathcal{W}_{i}\|_{12/5}\|\mathcal{W}_{l}\|_{12/5}
 \leq C(\rho_{i}\rho_{l})^{1/2}.
\]
Since \(F_{i} = F_{i}^{\rm sc} - \beta\mathcal{W}_{i}\mathcal{W}_{l}\) and
\(L^{6/5}(\Omega) \hookrightarrow H^{-1}(\Omega)\), this proves
\eqref{eq:N3-F-Hminus1}. For the weighted norm we use the separation
\(|\zeta_{i} - \zeta_{l}| \geq d_{0}/\delta\) to gain a factor of \(\delta\).
Indeed \(|V_{i}| \leq C\varpi_{i}\) and
\[
 \varpi_{i}\varpi_{l}
 = \frac{\varpi}{2 + |y - \zeta_{i}| + |y - \zeta_{l}|}
 \leq \frac{\delta}{d_{0}}\varpi.
\]
It follows that
\begin{equation}\label{eq:N3-separated-weight-product}
 |V_{i}(y)V_{l}(y)| \leq C\delta\varpi(y),
 \qquad i \neq l.
\end{equation}
Hence, using \(\varpi \geq c\delta\),
\[
 \varpi^{-2 - \nu}
 |\beta|\delta^{3/2}|V_{i}V_{l}|
 \leq C|\beta|\delta^{5/2}\varpi^{-1 - \nu}
 \leq C|\beta|\delta^{3/2 - \nu}.
\]
This proves \eqref{eq:N3-F-starstar}. The last assertions follow from
\eqref{eq:N3-Istar-definition}, orthogonality and
Lemma~\ref{lem:N3-weighted-inverse}.
\end{proof}

\subsection{Solving the nonlinear projected equation}

To estimate the product of the two positive parts, we must also
allow \(\mathcal{W}_{i} + \phi_{i} < 0\). For \(A, B \geq 0\) and
\(a, b, c, d \in \mathbb{R}\), write
\(d_{A}(a) = (A+a)^{+} - (A+a)\), and define \(d_{B}(b)\) in the same way.
The remainders from the quintic and quadratic terms satisfy
\begin{align}
 |((A + a)^+)^{5} - A^{5} - 5A^{4}a|
 &\leq C(A^{3}a^{2} + |a|^{5}),
 \label{eq:N3-positive-fifth}\\
 |d_{A}(a) - d_{A}(c)|&\leq 2|a - c|,
 \qquad
 |d_{A}(a)| \leq |a|\chi_{\{|a| \geq A\}},
 \label{eq:N3-truncation-defect}\\
 (A + a)^+(B + b)^+-AB - Ba - Ab
 & = ab + B d_{A}(a) + A d_{B}(b)
 \nonumber\\
 &\quad + a d_{B}(b) + b d_{A}(a) + d_{A}(a)d_{B}(b).
 \label{eq:N3-product-decomposition}
\end{align}
In vector notation, the nonlinear remainder used below is
\begin{equation}\label{eq:N3-N-definition}
 \mathcal{N}(\phi)
 = \Pi^\perp \left[
 \mathcal{E}(\mathcal{W} + \phi) - \mathcal{E}(\mathcal{W})
 -\mathcal{L}\phi\right].
\end{equation}
More explicitly, define the unprojected nonlinear source by
\[
\begin{aligned}
 n_{i}(\phi) = {}&\mu_{i}\bigl[((\mathcal{W}_{i} + \phi_{i})^+)^{5}
             -\mathcal{W}_{i}^{5} - 5\mathcal{W}_{i}^{4}\phi_{i}\bigr]\\
 &+\beta\bigl[(\mathcal{W}_{i} + \phi_{i})^+(\mathcal{W}_{l} + \phi_{l})^+
   -\mathcal{W}_{i}\mathcal{W}_{l} - \mathcal{W}_{l}\phi_{i} - \mathcal{W}_{i}\phi_{l}\bigr].
\end{aligned}
\]
Thus \(\mathcal{N}(\phi) = -\Pi^\perp I_{\varepsilon}^*n(\phi)\). With
\(\psi_{i}(y) = \delta^{1/2}\phi_{i}(\delta y)\) we write
\[
 \widetilde{n}_{i}(\psi)(y) = \delta^{5/2}n_{i}(\phi)(\delta y).
\]

\begin{Lem}
\label{lem:N3-nonlinear-estimates}
Let \(\phi, \chi \in K^\perp \), and write
\(\psi_{i}(y) = \delta^{1/2}\phi_{i}(\delta y)\),
\(\widehat\psi_{i}(y) = \delta^{1/2}\chi_{i}(\delta y)\). Assume
\[
 \|\phi\|_{\varepsilon} + \|\chi\|_{\varepsilon} \leq 2Me_{\rm E},
 \qquad
 \|\psi\|_*+\|\widehat\psi\|_* \leq 2Me_{\rm W},
\]
where \(M > 1\) is fixed. Then, with \(C\) allowed to depend on \(M\),
\begin{align}
 \|\mathcal{N}(\phi) - \mathcal{N}(\chi)\|_{\varepsilon}
 &\leq C\left[o(1)|\beta| + (1 + |\beta|)e_{\rm E}\right]
 \|\phi - \chi\|_{\varepsilon},
 \label{eq:N3-nonlinear-H1-Lip}\\
 \|\widetilde{n}(\psi)-
   \widetilde{n}(\widehat\psi)\|_{**}
 &\leq C\left[
 e_{\rm W} + |\beta|\delta^{1/2}
 +|\beta|\delta^{-1/2 + \nu}e_{\rm W}
 \right]\|\psi - \widehat\psi\|_*.
 \label{eq:N3-nonlinear-weighted-Lip}
\end{align}
Both bracketed coefficients tend to zero uniformly in
\(\mathcal{P}_{1}\) and, for every fixed \(B, Q\), in
\(\mathcal{P}_{2}(B, Q)\).
\end{Lem}

\begin{proof}
For \(F_{A}(a) = ((A + a)^+)^{5} - A^{5} - 5A^{4}a\), we have
\[
 |F_{A}'(a)| = \left|5((A + a)^+)^{4} - 5A^{4}\right|
 \leq C\left(A^{3}|a| + |a|^{4}\right).
\]
Integration along the segment joining \(a\) and \(c\) gives
\begin{equation}\label{eq:N3-fifth-difference-pointwise}
 |F_{A}(a) - F_{A}(c)|
 \leq C\left[A^{3}(|a| + |c|) + |a|^{4} + |c|^{4}\right]|a - c|.
\end{equation}
Take \(A = \mathcal{W}_{i}\). Since \(1/2 + 1/6 + 1/6 = 5/6\),
H\"older's inequality gives
\[
\begin{aligned}
 &\|F_{\mathcal{W}_{i}}(\phi_{i}) - F_{\mathcal{W}_{i}}(\chi_{i})\|_{6/5}\\
 &\quad \leq C\bigl[\|\mathcal{W}_{i}^{3}\|_{2}(\|\phi_{i}\|_{6} + \|\chi_{i}\|_{6})
     + \|\phi_{i}\|_{6}^{4} + \|\chi_{i}\|_{6}^{4}\bigr]\|\phi_{i} - \chi_{i}\|_{6}\\
 &\quad \leq C_{M}(e_{\rm E} + e_{\rm E}^{4})\|\phi_{i} - \chi_{i}\|_{6},
\end{aligned}
\]
where we used \(\|\mathcal{W}_{i}\|_{6} \leq C\) and the energy bounds.

In \eqref{eq:N3-product-decomposition} the four terms without a
profile factor combine to give
\[
\begin{aligned}
 P_{A, B}(a, b)
 &:= (A + a)^+(B + b)^+ - AB - Ba - Ab\\
 &= B d_{A}(a) + A d_{B}(b)
     + \bigl((A + a)^+ - A\bigr)\bigl((B + b)^+ - B\bigr).
\end{aligned}
\]
Set \((A, B) = (\mathcal{W}_{i}, \mathcal{W}_{l})\),
\((a, b) = (\phi_{i}, \phi_{l})\) and \((c, d) = (\chi_{i}, \chi_{l})\).
For the first two terms, \eqref{eq:N3-truncation-defect} gives
\begin{align}
 \|B[d_{A}(a) - d_{A}(c)]\|_{6/5}
 &\leq 2\|B\|_{3}\|a - c\|_{2},
 \label{eq:N3-product-defect-profile-Lip}\\
 \|A[d_{B}(b) - d_{B}(d)]\|_{6/5}
 &\leq 2\|A\|_{3}\|b - d\|_{2}.
 \nonumber
\end{align}
Since \(|(A + a)^+ - (A + c)^+| \leq |a - c|\), the difference of
the last products is bounded by \(|a - c||b| + |c||b - d|\). Hence
\[
\begin{aligned}
 \|P_{A, B}(a, b) - P_{A, B}(c, d)\|_{6/5}
 &\leq (2\|B\|_{3} + \|b\|_{3})\|a - c\|_{2}\\
 &\quad + (2\|A\|_{3} + \|c\|_{3})\|b - d\|_{2}.
\end{aligned}
\]
Now \(\|\mathcal{W}_{m}\|_{3} \leq C\rho_{m}^{1/2}L_{3}^{1/3} = o(1)\),
and \(\|\phi\|_{3} + \|\chi\|_{3} \leq C_{M}e_{\rm E}\).
Multiply the product estimate by \(|\beta|\), use
\(\|\phi - \chi\|_{2} \leq C\|\phi - \chi\|_{\varepsilon}\), and add the
quintic estimate to obtain
\[
 \|n(\phi) - n(\chi)\|_{6/5}
 \leq C_{M}\bigl[o(1)|\beta| + (1 + |\beta|)e_{\rm E}\bigr]\|\phi - \chi\|_{\varepsilon}.
\]
Applying \(\Pi^\perp I_{\varepsilon}^*\) proves \eqref{eq:N3-nonlinear-H1-Lip}.
Only the energy bounds on the two corrections have been used.

For the weighted norm, \eqref{eq:N3-eta-orders} and
\(\varpi \geq c\delta\) give
\[
 |\psi_{i}| + |\widehat\psi_{i}|
 \leq C_{M} e_{\rm W}\varpi^{\nu}
 \leq C_{M}t\delta^{1 - \nu}\varpi^{\nu}
 \leq C_{M}t\varpi.
\]
Thus in \eqref{eq:N3-fifth-difference-pointwise},
\[
 V_{i}^{3}(|\psi_{i}| + |\widehat\psi_{i}|)
     + |\psi_{i}|^{4} + |\widehat\psi_{i}|^{4}
 \leq C\varpi^{3}(|\psi_{i}| + |\widehat\psi_{i}|)
 \leq C_{M}e_{\rm W}\varpi^{3 + \nu}.
\]
Since \(|\psi_{i} - \widehat\psi_{i}| \leq \varpi^{\nu}\|\psi - \widehat\psi\|_*\),
we obtain
\[
 \varpi^{-2 - \nu}|F_{V_{i}}(\psi_{i}) - F_{V_{i}}(\widehat\psi_{i})|
 \leq C_{M} e_{\rm W}\varpi^{1 + \nu}\|\psi - \widehat\psi\|_*.
\]
For \(P_{V_{i}, V_{l}}\) use the same product identity with
\(V_{m} \leq C\varpi\) and
\(|\psi_{m}| + |\widehat\psi_{m}| \leq C_{M}e_{\rm W}\varpi^{\nu}\).
Including the rescaled coupling coefficient gives
\[
\begin{aligned}
 &|\beta|\delta^{3/2}\varpi^{-2 - \nu}
 \big|P_{V_{i}, V_{l}}(\psi_{i}, \psi_{l})
      - P_{V_{i}, V_{l}}(\widehat\psi_{i}, \widehat\psi_{l})\big|\\
 &\qquad \leq C_{M}|\beta|\delta^{3/2}
    (\varpi^{-1} + e_{\rm W}\varpi^{-2 + \nu})\|\psi - \widehat\psi\|_*\\
 &\qquad \leq C_{M}|\beta|
    (\delta^{1/2} + \delta^{-1/2 + \nu}e_{\rm W})\|\psi - \widehat\psi\|_*.
\end{aligned}
\]
Since \(\varpi \leq 2\), the two estimates give
\eqref{eq:N3-nonlinear-weighted-Lip}. The last coefficient satisfies
\[
 |\beta|\delta^{-1/2 + \nu}e_{\rm W}
 \leq Ct|\beta|\delta^{1/2} \leq Ct^{2}.
\]
Thus both Lipschitz bounds tend to zero uniformly in each box.
\end{proof}

Equip \(X_{\delta} = K^{\perp}\cap C^{1}(\overline\Omega)^{2}\) with
\[
 \|\phi\|_{X_{\delta}}
 = \|\phi\|_{\varepsilon} + \|\psi\|_*,
 \qquad
 \psi_{i}(y) = \delta^{1/2}\phi_{i}(\delta y).
\]
For fixed \(\delta > 0\), \(\inf_{\Omega_{\delta}}\varpi > 0\),
so this norm is equivalent to the \(C^{1}\) norm. The boundary
and orthogonality conditions are closed, hence \(X_{\delta}\)
is complete. For \(M > 1\) define the closed set
\begin{equation}\label{eq:N3-fixed-point-ball}
 \mathbb{B}_{M}
 = \left\{\phi \in X_{\delta}:
 \|\phi\|_{\varepsilon} \leq Me_{\rm E},
 \ \|\psi\|_* \leq Me_{\rm W}\right\}.
\end{equation}

\begin{Prop}
\label{prop:N3-projected-solution}
For each fixed parameter box \(\mathcal{P}_{1}\) or
\(\mathcal{P}_{2}(B, Q)\), there exist \(M > 1\), \(C > 0\), and
\(\sigma_{0} > 0\) such that, whenever \(0 < |\sigma| < \sigma_{0}\), there is
a unique \(\phi \in \mathbb{B}_{M}\) satisfying
\begin{equation}\label{eq:N3-projected-equation-detailed}
 \Pi_{i}^\perp \mathcal{E}_{i}(\mathcal{W} + \phi) = 0,
 \qquad i = 1, 2.
\end{equation}
For this correction we have
\begin{equation}\label{eq:N3-correction-two-norms}
 \|\phi\|_{\varepsilon} \leq Ce_{\rm E},
 \qquad
 \|\psi\|_* \leq Ce_{\rm W},
 \qquad
 \psi_{i}(y) = \delta^{1/2}\phi_{i}(\delta y).
\end{equation}
The correction depends continuously on the finite-dimensional
parameters in the \(H^{1}_{0}(\Omega)^{2}\) norm.
Moreover, if \(i \neq l\) and \(r > 0\) is fixed with the two balls
\(B(\xi_{m}, 4r)\) disjoint and contained in \(\Omega\), then
\begin{equation}\label{eq:N3-wrong-center-pointwise}
 \|\phi_{l}\|_{L^{\infty}(B(\xi_{i}, r))}
 \leq Ce_{\rm E}.
\end{equation}
Finally, the coefficients defined by
\(\mathcal{E}_{i}(\mathcal{W} + \phi) = \sum_{k = 0}^{3} d_{i}^{k} Z_{i}^{k}\) satisfy
\begin{equation}\label{eq:N3-multiplier-final}
 \sum_{i = 1}^{2}\sum_{k = 0}^{3}|d_{i}^{k}|
 \leq Ce_{\rm E}.
\end{equation}
\end{Prop}

\begin{proof}
By \eqref{eq:N3-N-definition}, the projected equation is equivalent
to \(\phi = \mathcal{T}(\phi)\), where
\begin{equation}\label{eq:N3-fixed-point-map}
 \mathcal{T}(\phi)
 = -\mathcal{L}^{-1}
  [\Pi^\perp \mathcal{E}(\mathcal{W}) + \mathcal{N}(\phi)].
\end{equation}
Indeed, \(\mathcal{E}(\mathcal{W}) = I_{\varepsilon}^*F\) and
\(\mathcal{N}(\phi) = -\Pi^\perp I_{\varepsilon}^*n(\phi)\), so
\(\mathcal{L}\mathcal{T}(\phi) = \Pi^\perp I_{\varepsilon}^*(n(\phi) - F)\).
Put
\begin{align*}
 q_{E}&= C_{M}\left[o(1)|\beta| + (1 + |\beta|)e_{\rm E}\right], \\
 q_*&= C_{M}\left[e_{\rm W} + |\beta|\delta^{1/2}
      +|\beta|\delta^{-1/2 + \nu}e_{\rm W}\right].
\end{align*}
Both numbers tend to zero uniformly in each box. For the rescaled
image of \(\phi\) write
\[
 \psi_{\mathcal{T}(\phi), i}(y)
 = \delta^{1/2}\mathcal{T}_{i}(\phi)(\delta y).
\]
Since \(n(0) = 0\),
Lemmas~\ref{lem:N3-projected-inverse}--\ref{lem:N3-nonlinear-estimates}
give, for \(\phi, \chi \in \mathbb{B}_{M}\),
\begin{align}
 \|\mathcal{T}(\phi)\|_{\varepsilon}
 &\leq C_{1}e_{\rm E} + q_{E}\|\phi\|_{\varepsilon},
 \label{eq:N3-T-energy-invariance}\\
 \|\psi_{\mathcal{T}(\phi)}\|_*
 &\leq C_{1}e_{\rm W} + q_*\|\psi\|_*,
 \label{eq:N3-T-weighted-invariance}\\
 \|\mathcal{T}(\phi) - \mathcal{T}(\chi)\|_{\varepsilon}
 &\leq q_{E}\|\phi - \chi\|_{\varepsilon},
 \label{eq:N3-T-energy-contraction}\\
 \|\psi_{\mathcal{T}(\phi)} - \psi_{\mathcal{T}(\chi)}\|_*
 &\leq q_*\|\psi - \widehat\psi\|_*.
 \label{eq:N3-T-weighted-contraction}
\end{align}
Since \(C_{1}\) is independent of \(M\), fix
\(M \geq \max\{2, 2C_{1}\}\) and then take \(\sigma_{0}\) small enough
that \(q_{E} + q_* \leq 1/2\). In
\eqref{eq:N3-T-energy-invariance}--\eqref{eq:N3-T-weighted-invariance}
we have \(C_{1} + M\max\{q_{E}, q_*\} \leq M\), so
\(\mathcal{T}(\mathbb{B}_{M}) \subset \mathbb{B}_{M}\).
The last two inequalities give
\[
 \|\mathcal{T}(\phi) - \mathcal{T}(\chi)\|_{X_{\delta}}
 \leq \tfrac{1}{2}\|\phi - \chi\|_{X_{\delta}}.
\]
The unique fixed point in \(\mathbb{B}_{M}\) therefore satisfies
\eqref{eq:N3-correction-two-norms}.

To prove continuity, let
\(\theta = (\varepsilon, \beta, \rho_{1}, \rho_{2}, \xi_{1}, \xi_{2})\)
tend to an admissible \(\theta_{*}\) with positive widths.
To compare both corrections in \(K_{\theta}^{\perp}\), set
\(\chi_{\theta} = \Pi_{\theta}^{\perp}\phi_{\theta_*}\).
The modes are continuous in \(H^{1}_{0}(\Omega)\), so the Gram matrix
formula gives \(\Pi_{\theta}^\perp \rightarrow \Pi_{\theta_*}^\perp \) in
operator norm. In particular,
\[
 \chi_{\theta} - \phi_{\theta_*}
 = (\Pi_{\theta}^\perp - \Pi_{\theta_*}^\perp )\phi_{\theta_*}
 \longrightarrow 0 \quad\hbox{in }H^{1}_{0}(\Omega)^{2}.
\]
Since \(e_{\rm E}(\theta) \rightarrow e_{\rm E}(\theta_*) > 0\), we have
\(\|\chi_{\theta}\|_{\varepsilon} \leq 2M e_{\rm E}(\theta)\) nearby.
The proof of \eqref{eq:N3-nonlinear-H1-Lip} only uses the energy bound,
so with \(2M\) in place of \(M\) and \(\sigma_{0}\) smaller if necessary,
\[
 \|\mathcal{T}_{\theta}(\phi_{\theta}) - \mathcal{T}_{\theta}(\chi_{\theta})\|_{\varepsilon}
 \leq \tfrac{1}{2}\|\phi_{\theta} - \chi_{\theta}\|_{\varepsilon}.
\]
Since \(\mathcal{T}_{\theta}(\phi_{\theta}) = \phi_{\theta}\), it follows that
\[
\begin{aligned}
 \|\phi_{\theta} - \chi_{\theta}\|_{\varepsilon}
 &\leq 2\|\mathcal{T}_{\theta}(\chi_{\theta}) - \chi_{\theta}\|_{\varepsilon}\\
 &\leq C\|\Pi_{\theta}^\perp \mathcal{E}_{\theta}
        (\mathcal{W}_{\theta} + \chi_{\theta})\|_{\varepsilon}.
\end{aligned}
\]
For the second inequality we used
\[
 \mathcal{L}_{\theta}(\mathcal{T}_{\theta}(\chi_{\theta}) - \chi_{\theta})
 = -\Pi_{\theta}^{\perp}\mathcal{E}_{\theta}(\mathcal{W}_{\theta} + \chi_{\theta})
\]
and the uniform inverse bound. At positive widths \(W_{i}^{5}\) depends continuously on the
parameters in \(L^{6/5}(\Omega)\). By \eqref{eq:N3-Peps-def} and the
operator norm continuity of \(I_{\varepsilon}^*\), we have
\(\mathcal{W}_{\theta} \rightarrow \mathcal{W}_{\theta_*}\)
in \(H^{1}_{0}(\Omega)^{2}\). Taking positive parts is Lipschitz in
\(L^{6}\), so the fifth powers and the products converge in
\(L^{6/5}(\Omega)\). Hence the projected residual tends to
\(\Pi_{\theta_*}^\perp \mathcal{E}_{\theta_*}
(\mathcal{W}_{\theta_*} + \phi_{\theta_*}) = 0\).
This proves \(\phi_{\theta} \rightarrow \phi_{\theta_*}\) in \(H^{1}_{0}(\Omega)^{2}\).

Since the projected residual vanishes, there are unique coefficients
\(d_{i}^{k}\) such that
\begin{equation}\label{eq:N3-unprojected-multiplier-equation}
 \mathcal{E}_{i}(\mathcal{W} + \phi) = \sum_{k = 0}^{3}d_{i}^{k}Z_{i}^{k}.
\end{equation}
Before projection, H\"older's inequality and
\(\|\mathcal{W}_{m}\|_{6} \leq C\) give
\[
 \|\mathcal{W}_{i}^{4}\phi_{i}\|_{6/5}
 + |\beta|\|\mathcal{W}_{l}\phi_{i} + \mathcal{W}_{i}\phi_{l}\|_{6/5}
 \leq C(1 + |\beta|\delta^{1/2})\|\phi\|_{\varepsilon}.
\]
Here we used \eqref{eq:N3-Lq-below3} with \(q = 12/5\) for the
coupling. By \eqref{eq:N3-source-F} and the estimate of
\(n(\phi) - n(0)\) in the proof of Lemma~\ref{lem:N3-nonlinear-estimates},
\[
 \|\mathcal{E}_{i}(\mathcal{W} + \phi)\|_{\varepsilon}
 \leq C\bigl(\|F\|_{H^{-1}} + \|\phi\|_{\varepsilon}
                       + \|n(\phi)\|_{6/5}\bigr) \leq Ce_{\rm E}.
\]
Pairing \eqref{eq:N3-unprojected-multiplier-equation} with \(Z_{i}^{h}\) gives
\[
 \sum_{k = 0}^{3}(Z_{i}^{k}, Z_{i}^{h})_{\varepsilon} d_{i}^{k}
 = \bigl(\mathcal{E}_{i}(\mathcal{W} + \phi), Z_{i}^{h}\bigr)_{\varepsilon}.
\]
Since \(\|Z_{i}^{h}\|_{\varepsilon} \leq C\), the right side is
\(O(e_{\rm E})\). Inverting the Gram matrix gives \eqref{eq:N3-multiplier-final}.

The weight \(\varpi\) treats both components alike near \(\xi_{i}\).
For \(l \neq i\) we use the smallness of \(\mathcal{W}_{l}\) in
\(B_{i} = B(\xi_{i}, 2r)\) to improve the estimate for \(\phi_{l}\).
Applying \(-\Delta-\varepsilon\) to \eqref{eq:N3-unprojected-multiplier-equation}
for component \(l\) gives
\begin{equation}\label{eq:N3-wrong-center-equation}
\begin{aligned}
 (-\Delta - \varepsilon)\phi_{l}
= {}&5\mu_{l}\mathcal{W}_{l}^{4}\phi_{l}
 +\beta\mathcal{W}_{i}\phi_{l} + \beta\mathcal{W}_{l}\phi_{i}\\
 &-F_{l}^{\rm sc} + \beta\mathcal{W}_{i}\mathcal{W}_{l}
 +n_{l}(\phi)\\
 &+\sum_{k = 0}^{3}d_{l}^{k}(-\Delta - \varepsilon)Z_{l}^{k}.
\end{aligned}
\end{equation}
Here \(F_{l}^{\rm sc} = \mu_{l}^{-1/4}(W_{l}^{5} - (P_{\varepsilon} W_{l})^{5})\).
Since \(\xi_{l}\) stays a fixed distance from \(B_{i}\),
\[
 \mathcal{W}_{l} = O(\rho_{l}^{1/2}),
 \quad \mathcal{W}_{l}^{4} = O(\rho_{l}^{2}),
 \quad (-\Delta - \varepsilon)Z_{l}^{k} = O(\rho_{l}^{5/2})
 \quad\hbox{in }B_{i},
\]
with an extra power of \(\rho_{l}\) for the translation modes. Hence
\(|F_{l}^{\rm sc}| \leq C\rho_{l}^{5/2} \leq Ce_{\rm E}\) in \(B_{i}\).
The only product of profiles in \eqref{eq:N3-wrong-center-equation} satisfies
\[
 \|\beta\mathcal{W}_{i}\mathcal{W}_{l}\|_{L^{2}(B_{i})}
 \leq |\beta|\|\mathcal{W}_{i}\|_{2}\|\mathcal{W}_{l}\|_{L^{\infty}(B_{i})}
 \leq C|\beta|(\rho_{i}\rho_{l})^{1/2},
\]
by \eqref{eq:N3-Lq-below3}. Combining these bounds with
\eqref{eq:N3-correction-two-norms} and \eqref{eq:N3-multiplier-final}
gives
\begin{equation}\label{eq:N3-wrong-source-L2}
 \left\||F_{l}^{\rm sc}| + |\beta|\mathcal{W}_{l}|\phi_{i}|
 +|\beta|\mathcal{W}_{i}\mathcal{W}_{l}
 +\sum_{k = 0}^{3}|d_{l}^{k}(-\Delta - \varepsilon)Z_{l}^{k}|\right\|_{L^{2}(B_{i})}
 \leq Ce_{\rm E}.
\end{equation}

To handle \(n_{l}(\phi)\), use \eqref{eq:N3-correction-two-norms}
and \(\varpi \leq 2\) to get
\begin{equation}\label{eq:N3-global-small-correction}
 \|\phi_{m}\|_{\infty} \leq C\delta^{-1/2}e_{\rm W} = o(1),
 \qquad m = 1, 2.
\end{equation}
The right-hand side is \(O(|\sigma|^{3/2 - \nu})\) in the critical box
and \(O(|\sigma|\delta^{1/2 - \nu})\) in every fixed strong box.
By \eqref{eq:N3-positive-fifth}--\eqref{eq:N3-product-decomposition},
\[
 |n_{l}(\phi)|
 \leq C(\mathcal{W}_{l}^{4} + |\phi_{l}|^{4})|\phi_{l}|
 +C|\beta|\bigl(\mathcal{W}_{i}|\phi_{l}|
       +\mathcal{W}_{l}|\phi_{i}| + |\phi_{i}\phi_{l}|\bigr).
\]
In \(B_{i}\), both \(\mathcal{W}_{l}\) and the corrections are uniformly
bounded. Thus \eqref{eq:N3-wrong-center-equation} gives
\begin{equation}\label{eq:N3-wrong-Kato}
 |\Delta\phi_{l}| \leq C(1 + \mathcal{W}_{i})|\phi_{l}| + S_{l}\qquad\hbox{in }B_{i},
\end{equation}
where
\[
 S_{l} = |F_{l}^{\rm sc}|+
 C|\beta|\mathcal{W}_{l}(\mathcal{W}_{i} + |\phi_{i}|)
 +\sum_{k = 0}^{3}|d_{l}^{k}(-\Delta - \varepsilon)Z_{l}^{k}|.
\]
By \eqref{eq:N3-L3-estimates} and the boundedness of \(\Omega\),
\begin{equation}\label{eq:N3-wrong-rem-bound}
 \|1 + \mathcal{W}_{i}\|_{L^{3}(B_{i})} \leq C.
\end{equation}
By \eqref{eq:N3-wrong-source-L2},
\begin{equation}\label{eq:N3-wrong-S-bound}
 \|S_{l}\|_{L^{2}(B_{i})} \leq Ce_{\rm E}.
\end{equation}
By H\"older's inequality in \eqref{eq:N3-wrong-Kato},
\[
 \|\Delta\phi_{l}\|_{L^{2}(B_{i})}
 \leq C\|1 + \mathcal{W}_{i}\|_{L^{3}(B_{i})}\|\phi_{l}\|_{6} + \|S_{l}\|_{L^{2}(B_{i})}
 \leq Ce_{\rm E}.
\]
The interior \(W^{2, 2}\) estimate and the Sobolev embedding in
dimension three now give
\[
 \|\phi_{l}\|_{L^{\infty}(B(\xi_{i}, r))}
 \leq C_{r}\bigl(\|\Delta\phi_{l}\|_{L^{2}(B_{i})}
                 + \|\phi_{l}\|_{L^{2}(B_{i})}\bigr) \leq C_{r}e_{\rm E}.
\]
\end{proof}

\subsection{Positivity when the multipliers vanish}

By \eqref{eq:N3-unprojected-multiplier-equation}, once
\(d_{i}^{k} = 0\) for all \(i, k\), the corrected pair solves
\eqref{eq:N3-truncated-detailed}.

\begin{Lem}\label{lem:positivity-truncation}
Let \(0 < \tau < \lambda_{1}(\Omega)\), and suppose that
\((u_{1}, u_{2}) \in H^{1}_{0}(\Omega)^{2}\) is a nontrivial weak solution of
\[
 -\Delta u_{i} - \tau u_{i} = \mu_{i}(u_{i}^+)^{5} + \beta u_{i}^+u_{l}^+,
 \qquad l \neq i.
\]
Then \(u_{i} \geq 0\).  If neither component is identically zero, then
\(u_{i} > 0\) in \(\Omega\).
\end{Lem}

\begin{proof}
Use the convention \(u_{i}^- = \max\{-u_{i}, 0\}\).  Since \(u_{i}^+u_{i}^- = 0\),
testing the \(i\)-th equation by \(-u_{i}^-\) gives
\[
 \int_{\Omega} |\nabla u_{i}^-|^{2} - \tau\int_{\Omega}|u_{i}^-|^{2} = 0.
\]
Because \(\tau < \lambda_{1}(\Omega)\), the quadratic form on the left is
coercive, and hence \(u_{i}^- = 0\).  Thus both components are nonnegative.

To prove strict positivity for either sign of \(\beta\), write
\begin{equation}\label{eq:N3-positivity-Schrodinger}
 -\Delta u_{i} = p_{i}(x)u_{i},
 \qquad
 p_{i}(x) = \tau + \mu_{i} u_{i}^{4} + \beta u_{l}.
\end{equation}
Since \(u_{i}, u_{l} \in L^{6}(\Omega)\) and \(\Omega\) is bounded,
\(p_{i} \in L^{3/2}(\Omega)\). We use the truncation argument of
\cite[proof of Theorem~2.3(b), pp.~143--144]{BrezisKato79}. For
\(q \geq 2\), let \(u_{i, M} = \min(u_{i}, M)\) and \(v_{M} = u_{i} u_{i, M}^{q/2 - 1}\).
Testing by \(u_{i} u_{i, M}^{q - 2}\) and using
\(
 |\nabla v_{M}|^{2} \leq \frac{q^{2}}{4(q - 1)}
 \nabla u_{i}\cdot\nabla(u_{i} u_{i, M}^{q - 2})
\)
on both \(\{u_{i} < M\}\) and \(\{u_{i} \geq M\}\), we obtain by Sobolev's inequality
\[
 \|v_{M}\|_{6}^{2} \leq C_{q}\int_{\Omega} |p_{i}|v_{M}^{2}
 \leq C_{q} K\|v_{M}\|_{2}^{2}
     +C_{q}\|p_{i}\chi_{\{|p_{i}| > K\}}\|_{3/2}\|v_{M}\|_{6}^{2}.
\]
For each \(q\), choose \(K\) independently of \(M\) so that
\(C_{q}\|p_{i}\chi_{\{|p_{i}| > K\}}\|_{3/2} < 1/2\).
If \(u_{i} \in L^{q}\), then \(\|v_{M}\|_{2}^{2} \leq \|u_{i}\|_{q}^{q}\).
Absorbing the last term and letting \(M \rightarrow \infty\), we get
\(\|u_{i}\|_{3q}^{q} \leq 2C_{q} K\|u_{i}\|_{q}^{q}\).
Starting at \(q = 2\) and iterating gives \(u_{i} \in L^{q}\) for every
finite \(q\). In particular \(u_{i}^{5}, u_{i}u_{l} \in L^{2}\), so
interior \(W^{2, 2}\) regularity gives \(u_{i} \in C^{0, \alpha}_{\rm loc}\)
for \(0 < \alpha < 1/2\).
The coefficients \(p_{i}\) are now locally bounded. By the interior
Harnack inequality \cite[Theorem~8.20]{GilbargTrudinger} on overlapping
balls in the connected domain \(\Omega\), each component is either
identically zero or strictly positive.
\end{proof}

Testing \eqref{eq:N3-Peps-def} by \(P_{\varepsilon}W_{i}\),
restricting the positive integral to \(B(\xi_{i}, \rho_{i})\) and
using \eqref{eq:N3-core-P-expansion}, we obtain
\[
 \|\mathcal{W}_{i}\|_{\varepsilon}^{2}
 \geq \mu_{i}^{-1/2}\int_{B(\xi_{i}, \rho_{i})}
 W_{i}^{5}P_{\varepsilon}W_{i}
 \longrightarrow \mu_{i}^{-1/2}\int_{B(0, 1)}U^{6} > 0.
\]
Since \(\|\phi_{i}\|_{\varepsilon} \rightarrow 0\), neither component vanishes
identically. Thus once all \(d_{i}^{k}\) vanish,
\eqref{eq:N3-unprojected-multiplier-equation} and
Lemma~\ref{lem:positivity-truncation} give a positive solution of
\eqref{eq:LV-original}.

\section{Green-function interaction and the reduced equations}
\label{sec:reduced-equations}

\subsection{The interaction integral}

To compute \(-\beta\int_{\Omega}\mathcal{W}_{i}\mathcal{W}_{l}Z_{i}^{k}\)
for all \(k\), we differentiate \(\int_{\Omega}(P_{\varepsilon}W_{i})^{2}
P_{\varepsilon}W_{l}\). Its leading coefficient involves
\(\mathcal{K}_{\varepsilon}(a, b)\) in \eqref{eq:N3-K-definition}.
At fixed \(x\), differentiation of \(G_{\varepsilon}(x, a)^{2}\)
in \(a\) gives a nonintegrable singularity of order \(|x-a|^{-3}\).
Near \(a\) we keep \(x-a\) fixed.

\begin{Lem}
\label{lem:N3-K-regularity}
On every compact subset of
\[
 \{(\varepsilon, a, b):\varepsilon \in I_{0},
 \ a, b \in \Omega_{0}, \ |a - b| \geq d_{0}\},
\]
the function \(\mathcal{K}_{\varepsilon}(a, b)\) is positive and \(C^{2}\) in
\((\varepsilon, a, b)\).  Its derivatives of order at most two are uniformly bounded.
\end{Lem}

\begin{proof}
Positivity follows from Lemma~\ref{lem:N3-Green-bounds}.  Choose a smooth
radial cutoff \(\chi\), supported in \(B_{d_{0}/4}(0)\) and equal to one
in \(B_{d_{0}/8}(0)\). Split the integral using \(\chi(x - a)\),
\(\chi(x - b)\) and \(1 - \chi(x - a) - \chi(x - b)\). In the first part put
\(x = a + z\).
By the proof of Lemma~\ref{lem:N3-H-diagonal},
\[
 G_{\varepsilon}(a + z, a) = \frac{\cos(\sqrt\varepsilon\,|z|)}{4\pi|z|}
                    -B_{\varepsilon}(a + z, a),
\]
where \(B_{\varepsilon}\) is smooth jointly in its variables on interior compact
sets. At fixed \(z\), differentiating in \(a\) leaves the cosine
term unchanged, and its first two \(\varepsilon\)-derivatives are bounded
near zero. The other factor \(G_{\varepsilon}(a + z, b)\) is smooth since
\(|a + z - b| \geq 3d_{0}/4\). Thus the integrand and its derivatives through
order two are bounded by \(C(1 + |z|^{-2})\).

Near \(b\), put \(x = b+z\). The squared factor is smooth and
the other factor and its derivatives are bounded by \(C(1+|z|^{-1})\).
In the third integral keep \(x\) fixed. The cutoff and its
derivatives vanish near both poles. Since \(a, b\) stay away from
\(\partial\Omega\), the smooth boundary data for \(B_{\varepsilon}\)
give uniform Dirichlet estimates up to the boundary. These integrable
bounds justify both differentiations.
\end{proof}

For \(m = i, l\) write \(U_{m} = P_{\varepsilon} W_{\rho_{m}, \xi_{m}}\) and set
\begin{equation}\label{eq:N3-triple-overlap}
 \mathcal{I}_{il}(\rho_{i}, \rho_{l}, \xi_{i}, \xi_{l})
 = \int_{\Omega} U_{i}^{2}U_{l},
 \qquad i \neq l.
\end{equation}

\begin{Lem}
\label{lem:N3-triple-overlap}
Fix constants \(0 < c_{0} < C_{0}\), a compact interval
\(I \Subset (0, \lambda_{1}(\Omega))\), and a compact set
\(\Omega_{0} \Subset \Omega\).  Uniformly for \(\varepsilon \in I\),
\(\xi_{i}, \xi_{l} \in \Omega_{0}\), as \(\rho_{i} \rightarrow 0\) with
\[
 c_{0}\rho_{i} \leq \rho_{l} \leq C_{0}\rho_{i},
 \qquad |\xi_{i} - \xi_{l}| \geq d_{0},
\]
we have
\begin{equation}\label{eq:N3-I-leading}
 \mathcal{I}_{il}
 = \gamma_{3}^{3}\rho_{i}\rho_{l}^{1/2}
 \mathcal{K}_{\varepsilon}(\xi_{i}, \xi_{l})
 +o(\rho_{i}\rho_{l}^{1/2}).
\end{equation}
For the derivatives with respect to the first scale and center,
\begin{align}
 \rho_{i}\partial_{\rho_{i}}\mathcal{I}_{il}
 &= \gamma_{3}^{3}\rho_{i}\rho_{l}^{1/2}
 \mathcal{K}_{\varepsilon}(\xi_{i}, \xi_{l})
 +o(\rho_{i}\rho_{l}^{1/2}),
 \label{eq:N3-I-rho-derivative}\\
 \rho_{i}\nabla_{\xi_{i}}\mathcal{I}_{il}
 &= \gamma_{3}^{3}\rho_{i}^{2}\rho_{l}^{1/2}
 \nabla_{a}\mathcal{K}_{\varepsilon}(\xi_{i}, \xi_{l})
 +o(\rho_{i}^{2}\rho_{l}^{1/2}).
 \label{eq:N3-I-xi-derivative}
\end{align}
Here \(\rho_{l}\) and \(\xi_{l}\) are fixed when taking the derivatives.
All three remainders are uniform under the stated restrictions.
\end{Lem}

\begin{proof}
The estimates of Section~\ref{sec:green-scalar} apply on \(I\),
since the Dirichlet resolvent is uniformly bounded there and the centers
stay in a compact subset of \(\Omega\). We estimate
\(\mathcal{I}_{il}\) and
\(\rho_{i}\partial_{\rho_{i}}\mathcal{I}_{il} = 2\int_{\Omega} U_{i}Z_{i}^{0}U_{l}\)
together. By \eqref{eq:N3-basic-pointwise},
\begin{equation}\label{eq:N3-overlap-normalized-dominator}
 \frac{(U_{i}^{2} + 2U_{i}|Z_{i}^{0}|)U_{l}}{\rho_{i}\rho_{l}^{1/2}}
 \leq \frac{C}{(\rho_{i} + |x - \xi_{i}|)^{2}
 (\rho_{l} + |x - \xi_{l}|)}.
\end{equation}
Fix \(0 < r < d_{0}/4\) so that both balls of radius \(r\) lie in
\(\Omega\). On either ball the distance to the other center is at
least \(d_{0}/2\). The integrals of the right-hand side of
\eqref{eq:N3-overlap-normalized-dominator} over
\(B(\xi_{i}, r)\) and \(B(\xi_{l}, r)\) are thus bounded, respectively, by
\[
 C\int_{0}^{r}\frac{s^{2}}{(\rho_{i} + s)^{2}}\,ds \leq Cr,
 \qquad
 C\int_{0}^{r}\frac{s^{2}}{\rho_{l} + s}\,ds \leq Cr^{2}.
\]
The same bounds hold for \(G_{\varepsilon}(x, \xi_{i})^{2}G_{\varepsilon}(x, \xi_{l})\)
integrated on these balls since \(G_{\varepsilon}(x, \xi_{m}) \leq C|x-\xi_{m}|^{-1}\).
Off the two balls, \eqref{eq:N3-P-tail-detailed}--\eqref{eq:N3-Z0-tail-detailed}
give the uniform limits
\[
 \rho_{m}^{-1/2}U_{m} \longrightarrow \gamma_{3}G_{\varepsilon}(x, \xi_{m}),
 \qquad
 2\rho_{i}^{-1/2}Z_{i}^{0} \longrightarrow \gamma_{3}G_{\varepsilon}(x, \xi_{i}).
\]
Thus the two normalized integrands have the same limit. Letting
\(\rho_{i} \rightarrow 0\) and then \(r\downarrow0\) gives
\eqref{eq:N3-I-leading} and \eqref{eq:N3-I-rho-derivative}.

Differentiation in \(\xi_{i}\) at fixed \(x\) would cost a factor
\((\rho_{i}+|x-\xi_{i}|)^{-1}\) in \eqref{eq:N3-overlap-normalized-dominator}.
Using the cutoffs from Lemma~\ref{lem:N3-K-regularity} with sufficiently
small supports, set \(x = \xi_{i}+z\) near \(\xi_{i}\).
At fixed \(z\) we have
\[
 \rho_{i}^{-1/2}
 \big|(\nabla_{x} + \nabla_{\xi_{i}})U_{i}(x)\big|_{x = \xi_{i} + z} \leq C.
\]
Indeed, the bubble and radial corrector in \eqref{eq:N3-second-projection}
are independent of \(\xi_{i}\) at fixed \(z\). The derivative of
\(H_{\varepsilon}(\xi_{i} + z, \xi_{i})\) is bounded by \eqref{eq:N3-H-decomposition},
and the bound for the remainder follows from
\eqref{eq:N3-S-parameter-derivatives} and the interior gradient
estimate in the same proof. On this ball the normalized factor
\(\rho_{l}^{-1/2}U_{l}\) and its gradient are bounded by
\eqref{eq:N3-P-tail-detailed}. Differentiating at fixed \(z\) gives
\[
 \left|\nabla_{\xi_{i}}\!
 \left(\frac{U_{i}(\xi_{i} + z)^{2} U_{l}(\xi_{i} + z)}
 {\rho_{i}\rho_{l}^{1/2}}\right)\right|
 \leq C\left(\frac{1}{|z|} + \frac{1}{|z|^{2}}\right).
\]
The first term comes from \(U_{i}^{2}\), the second from the
argument \(\xi_{i}+z\) of \(U_{l}\). Near \(\xi_{l}\) instead set
\(x = \xi_{l}+z\). Only \(U_{i}^{2}\) depends on \(\xi_{i}\), giving a
bound \(C|z|^{-1}\). The integrals over balls of radius \(a\)
are thus \(O(a)\) and \(O(a^{2})\), respectively. Both local cutoffs
are fixed in translated coordinates. Off the balls,
\eqref{eq:N3-P-tail-detailed}--\eqref{eq:N3-Zj-tail-detailed}
give uniform convergence also for the term with the derivative of
the third cutoff. Letting \(\rho_{i} \to 0\) and then \(a \to 0\) gives
\[
 \frac{\nabla_{\xi_{i}}\mathcal{I}_{il}}{\rho_{i}\rho_{l}^{1/2}}
 \longrightarrow \gamma_{3}^{3}\nabla_{a}\mathcal{K}_{\varepsilon}(\xi_{i}, \xi_{l}),
\]
which proves \eqref{eq:N3-I-xi-derivative}.
\end{proof}

Since \(m_{0} = m_{j}\) by \eqref{eq:N3-Gram-explicit}, the coefficients
in \eqref{eq:N3-interaction-data} can be written as
\begin{align}
 J_{\varepsilon}(\xi_{i}, \xi_{l})
 &= \frac{\gamma_{3}^{3}\mu_{i}^{-1/4}\mu_{l}^{-1/4}}
 {2m_{0}}\,\mathcal{K}_{\varepsilon}(\xi_{i}, \xi_{l}),
 \label{eq:N3-J-explicit}\\
 \partial_{a_{j}}J_{\varepsilon}(\xi_{i}, \xi_{l})
 &= \frac{\gamma_{3}^{3}\mu_{i}^{-1/4}\mu_{l}^{-1/4}}
 {2m_{j}}\,\partial_{a_{j}}\mathcal{K}_{\varepsilon}(\xi_{i}, \xi_{l}),
 \qquad j = 1, 2, 3.
 \label{eq:N3-Q-explicit}
\end{align}
For distinct interior centers, \(J_{\varepsilon} > 0\) and both
coefficients are \(C^{1}\) by Lemma~\ref{lem:N3-K-regularity}.
We impose no sign condition on \(\nabla_{a}J_{\varepsilon}\).

With \(p_{0} = \rho_{i}\) and \(p_{j} = \xi_{i, j}\) as in
\eqref{eq:N3-single-bubble-kernels}, differentiating the square in
\eqref{eq:N3-triple-overlap} gives
\[
 \int_{\Omega}\mathcal{W}_{i} Z_{i}^{k}\mathcal{W}_{l}
 = \frac{\mu_{i}^{-1/4}\mu_{l}^{-1/4}}{2}
 \rho_{i}\partial_{p_{k}}\mathcal{I}_{il}, \qquad k = 0, 1, 2, 3.
\]
The center derivative in Lemma~\ref{lem:N3-triple-overlap} carries
one more power of \(\rho_{i}\) than the scale derivative. We obtain
\begin{align}
 \rho_{i}^{-1}m_{0}^{-1}
 \int_{\Omega}\mathcal{W}_{i}Z_{i}^{0}\mathcal{W}_{l}
 &= J_{\varepsilon}(\xi_{i}, \xi_{l})\rho_{l}^{1/2}
 +o(\rho_{l}^{1/2}),
 \label{eq:N3-direct-scale-interaction}\\
 \rho_{i}^{-2}m_{j}^{-1}
 \int_{\Omega}\mathcal{W}_{i}Z_{i}^{j}\mathcal{W}_{l}
 &= \partial_{a_{j}}J_{\varepsilon}(\xi_{i}, \xi_{l})\rho_{l}^{1/2}
 +o(\rho_{l}^{1/2}).
 \label{eq:N3-direct-position-interaction}
\end{align}

\subsection{The correction in the scale and translation equations}

For \(\phi\) from Proposition~\ref{prop:N3-projected-solution}, put
\begin{equation}\label{eq:N3-Cik-definition}
 \mathcal{C}_{i, k}
 = \bigl(\mathcal{E}_{i}(\mathcal{W} + \phi), Z_{i}^{k}\bigr)_{\varepsilon},
 \qquad k = 0, 1, 2, 3,
\end{equation}
and define
\begin{equation}\label{eq:N3-normalized-residuals-detailed}
 R_{i, 0} = \rho_{i}^{-1}m_{0}^{-1}\mathcal{C}_{i, 0},
 \qquad
 R_{i, \xi_{j}} = \rho_{i}^{-2}m_{j}^{-1}\mathcal{C}_{i, j}.
\end{equation}
The vector \(R_{i, \xi} = (R_{i, \xi_{1}}, R_{i, \xi_{2}}, R_{i, \xi_{3}}) \in \mathbb{R}^{3}\)
collects the three translation projections for component \(i\).
By \eqref{eq:N3-unprojected-multiplier-equation},
\[
 \mathcal{C}_{i, h}
 = \sum_{k = 0}^{3}(Z_{i}^{k}, Z_{i}^{h})_{\varepsilon} d_{i}^{k}.
\]
By \eqref{eq:N3-Gram-detailed} the matrix tends to
\(\operatorname{diag}(m_{0}, m_{1}, m_{2}, m_{3})\), with \(m_{k} > 0\).
Thus the eight residuals vanish exactly when all \(d_{i}^{k} = 0\),
which gives a positive solution of \eqref{eq:LV-original} by
Lemma~\ref{lem:positivity-truncation}.

Since \((\phi_{i}, Z_{i}^{k})_{\varepsilon} = 0\), adding \(\phi\)
to \(\mathcal{W}\) changes the projection by
\[
 -5\mu_{i}\int_{\Omega}\mathcal{W}_{i}^{4}\phi_{i}Z_{i}^{k}
 -\beta\int_{\Omega}(\mathcal{W}_{l}\phi_{i} + \mathcal{W}_{i}\phi_{l})Z_{i}^{k}
 -\int_{\Omega}n_{i}(\phi)Z_{i}^{k}.
\]
We estimate each integral after normalization by
\eqref{eq:N3-normalized-residuals-detailed}.

Recall that \(t = |\sigma|\) and \(\delta = \max\{\rho_{1}, \rho_{2}\}\).
By \eqref{eq:N3-box-rho-ct-bounds}--\eqref{eq:N3-delta-rho-bounds},
in either box
\[
 ct^{2} \leq \delta \leq Ct, \quad \delta \leq C\rho_{i},
 \qquad |\beta|\delta^{1/2} \leq Ct,
 \qquad L_{3} \leq C(1 + |\log t|).
\]
The constants may depend on the fixed box, including \(B, Q\) in
the strong case. Since \(|g_{\varepsilon}(\xi_{i})| +
|\nabla g_{\varepsilon}(\xi_{i})| \leq Ct\), the definitions
\eqref{eq:N3-rhat-detailed} and \eqref{eq:N3-eta-definition} give
\begin{align*}
 e_{\rm E} &\leq C(t\delta + \delta^{2} + |\beta|\delta)
                 \leq Ct\delta^{1/2}, \\
 e_{\rm W} &\leq C(t\delta + \delta^{2} + |\beta|\delta^{3/2 - \nu})
                 \leq Ct\delta^{1 - \nu}.
\end{align*}

\begin{Lem}
\label{lem:N3-diagonal-feedback}
For \(k = 0, 1, 2, 3\), let
\[
 \mathcal{D}_{i, k}
 = -5\mu_{i}\int_{\Omega}\mathcal{W}_{i}^{4}\phi_{i}Z_{i}^{k}.
\]
Then, uniformly in both parameter boxes,
\begin{equation}\label{eq:N3-diagonal-feedback-small}
 \rho_{i}^{-1}|\mathcal{D}_{i, 0}|
 +\sum_{j = 1}^{3}\rho_{i}^{-2}|\mathcal{D}_{i, j}|
 = o(|\sigma|).
\end{equation}
\end{Lem}

\begin{proof}
Since \((\phi_{i}, Z_{i}^{k})_{\varepsilon} = 5\int_{\Omega} W_{i}^{4}\psi_{i}^{k}\phi_{i} = 0\)
for \(W_{i} = W_{\rho_{i}, \xi_{i}}\) and
\(\psi_{i}^{k} = \rho_{i}\partial_{p_{k}}W_{i}\), we have
\begin{equation}\label{eq:N3-diagonal-cancellation}
\begin{aligned}
 \mathcal{D}_{i, k}
 = -5\int_{\Omega}
 \left[(P_{\varepsilon} W_{i})^{4}Z_{i}^{k} - W_{i}^{4}\psi_{i}^{k}\right]\phi_{i}.
\end{aligned}
\end{equation}
After this cancellation on \(\Omega\), split the difference
in \eqref{eq:N3-diagonal-cancellation} at \(|x-\xi_{i}| = r\),
choosing the balls \(B(\xi_{i}, 4r) \subset \Omega\) disjoint.
Write \(\mathcal{D}_{i, k}(B_{i})\) for the contribution from \(B_{i} = B(\xi_{i}, r)\).
In \(B_{i}\), set \(x = \xi_{i} + \rho_{i} z\). Since
\(\varpi(x/\delta) \leq C(1 + |z|)^{-1}\) there by
\eqref{eq:N3-delta-rho-bounds} and \eqref{eq:N3-weight-definition},
\eqref{eq:N3-correction-two-norms} gives
\begin{equation}\label{eq:N3-own-core-pointwise}
 |\rho_{i}^{1/2}\phi_{i}(\xi_{i} + \rho_{i} z)|
 \leq Ce_{\rm W}(1 + |z|)^{-\nu}
 \quad\hbox{for }|z| \leq r/\rho_{i}.
\end{equation}
For \(|z| \leq r/\rho_{i}\), we keep \(H_{\varepsilon}\) unexpanded
in \eqref{eq:N3-second-projection} to retain linear growth in \(|z|\).
Write \(\rho = \rho_{i}\), \(\xi = \xi_{i}\), \(W = W_{i}\),
\(Z^{k} = Z_{i}^{k}\), and \(\psi^{k} = \rho\partial_{p_{k}}W\).
The projection formula, the local Lipschitz bound
\(\lvert H_{\varepsilon}(\xi + \rho z, \xi) - g_{\varepsilon}(\xi)\rvert
\leq C\rho\lvert z\rvert\), and the bounds on \(D_{\varepsilon}\) give
\[
\begin{split}
 &\bigl|\rho^{1/2}(P_{\varepsilon} W - W)(\xi + \rho z)\bigr|
 +\bigl|\rho^{1/2}(Z^{0} - \psi^{0})(\xi + \rho z)\bigr|\\
 &\hspace{3em}\leq C\bigl(\rho|g_{\varepsilon}(\xi)|
                     +\rho^{2}(1 + |z|)\bigr),
 \qquad |z| \leq r/\rho.
\end{split}
\]
Here the parameter derivatives of the projection remainder contribute
\(O(\rho^{3 - \vartheta})\), which is absorbed into \(O(\rho^{2})\).
For translations, differentiating \eqref{eq:N3-second-projection}
at fixed \(x\) and using the cancellation in
\eqref{eq:N3-core-Zj-expansion} gives
\[
 \bigl|\rho^{1/2}(Z^{j} - \psi^{j})(\xi + \rho z)\bigr|
 \leq C\rho^{2}, \qquad j = 1, 2, 3.
\]
To estimate the bracket in \eqref{eq:N3-diagonal-cancellation}, write
\[
\begin{aligned}
 (P_{\varepsilon} W_{i})^{4}Z_{i}^{k} - W_{i}^{4}\psi_{i}^{k}
 &= \bigl[(P_{\varepsilon} W_{i})^{4} - W_{i}^{4}\bigr]\psi_{i}^{k}
   +(P_{\varepsilon} W_{i})^{4}(Z_{i}^{k} - \psi_{i}^{k}).
\end{aligned}
\]
Since \(0 < P_{\varepsilon} W_{i} \leq CW_{i}\) by \eqref{eq:N3-basic-pointwise},
the difference of fourth powers is bounded by
\(CW_{i}^{3}|P_{\varepsilon} W_{i} - W_{i}|\). Multiply by \(|\phi_{i}|\)
and include the Jacobian \(\rho_{i}^{3}\). By
\eqref{eq:N3-own-core-pointwise}, each term is now bounded by
\[
 C\bigl(\rho_{i}|g_{\varepsilon}(\xi_{i})| + \rho_{i}^{2}\bigr)e_{\rm W}
 \begin{cases}
 (1 + |z|)^{-3 - \nu},& k = 0, \\
 (1 + |z|)^{-4 - \nu},& k = j.
 \end{cases}
\]
Indeed, \(\Psi^{j}\) decays one power faster than \(\Psi^{0}\), and
the bound for \(Z^{j} - \psi^{j}\) has no factor \(1 + |z|\).
Both powers are integrable since \(\nu > 0\). Thus
\begin{align*}
 \rho_{i}^{-1}|\mathcal{D}_{i, 0}(B_{i})|
 &\leq C\bigl(|g_{\varepsilon}(\xi_{i})| + \rho_{i}\bigr)e_{\rm W}, \\
 \rho_{i}^{-2}|\mathcal{D}_{i, j}(B_{i})|
 &\leq C\left(\frac{|g_{\varepsilon}(\xi_{i})|}{\rho_{i}} + 1\right)e_{\rm W}.
\end{align*}

Since \(\rho_{i} \geq c\delta\), \(\delta \geq ct^{2}\), and
\(e_{\rm W} \leq Ct\delta^{1-\nu}\), the larger of the two
bounds satisfies
\[
 \left(\frac{|g_{\varepsilon}(\xi_{i})|}{\rho_{i}} + 1\right)e_{\rm W}
 \leq C(t + \delta)t\delta^{-\nu}
 \leq Ct^{2}\delta^{-\nu} \leq Ct^{2 - 2\nu} = o(t).
\]
Outside \(B_{i}\), the bracket in \eqref{eq:N3-diagonal-cancellation}
is \(O(\rho_{i}^{5/2})\) for \(k = 0\) and \(O(\rho_{i}^{7/2})\) for
\(k = j\) by \eqref{eq:N3-P-tail-detailed}--\eqref{eq:N3-Zj-tail-detailed}.
Since \(\|\phi_{i}\|_{6} \leq Ce_{\rm E}\), either normalization gives
\(O(\rho_{i}^{3/2}e_{\rm E}) = O(t\delta^{2}) = o(t)\).
\end{proof}

\begin{Lem}
\label{lem:N3-linear-coupling-feedback}
Let
\[
 \mathcal{B}_{i, k} = -\beta\int_{\Omega}
 (\mathcal{W}_{l}\phi_{i} + \mathcal{W}_{i}\phi_{l})Z_{i}^{k}.
\]
Then
\begin{equation}\label{eq:N3-linear-coupling-small}
 \rho_{i}^{-1}|\mathcal{B}_{i, 0}|
 +\sum_{j = 1}^{3}\rho_{i}^{-2}|\mathcal{B}_{i, j}|
 \leq C|\beta|L_{3}e_{\rm E} = o(|\sigma|).
\end{equation}
The same bound holds with either \(\phi_{m}\) in the integrand
replaced by its truncation error
\(d_{\mathcal{W}_{m}}(\phi_{m})\) from \eqref{eq:N3-truncation-defect}.
\end{Lem}

\begin{proof}
By \eqref{eq:N3-product-scale-Lp} and Sobolev embedding,
\[
 |\beta|\rho_{i}^{-1}
 \left(\left|\int\mathcal{W}_{l}\phi_{i}Z_{i}^{0}\right|
 +\left|\int\mathcal{W}_{i}\phi_{l}Z_{i}^{0}\right|\right)
 \leq C|\beta|e_{\rm E}.
\]
Similarly, \eqref{eq:N3-product-trans-smooth} gives
\[
 |\beta|\rho_{i}^{-2}
 \left|\int\mathcal{W}_{l}\phi_{i}Z_{i}^{j}\right|
 \leq C|\beta|e_{\rm E}.
\]
Both factors of \(\mathcal{W}_{i}Z_{i}^{j}\) are centered at
\(\xi_{i}\), so \eqref{eq:N3-product-trans-smooth} does not apply.
On \(B(\xi_{i}, r)\), \(0 < r < r_{0}\), combine
\eqref{eq:N3-product-trans-L1} with \eqref{eq:N3-wrong-center-pointwise}.
Outside, \(|\mathcal{W}_{i}Z_{i}^{j}| \leq C_{r}\rho_{i}^{2}\)
by \eqref{eq:N3-basic-pointwise}. Hence
\begin{align*}
 |\beta|\rho_{i}^{-2}\left|\int\mathcal{W}_{i}\phi_{l}Z_{i}^{j}\right|
 &\leq C|\beta|L_{3}\|\phi_{l}\|_{L^{\infty}(B(\xi_{i}, r))}
 +C|\beta|\|\phi_{l}\|_{6}\\
 &\leq C|\beta|L_{3}e_{\rm E}.
\end{align*}
As \(|\beta|e_{\rm E} \leq Ct|\beta|\delta^{1/2} \leq Ct^{2}\) and
\(L_{3} \leq C(1 + |\log t|)\) by
\eqref{eq:N3-orders-ct}--\eqref{eq:N3-rhat-log-small}, this proves
\eqref{eq:N3-linear-coupling-small}. The same bounds apply with
\(\phi_{m}\) replaced by \(d_{\mathcal{W}_{m}}(\phi_{m})\), since
\(|d_{\mathcal{W}_{m}}(\phi_{m})| \leq |\phi_{m}|\) by
\eqref{eq:N3-truncation-defect}.
\end{proof}

\begin{Lem}
\label{lem:N3-nonlinear-feedback}
In the notation of the proof of Lemma~\ref{lem:N3-nonlinear-estimates},
write \(n_{i}(\phi) = \mathcal{N}_{i}^{\rm sc} + \beta\mathcal{N}_{i}^{\rm pr}\),
where
\[
 \mathcal{N}_{i}^{\rm sc} = \mu_{i}F_{\mathcal{W}_{i}}(\phi_{i}), \qquad
 \mathcal{N}_{i}^{\rm pr} = P_{\mathcal{W}_{i}, \mathcal{W}_{l}}(\phi_{i}, \phi_{l}).
\]
Then
\begin{equation}\label{eq:N3-nonlinear-feedback-small}
\begin{aligned}
 &\rho_{i}^{-1}\left|\int_{\Omega}
 (\mathcal{N}_{i}^{\rm sc} + \beta\mathcal{N}_{i}^{\rm pr})Z_{i}^{0}\right|\\
 &\qquad+
 \sum_{j = 1}^{3}\rho_{i}^{-2}\left|\int_{\Omega}
 (\mathcal{N}_{i}^{\rm sc} + \beta\mathcal{N}_{i}^{\rm pr})Z_{i}^{j}\right|
 = o(|\sigma|).
\end{aligned}
\end{equation}
\end{Lem}

\begin{proof}
To compare \(|\phi_{i}|^{5}\) with \(\mathcal{W}_{i}^{3}\phi_{i}^{2}\),
take \(B_{i} = B(\xi_{i}, r)\) with \(r\) small and \(\rho_{i} < r\).
For \(x \in B_{i}\), \(y \in B(\xi_{i}, \rho_{i})\), \(x \ne y\),
boundedness of \(H_{\varepsilon}\) gives
\(G_{\varepsilon}(x, y) \geq (8\pi|x-y|)^{-1}\) after decreasing \(r\).
Green representation yields
\[
 \mathcal{W}_{i}(x) \geq
 \frac{c}{|x - \xi_{i}| + \rho_{i}}
 \int_{B(\xi_{i}, \rho_{i})} W_{\rho_{i}, \xi_{i}}^{5}
 \geq \frac{c\rho_{i}^{1/2}}{|x - \xi_{i}| + \rho_{i}}.
\]
Taking \(x = \xi_{i} + \rho_{i} z\) in \eqref{eq:N3-own-core-pointwise},
we obtain \(|\phi_{i}|/\mathcal{W}_{i} \leq Ce_{\rm W}(1 + |z|)^{1 - \nu}\).
Since \(|z| \leq r/\rho_{i}\), \eqref{eq:N3-delta-rho-bounds}
and \eqref{eq:N3-eta-orders} yield
\begin{equation}\label{eq:N3-relative-core-correction}
 \sup_{B(\xi_{i}, r)}\frac{|\phi_{i}|}{\mathcal{W}_{i}}
 \leq Ce_{\rm W}\delta^{\nu - 1} = O(|\sigma|) = o(1)
\end{equation}
in both parameter boxes. By \eqref{eq:N3-positive-fifth} the quintic
remainder on \(B_{i}\) is therefore bounded by \(C\mathcal{W}_{i}^{3}\phi_{i}^{2}\).
Pairing with the scale and translation modes gives
\begin{align}
 \rho_{i}^{-1}\left|\int_{B_{i}}\mathcal{N}_{i}^{\rm sc}Z_{i}^{0}\right|
 &\leq C\frac{e_{\rm W}^{2}}{\rho_{i}},
 \label{eq:N3-nonlinear-core-scale}\\
 \rho_{i}^{-2}\left|\int_{B_{i}}\mathcal{N}_{i}^{\rm sc}Z_{i}^{j}\right|
 &\leq C\frac{e_{\rm W}^{2}}{\rho_{i}^{2}}.
 \label{eq:N3-nonlinear-core-position}
\end{align}
Indeed, after \(x = \xi_{i} + \rho_{i} z\), the integrands before division
by \(\rho_{i}\) or \(\rho_{i}^{2}\), including the Jacobian, are bounded by
\(Ce_{\rm W}^{2}(1 + |z|)^{-4 - 2\nu}\) for the scale mode and by
\(Ce_{\rm W}^{2}(1 + |z|)^{-5 - 2\nu}\) for translations, by
\eqref{eq:N3-basic-pointwise} and \eqref{eq:N3-own-core-pointwise}.
By \eqref{eq:N3-strong-rho-two-sided-sigma} and
\eqref{eq:N3-box-rho-ct-bounds}, \(\delta \geq ct^{2}\) in both boxes.
For the larger quotient this gives
\[
 \frac{e_{\rm W}^{2}}{\rho_{i}^{2}}
 \leq Ct^{2}\delta^{-2\nu} \leq Ct^{2 - 4\nu} = o(t).
\]
This last step requires \(\nu < 1/4\).

Outside \(B_{i}\), \(|Z_{i}^{0}| \leq C\rho_{i}^{1/2}\) and
\(|Z_{i}^{j}| \leq C\rho_{i}^{3/2}\). Here \(\mathcal{W}_{i} = O(\rho_{i}^{1/2})\) and
\(\|\phi_{i}\|_{6} \leq Ce_{\rm E}\), so
\[
 \|\mathcal{W}_{i}^{3}\phi_{i}^{2}\|_{L^{1}(\Omega \setminus B_{i})}
  \leq C\rho_{i}^{3/2}e_{\rm E}^{2},
 \qquad
 \||\phi_{i}|^{5}\|_{L^{1}(\Omega \setminus B_{i})} \leq Ce_{\rm E}^{5}.
\]
Since \(e_{\rm E} \leq Ct\delta^{1/2}\), either normalization gives
\[
 C(\rho_{i}e_{\rm E}^{2} + \rho_{i}^{-1/2}e_{\rm E}^{5})
 \leq C(t^{2} + t^{5})\delta^{2} = o(t).
\]

In \eqref{eq:N3-product-decomposition} the two terms containing a
projected bubble satisfy Lemma~\ref{lem:N3-linear-coupling-feedback}.
Each remaining term is bounded by \(|\phi_{i}\phi_{l}|\) by
\eqref{eq:N3-truncation-defect}. H\"older's inequality with exponents
\(6, 6, 3/2\) and \eqref{eq:N3-Lq-below3}--\eqref{eq:N3-translation-Lp-sharp} give
\begin{align*}
 \rho_{i}^{-1}\int_{\Omega}|\phi_{i}\phi_{l}Z_{i}^{0}|
 &\leq C\rho_{i}^{-1/2}e_{\rm E}^{2}, \\
 \rho_{i}^{-2}\int_{\Omega}|\phi_{i}\phi_{l}Z_{i}^{j}|
 &\leq C\rho_{i}^{-1/2}L_{3}^{2/3}e_{\rm E}^{2}.
\end{align*}
After multiplication by \(|\beta|\), both bounds are controlled by
\[
 |\beta|\rho_{i}^{-1/2}L_{3}^{2/3}e_{\rm E}^{2}
 \leq Ct^{2}|\beta|\delta^{1/2}L_{3}^{2/3}
 \leq Ct^{3}L_{3}^{2/3} = o(t).
\]
Here the factor \(|\beta|\delta^{1/2}\) is \(O(t)\) even for fixed
nonzero \(\beta\) by \eqref{eq:N3-box-rho-strong-bounds}.
This proves \eqref{eq:N3-nonlinear-feedback-small}.
\end{proof}

The table uses \(ct \leq \delta \leq Ct\) in \(\mathcal{P}_{1}\) and
retains \(\delta\) in \(\mathcal{P}_{2}(B, Q)\), where the widths can
be as small as order \(t^{2}\).

\begin{table}[ht]
\centering
\small
\begin{tabular}{>{\raggedright\arraybackslash}p{0.27\textwidth}|
                >{\centering\arraybackslash}p{0.27\textwidth}|
                >{\centering\arraybackslash}p{0.30\textwidth}}
term & critical box & strong box\\
& \(c|\sigma| \leq \delta \leq C|\sigma|\)
& \(\begin{gathered}
   c (t/|\beta|)^{2} \leq \delta \leq C (t/|\beta|)^{2}, \\
   0 < |\beta| \leq B, \quad h \geq Q
  \end{gathered}\)\\ \hline
diagonal term \(\mathcal{D}_{i, k}\)
& \(O(\delta^{2 - \nu})\)
& \(O(|\sigma|^{2}\delta^{-\nu})\)\\
linear coupling term \(\mathcal{B}_{i, k}\) and linear defects
& \(O(|\sigma|^{1/2}\delta^{3/2}L_{3})\)
& \(O(|\sigma|^{2}L_{3})\)\\
quintic remainder \(\mathcal{N}_{i}^{\rm sc}\)
& \(O(\delta^{2 - 2\nu})\)
& \(O(|\sigma|^{2}\delta^{-2\nu})\)\\
quadratic terms in \(\beta\mathcal{N}_{i}^{\rm pr}\)
& \(O(\delta^{3}L_{3}^{2/3})\)
& \(O(|\sigma|^{3}L_{3}^{2/3})\)
\end{tabular}
\caption{Bounds for the normalized contributions of the correction.
Each entry is \(o(|\sigma|)\). In the strong box this holds for each
fixed \(B, Q\) by \(c_{B}|\sigma|^{2} \leq \delta \leq C_{Q}|\sigma|\) and
\(0 < \nu < 1/4\).}
\label{tab:N3-feedback-orders}
\end{table}

\subsection{Expansion of the normalized residuals}

\begin{Prop}
\label{prop:N3-reduced-expansions}
Uniformly in \(\mathcal{P}_{1}\) and in each \(\mathcal{P}_{2}(B, Q)\)
with \(B, Q\) fixed, the normalized residuals
\eqref{eq:N3-normalized-residuals-detailed} at the projected solution satisfy
\begin{equation}\label{eq:N3-scale-expansion}
 R_{i, 0}
 = a_{i} g_{\varepsilon}(\xi_{i}) + \frac{a_{i}}{4}\varepsilon\rho_{i}
 -\beta J_{\varepsilon}(\xi_{i}, \xi_{l})\rho_{l}^{1/2}
 +r_{i, 0},
\end{equation}
and
\begin{equation}\label{eq:N3-position-expansion}
 R_{i, \xi}
 = a_{i}\nabla g_{\varepsilon}(\xi_{i})
 -\beta\rho_{l}^{1/2}\nabla_{a}J_{\varepsilon}(\xi_{i}, \xi_{l})
 +r_{i, \xi},
\end{equation}
where
\begin{equation}\label{eq:N3-reduced-remainder-uniform}
 \max_{i = 1, 2}\bigl(|r_{i, 0}| + |r_{i, \xi}|\bigr)
 = o(|\sigma|)
\end{equation}
as \(|\sigma| \rightarrow 0\). Here \(l \neq i\). The constants are given by
\eqref{eq:N3-scalar-constants}, and the interaction coefficients by
\eqref{eq:N3-J-explicit}--\eqref{eq:N3-Q-explicit}.  In particular,
\(a_{i}, J_{\varepsilon} > 0\).
\end{Prop}

\begin{proof}
By \eqref{eq:N3-residual-operator-detailed} and the orthogonality
of \(\phi_{i}\) to \(Z_{i}^{k}\), we have
\[
\begin{aligned}
 \mathcal{C}_{i, k}
 &= (\mathcal{S}_{i}, Z_{i}^{k})_{\varepsilon}
    -\beta\int_{\Omega} \mathcal{W}_{i}\mathcal{W}_{l} Z_{i}^{k}\\
 &\quad + \mathcal{D}_{i, k} + \mathcal{B}_{i, k}
    -\int_{\Omega} n_{i}(\phi)Z_{i}^{k}.
\end{aligned}
\]
After \eqref{eq:N3-normalized-residuals-detailed} the second line is
\(o(t)\) by Lemmas~\ref{lem:N3-diagonal-feedback}--\ref{lem:N3-nonlinear-feedback}.
The scalar terms follow from Corollary~\ref{cor:N3-scalar-projections}.
In \eqref{eq:N3-direct-scale-interaction}--\eqref{eq:N3-direct-position-interaction}
the errors multiplied by \(\beta\) are \(o(t)\), since
\[
 |\beta|\rho_{l}^{1/2} =
 \begin{cases}
 t|\gamma|\ell_{l},& \mathcal{P}_{1}, \\
 t\widehat\ell_{l},& \mathcal{P}_{2}(B, Q).
 \end{cases}
\]
This proves \eqref{eq:N3-reduced-remainder-uniform}. The residuals
depend continuously on the parameters by
Proposition~\ref{prop:N3-projected-solution} and their definition
in \eqref{eq:N3-Cik-definition}--\eqref{eq:N3-normalized-residuals-detailed}.
\end{proof}

\section{Finite-dimensional degree arguments}\label{sec:degree-arguments}

We first solve for \(\ell_{1}, \ell_{2}\) in the limiting equations,
then use degree to solve \(R_{i, 0} = 0\), \(R_{i, \xi} = 0\).

\begin{proof}[Proof of Proposition~\ref{prop:N3-transition-classification}]
The position equations in \eqref{eq:N3-transition-map} give
\eqref{eq:N3-transition-position-explicit}. Since the scale equations
are independent of the displacements, the Jacobian is block triangular with
\[
 \det D\mathcal{F}_{s, \gamma}(p)
 = (4b_{1}b_{2}\ell_{1}\ell_{2} - \gamma^{2}j_{1}j_{2})
   \prod_{i = 1}^{2}\det(s a_{i}H_{i}).
\]
This proves \eqref{eq:N3-transition-determinant}.

For \(\gamma > 0\), multiplying equation \(i\) of
\eqref{eq:N3-transition-scale-map} by \(\ell_{i}/j_{i}\) gives
\[
 \frac{b_{1}\ell_{1}^{3} - sA_{1}\ell_{1}}{j_{1}}
 = \gamma\ell_{1}\ell_{2}
 = \frac{b_{2}\ell_{2}^{3} - sA_{2}\ell_{2}}{j_{2}} =: u.
\]
For \(\ell_{i} > 0\) with \(b_{i}\ell_{i}^{2} > sA_{i}\), each cubic
increases from zero to infinity with positive derivative. Its inverse
\(\ell_{i}(u)\) satisfies
\[
 (3b_{i}\ell_{i}^{2} - sA_{i})\ell_{i}'(u) = j_{i}, \qquad
 \ell_{i}(u) \sim (j_{i}u/b_{i})^{1/3}\quad (u \rightarrow \infty).
\]
Conversely, division by \(\ell_{i}(u)/j_{i}\) recovers the scale
equations. Thus positive pairs correspond bijectively to roots of
\(\gamma_{s}(u):= u/(\ell_{1}(u)\ell_{2}(u)) = \gamma\), \(u > 0\).
We have \(\gamma_{s}(u) \to \infty\) as \(u \to \infty\).
Logarithmic differentiation with
\(b_{i}\ell_{i}^{2}-sA_{i} = \gamma_{s}(u)j_{i}\ell_{3-i}\) gives
\[
\begin{aligned}
 \frac{u\gamma_{s}'(u)}{\gamma_{s}(u)}
 &= 1 - \sum_{i = 1}^{2}\frac{b_{i}\ell_{i}^{2} - sA_{i}}
                                  {3b_{i}\ell_{i}^{2} - sA_{i}}\\
 &= \frac{\ell_{1}\ell_{2}
      (4b_{1}b_{2}\ell_{1}\ell_{2} - \gamma_{s}(u)^{2}j_{1}j_{2})}
     {(3b_{1}\ell_{1}^{2} - sA_{1})(3b_{2}\ell_{2}^{2} - sA_{2})}.
\end{aligned}
\]
The denominator is positive, so \eqref{eq:N3-transition-determinant}
gives degeneracy precisely at \(\gamma_{s}'(u) = 0\).

For \(s = 1\), \(\ell_{i}(0+) = \sqrt{A_{i}/b_{i}}\) and each fraction
in the sum is less than \(1/3\). Thus \(\gamma_{1}\) increases from
zero to infinity with positive derivative. The unique positive scale
pair at \(\gamma = 0\) gives \eqref{eq:N3-scalar-zero}, also nondegenerate.
The implicit function theorem extends \(p_+\) through zero to a
\(C^{1}\) branch of nondegenerate zeros on \((-\gamma_{0}, \infty)\),
with positive scales for \(\gamma_{0} > 0\) small.

For \(s = -1\), \(b_{i}\ell_{i}^{2} + A_{i} = \gamma j_{i}\ell_{3 - i}\)
excludes \(\gamma \leq 0\). As \(u\downarrow0\),
\(\ell_{i}(u) \sim j_{i}u/A_{i}\), so \(\gamma_{-1}(u) \rightarrow \infty\).
Now
\[
 \frac{u\gamma_{-1}'(u)}{\gamma_{-1}(u)}
 = \frac{1}{3} - \sum_{i = 1}^{2}\frac{2A_{i}}{3(3b_{i}\ell_{i}^{2} + A_{i})}
\]
increases strictly from \(-1\) to \(1/3\) since \(\ell_{i}\) increases
from zero to infinity. Hence \(\gamma_{-1}\) decreases to its unique
minimum \(\gamma_* > 0\), then increases to infinity. There is no positive
pair below \(\gamma_*\), one degenerate pair at \(\gamma_*\) and two
nondegenerate pairs above it. Inverting
\(\gamma_{-1}\) on either side of its minimum gives the \(C^{1}\) branches
\(p_-^{(1)}, p_-^{(2)}\), ordered by \(\ell_{1}\) since \(\ell_{1}' > 0\).
\end{proof}

\begin{proof}[Proof of Theorem~\ref{thm:N3-transition}]
Let \(\sigma = st\), \(0 < t < \min\{\varepsilon_{0},
\lambda_{1}(\Omega) - \varepsilon_{0}\}\). With \(\beta = \gamma\sqrt{t}\),
\(\rho_{i} = t\ell_{i}^{2}\) and \(\xi_{i} = \bar{\xi}_{i} + st\eta_{i}\), put
\[
 \widetilde{\mathcal{F}}_{s, t, \gamma}(p)
 = t^{-1}(R_{1, 0}, R_{2, 0}, R_{1, \xi}, R_{2, \xi}).
\]
The residuals are continuous by Proposition~\ref{prop:N3-projected-solution}
and \eqref{eq:N3-normalized-residuals-detailed}. Given compact
\(I \subset \mathbb{R}\) and \(K \Subset (0, \infty)^{2} \times \mathbb{R}^{6}\),
choose \(c_{0}, C_{0}\) in \eqref{eq:N3-box-ct} so that the parameters
belong to \(\mathcal{P}_{1}\) for all \((\gamma, p) \in I \times K\).
Taylor expansion at \((\varepsilon_{0}, \bar\xi_{i})\) using
Lemma~\ref{lem:N3-robin-parameter}, \eqref{eq:N3-scalar-data} and
\eqref{eq:N3-transversality} gives, uniformly there,
\[
\begin{aligned}
 \frac{a_{i}}{t}g_{\varepsilon}(\xi_{i}) &= -sA_{i} + O(t),&
 \frac{\nabla g_{\varepsilon}(\xi_{i})}{t}
 &= s(H_{i}\eta_{i} + c_{i}) + o(1), \\
 \frac{a_{i}\varepsilon\rho_{i}}{4t} &= b_{i}\ell_{i}^{2} + O(t),&
 \frac{\beta\sqrt{\rho_{l}}}{t} &= \gamma\ell_{l}.
\end{aligned}
\]
By Lemma~\ref{lem:N3-K-regularity}, the coefficients
\(J_{\varepsilon}(\xi_{i}, \xi_{l})\) and
\(\nabla_{a}J_{\varepsilon}(\xi_{i}, \xi_{l})\) converge uniformly
to \(j_{i}\) and \(q_{i}\). Dividing
\eqref{eq:N3-scale-expansion}--\eqref{eq:N3-position-expansion}
by \(t\) and using \eqref{eq:N3-reduced-remainder-uniform}, we obtain
\begin{equation}\label{eq:N3-critical-map-uniform-convergence}
 \sup_{\gamma \in I}\sup_{p \in K}
 |\widetilde{\mathcal{F}}_{s, t, \gamma}(p) - \mathcal{F}_{s, \gamma}(p)|
 \longrightarrow 0
 \qquad\hbox{as }t\downarrow0.
\end{equation}

For \(s = 1\) take \(p_* = p_+(\gamma)\) on \(I_+\), and for \(s = -1\) take
\(p_* = p_-^{(m)}(\gamma)\), \(m = 1, 2\), on \(I_-\).
By Proposition~\ref{prop:N3-transition-classification} and compactness
of the graphs, choose \(\varrho, c > 0\) uniformly on each interval
so that both scales are positive and \(\|(D\mathcal{F}_{s, \gamma})^{-1}\| \leq 1/c\)
on \(\overline B_{\varrho}(p_*)\). On \(I_-\) also take
\(2\varrho < \min_{I_-}|p_-^{(1)}-p_-^{(2)}|\).
Since \(D\mathcal{F}_{s, \gamma}\) is affine, its average from \(p_*\)
to \(p\) equals its midpoint value. Thus on each ball
\[
 |\mathcal{F}_{s, \gamma}(p)|
 = \left|D\mathcal{F}_{s, \gamma}\!\left(\frac{p + p_*}{2}\right)(p - p_*)\right|
 \geq c|p - p_*|.
\]
Take \(K\) to be the compact union of the closed balls for the chosen
interval. For \(t\) below a common threshold on this interval, \eqref{eq:N3-critical-map-uniform-convergence}
gives
\[
 \sup_{K}|\widetilde{\mathcal{F}}_{s, t, \gamma} - \mathcal{F}_{s, \gamma}|
 < c\varrho \leq \min_{\partial B_{\varrho}(p_*)}|\mathcal{F}_{s, \gamma}|.
\]
The straight-line homotopy avoids zero on the boundary. Since \(p_*\)
is the only limiting zero in the ball,
\[
 \deg(\widetilde{\mathcal{F}}_{s, t, \gamma}, B_{\varrho}(p_*), 0)
 = \operatorname{sgn}\det D\mathcal{F}_{s, \gamma}(p_*) \neq 0.
\]
At any zero \(p_{t, \gamma}\) of \(\widetilde{\mathcal{F}}_{s, t, \gamma}\)
in the ball, all \(d_{i}^{k}\) vanish by \eqref{eq:N3-Gram-detailed}
and \eqref{eq:N3-unprojected-multiplier-equation}.
Lemma~\ref{lem:positivity-truncation} gives a positive solution.
By the midpoint estimate, \eqref{eq:N3-correction-two-norms} and \eqref{eq:N3-orders-ct},
\[
\begin{aligned}
 c|p_{t, \gamma} - p_*| &\leq
 \sup_{K}|\widetilde{\mathcal{F}}_{s, t, \gamma} - \mathcal{F}_{s, \gamma}| = o(1), \\
 \|\phi\|_{H_{0}^{1}} &\leq C\|\phi\|_{\varepsilon} \leq Ct^{3/2}.
\end{aligned}
\]
This proves \eqref{eq:N3-upper-uniform-selection} and
\eqref{eq:N3-lower-uniform-selection}, indexing the latter zeros by \(m\).

To distinguish the solutions on \(I_-\), recall that
\(\rho_{i} = t\ell_{i}^{2}\) and \(\sqrt{t}\,\|W_{\rho_{i}, \xi_{i}}\|_{\infty} = \alpha_{3}/\ell_{i}\).
By \eqref{eq:N3-second-projection} and \eqref{eq:N3-global-small-correction},
\[
 \left|\sqrt{t}\,\|w_{i}\|_{\infty} -
 \frac{\alpha_{3}\mu_{i}^{-1/4}}{\ell_{i}}\right|
 \leq \sqrt{t}\,\|\phi_{i}\|_{\infty} + C\sqrt{t\rho_{i}} = o(1).
\]
The two limiting reciprocals \(1/\ell_{1}\) are uniformly separated on
\(I_-\) by continuity and compactness. Hence the first-component
heights are distinct for small \(t\) by \eqref{eq:N3-lower-uniform-selection}.
\end{proof}

\begin{proof}[Proof of Corollary~\ref{cor:N3-perturbative}]
Fix \(I_{+} \Subset (-\gamma_{0}, \infty)\) with zero in its interior.
If \(0 < \omega(t) \to 0\), then \([-\omega(t), \omega(t)] \subset I_{+}\)
for small \(t\). By \eqref{eq:N3-upper-uniform-selection},
\[
 \sup_{|\gamma| \leq \omega(t)}|p_{t, \gamma} - p_+(0)|
 \leq \sup_{\gamma \in I_+}|p_{t, \gamma} - p_+(\gamma)|
 + \sup_{|\gamma| \leq \omega(t)}|p_+(\gamma) - p_+(0)| \rightarrow 0
\]
by continuity of \(p_+\). Now use \eqref{eq:N3-scalar-zero} and
\(\gamma = \beta/\sqrt{t}\) to obtain \eqref{eq:N3-perturbative-asymptotics}
uniformly. For a prescribed family take
\(\omega(t) = |\beta(t)|/\sqrt{t} + t\) near zero.
\end{proof}

\begin{proof}[Proof of Theorem~\ref{thm:N3-symmetric-competition}]
By \(G_{\varepsilon}(-x, -y) = G_{\varepsilon}(x, y)\), the Robin function
is even and \(J_{\varepsilon}(-a, -b) = J_{\varepsilon}(a, b)\) in
\eqref{eq:N3-interaction-data}. Since \(\bar{\xi}_{2} = -\bar{\xi}_{1}\) and
\(\mu_{1} = \mu_{2}\),
\[
 H_{2} = H_{1}, \quad c_{2} = -c_{1}, \quad q_{2} = -q_{1}, \qquad
 A_{i} = A, \quad b_{i} = b, \quad j_{i} = j.
\]
For \(s = 1\), \(\gamma = -h\) the scale equations become
\begin{equation}\label{eq:N3-symmetric-algebra}
 b\ell_{1}^{2} + hj\ell_{2} = A, \qquad b\ell_{2}^{2} + hj\ell_{1} = A.
\end{equation}
Their difference gives
\begin{equation}\label{eq:N3-symmetric-factorization}
 (\ell_{1} - \ell_{2})\bigl(b(\ell_{1} + \ell_{2}) - hj\bigr) = 0.
\end{equation}
First set \(\ell_{1} = \ell_{2} = \ell_{0}(h)\) as in
\eqref{eq:N3-symmetric-root}. The eigenvalues of the Jacobian
of the two scale equations in the directions \((1, 1)\) and \((1, -1)\) are
\[
 2b\ell_{0} + hj = \sqrt{h^{2}j^{2} + 4Ab}, \qquad
 2b\ell_{0} - hj = \sqrt{h^{2}j^{2} + 4Ab} - 2hj.
\]
The first eigenvalue is positive for \(h \geq 0\), but the second
vanishes at \(h = h_{1}\). To exclude the direction \((1, -1)\) and include
this endpoint, impose \(\ell_{1} = \ell_{2} = \ell\), \(\eta_{2} = -\eta_{1}\).
Then the map
\((v_{1}, v_{2})(x) \mapsto (v_{2}(-x), v_{1}(-x))\)
preserves the projection, the orthogonality conditions and the
projected equation. It preserves the energy norm and, since
\(\varpi(-y) = \varpi(y)\), the weighted norm. Uniqueness in the ball of Proposition~\ref{prop:N3-projected-solution}
then gives \(\phi_{2}(x) = \phi_{1}(-x)\). The scale mode is preserved and
the translation modes change sign, so
\[
 R_{2, 0} = R_{1, 0}, \qquad R_{2, \xi} = -R_{1, \xi}.
\]
By \eqref{eq:N3-critical-map-uniform-convergence},
\[
 t^{-1}(R_{1, 0}, R_{1, \xi}) \longrightarrow
 \bigl(b\ell^{2} + hj\ell - A, \ a_{1}(H_{1}\eta_{1} + c_{1}) + h\ell q_{1}\bigr).
\]
At the limiting zero the determinant
\((2b\ell_{0}+hj)\det(a_1H_{1})\) stays away from zero on every compact
\(I \subset[0, \infty)\), and \(\min_I\ell_{0} > 0\).
The degree argument of Theorem~\ref{thm:N3-transition} in four
dimensions gives uniformly on \(I\)
\[
 \ell = \ell_{0}(h) + o_{I}(1), \qquad
 \eta_{1} = -H_{1}^{-1}\bigl(c_{1} + h\ell_{0}(h)q_{1}/a_{1}\bigr) + o_{I}(1).
\]
At the chosen zero all eight residuals vanish by symmetry. As in
the proof of Theorem~\ref{thm:N3-transition}, \eqref{eq:N3-Gram-detailed}
and Lemma~\ref{lem:positivity-truncation} give a positive solution, with
\(\|\phi\|_{H_{0}^{1}} \leq C_{I} t^{3/2}\) by \eqref{eq:N3-correction-two-norms}
and \eqref{eq:N3-orders-ct}. The expansions for \(\rho_{i} = t\ell^{2}\) and
\(\xi_{i} = \bar\xi_{i} + t\eta_{i}\) hold also at \(h = h_{0}, h_{1}\).

For \(\ell_{1} \neq \ell_{2}\), \eqref{eq:N3-symmetric-factorization} and
\eqref{eq:N3-symmetric-algebra} give
\[
 \ell_{1} + \ell_{2} = \frac{hj}{b}, \quad
 \ell_{1}\ell_{2} = \frac{h^{2}j^{2} - Ab}{b^{2}}, \quad
 (\ell_{1} - \ell_{2})^{2} = \frac{4Ab - 3h^{2}j^{2}}{b^{2}}.
\]
The product and the squared difference are positive precisely
when \(h_{0} < h < h_{1}\), giving both orderings of \eqref{eq:N3-asymmetric-roots}.
At \(h_{0}\) one limiting scale vanishes and at \(h_{1}\) they coincide.
On \(I \Subset (h_{0}, h_{1})\),
\[
 4b^{2}\ell_+\ell_- - h^{2}j^{2} = -b^{2}(\ell_+ - \ell_-)^{2} < 0.
\]
By \eqref{eq:N3-transition-determinant} we may apply the same degree
argument in eight dimensions at \((\ell_+, \ell_-)\) with displacements
\eqref{eq:N3-transition-position-explicit}. The same Gram matrix
argument and positivity lemma yield a positive solution
\((w_{1}, w_{2})\) with \(\|\phi\|_{H_{0}^{1}} \leq C_{I} t^{3/2}\).
By symmetry of \eqref{eq:LV-original}, \((w_{2}(-x), w_{1}(-x))\) is also
a solution. Since
\((P_{\varepsilon} W_{\rho, \xi})(-x) = P_{\varepsilon} W_{\rho,-\xi}(x)\),
its scales are interchanged and its displacements are
\((-\eta_{2},-\eta_{1})\). This proves \eqref{eq:N3-asymmetric-scales}
and the corresponding center expansions.

Finally, \(b\ell_{\pm}^{2} + hj\ell_{\pm} - A = hj(\ell_{\pm} - \ell_\mp)\).
Since \(b\ell^{2} + hj\ell - A\) is increasing for \(\ell > 0\), we have
\(\ell_{-} < \ell_{0} < \ell_{+}\). On \(I\) the three reciprocals
are uniformly separated. The height estimate in the proof of
Theorem~\ref{thm:N3-transition} thus distinguishes the three
ordered pairs by \(\sqrt{t}\,\|w_{1}\|_{\infty}\).
\end{proof}

\begin{proof}[Proof of Theorem~\ref{thm:N3-strong}]
For either sign of \(s\), setting \(r = 0\) in
\eqref{eq:N3-strong-limiting-map} gives
\[
 j_{i}\widehat{\ell}_{l} = A_{i}, \qquad
 H_{i}\eta_{i} = -c_{i} - \frac{A_{i}}{a_{i}j_{i}}q_{i} = -c_{i} + \frac{\kappa_{i}}{j_{i}}q_{i}.
\]
Thus the zero is \(\widehat{p}_{0}\) in \eqref{eq:N3-strong-limit-data}.
For all \(r\),
\[
 \det D\mathcal{H}_{s, r}(\widehat{p})
 = (4b_{1}b_{2}r^{2}\widehat{\ell}_{1}\widehat{\ell}_{2} - j_{1}j_{2})
   \prod_{i = 1}^{2}\det(s a_{i}H_{i}).
\]
Choose a bounded product neighborhood
\(\mathcal{U} \Subset (0, \infty)^{2} \times \mathbb{R}^{6}\)
of this zero. By the implicit function theorem, for \(r_{0} > 0\)
small both \(C^{1}\) branches in \eqref{eq:N3-strong-limiting-branch}
lie in \(\mathcal{U}\) on \([0, r_{0}]\). Decrease \(r_{0}\) so that
\(4b_{1}b_{2}r_{0}^{2}\widehat{\ell}_{1}\widehat{\ell}_{2} \leq j_{1}j_{2}/2\)
on \(\overline{\mathcal{U}}\).
The inverse Jacobians are uniformly bounded there. By compactness
choose \(\varrho > 0\) so all closed balls of this radius about the
zeros \(\widehat{p}_{s}(r)\) lie in \(\mathcal{U}\). As in
Theorem~\ref{thm:N3-transition}, the midpoint formula gives
\[
 |\mathcal{H}_{s, r}(\widehat{p})|
 \geq c|\widehat{p} - \widehat{p}_{s}(r)|
 \quad\hbox{on }\overline{B}_{\varrho}(\widehat{p}_{s}(r)).
\]
Hence
\begin{equation}\label{eq:N3-strong-uniform-isolation}
 B_{\varrho}(\widehat{p}_{s}(r)) \Subset \mathcal{U},
 \qquad
 \inf_{\widehat{p} \in \partial B_{\varrho}(\widehat{p}_{s}(r))}
 |\mathcal{H}_{s, r}(\widehat{p})| \geq c\varrho.
\end{equation}
Each ball contains exactly one zero of \(\mathcal{H}_{s, r}\).
Fix \(Q_{0} = \max\{2, r_{0}^{-1/2}\}\), so that \(h \geq Q_{0}\)
implies \(0 < r \leq r_{0}\). This proves part \textup{(i)}.

For fixed \(B, Q > 0\), let \(t = |\sigma|\), \(s = \operatorname{sgn}\sigma\),
\(0 < |\beta| \leq B\), \(\sigma\beta < 0\), \(h = |\beta|/\sqrt{t} \geq Q\),
\(r = h^{-2}\). Denote the continuous vector of residuals divided by
\(t\) by \(\widetilde{\mathcal{H}}_{\sigma, \beta}\) in the coordinates
\[
 \rho_{i} = (t/|\beta|)^{2}\widehat{\ell}_{i}^{2} = tr\widehat{\ell}_{i}^{2}, \qquad
 \xi_{i} = \bar{\xi}_{i} + \sigma\eta_{i}.
\]
Since the centers are unchanged, the Robin expansions in the proof
of Theorem~\ref{thm:N3-transition} still apply. For each compact
\(K \Subset (0, \infty)^{2} \times \mathbb{R}^{6}\),
\[
 -\frac{\beta\sqrt{\rho_{l}}}{t} = s\widehat{\ell}_{l}, \qquad
 \frac{a_{i}\varepsilon\rho_{i}}{4t}
 = b_{i}r\widehat{\ell}_{i}^{2} + O_{K}(tQ^{-2}).
\]
Since \(\widehat{\ell}_{l}\) is bounded on \(K\), the uniform limits
\(J_{\varepsilon}(\xi_{i}, \xi_{l}) \rightarrow j_{i}\), \(\nabla_{a}J_{\varepsilon}(\xi_{i}, \xi_{l}) \rightarrow q_{i}\) and
\eqref{eq:N3-reduced-remainder-uniform} give
\begin{equation}\label{eq:N3-strong-map-expansion}
 \sup_{\substack{0 < |\beta| \leq B, \ h \geq Q\\
                  \operatorname{sgn}\sigma = -\operatorname{sgn}\beta}}
 \sup_{\widehat{p} \in K}
 \left|
 \widetilde{\mathcal{H}}_{\sigma, \beta}(\widehat{p})
 -\mathcal{H}_{s, h^{-2}}(\widehat{p})
 \right| \longrightarrow 0
 \qquad\hbox{as }|\sigma| \rightarrow 0.
\end{equation}

The comparison map retains \(r = h^{-2}\) because \(h\) can
stay fixed while \(t \to 0\). Taking \(Q = Q_{0}\) and
\(K = \overline{\mathcal{U}}\), choose \(\sigma_{B}\) as in
\eqref{eq:N3-strong-sigma-threshold} so that
\(\sup_{K}|\widetilde{\mathcal{H}}_{\sigma, \beta} - \mathcal{H}_{s, r}|
< c\varrho/2\) throughout \eqref{eq:N3-strong-sector}.
By \eqref{eq:N3-strong-uniform-isolation} the straight-line homotopy
preserves the degree on each ball. Since
\(\det D\mathcal{H}_{s, r}(\widehat{p}_{s}(r)) \neq 0\),
the degree is \(1\) or \(-1\). Choose an exact zero
\(\widehat{p}_{\sigma, \beta}\) in the ball. As before, the multipliers
vanish and Lemma~\ref{lem:positivity-truncation} gives a positive solution.
The midpoint bound, \eqref{eq:N3-correction-two-norms} and
\eqref{eq:N3-orders-strong} give
\begin{align*}
 c|\widehat{p}_{\sigma, \beta} - \widehat{p}_{s}(r)|
 &\leq \sup_{K}|\widetilde{\mathcal{H}}_{\sigma, \beta} - \mathcal{H}_{s, r}| = o_{B}(1), \\
 \|\phi\|_{H_{0}^{1}}&\leq Ct^{2}/|\beta| \leq Ct^{3/2}/Q_{0}.
\end{align*}
This proves \eqref{eq:N3-strong-uniform-selection}.
As \(h \rightarrow \infty\), \(r \rightarrow 0\) and both branches tend to
\(\widehat{p}_{0}\), giving \eqref{eq:N3-strong-scale}.
In particular, for fixed \(\beta \neq 0\) and \(\sigma\beta < 0\),
\(\rho_{i}/|\sigma|^{2} \rightarrow (A_{3 - i}/j_{3 - i})^{2}/\beta^{2}\).
\end{proof}

\begin{proof}[Proof of Corollary~\ref{cor:N3-symmetric-rectangle}]
Fix \(B > 0\) and take \(Q_{0}\) from Theorem~\ref{thm:N3-strong}.
For \(0 \leq h \leq Q_{0}\), Theorem~\ref{thm:N3-symmetric-competition}
and \(\min_{[0, Q_{0}]}\ell_{0} > 0\) give \(\rho_{i}/(t\ell_{0}(h)^{2}) = 1+o(1)\)
uniformly. As \(\ell_{0}(h) \to 0\) for \(h \to \infty\), we use
\(\widehat\ell_{i}\) for larger \(h\).

For \(h \geq Q_{0}\), set \(r = h^{-2}\). As in the proof of
Theorem~\ref{thm:N3-symmetric-competition}, uniqueness of the
projected correction gives \(\phi_{2}(x) = \phi_{1}(-x)\) when
\(\widehat\ell_{1} = \widehat\ell_{2} = \widehat\ell\) and
\(\eta_{2} = -\eta_{1}\). With \(s = 1\) the limiting equations reduce to
\[
 br\widehat{\ell}^{2} + j\widehat{\ell} = A, \qquad
 a_{1}(H_{1}\eta_{1} + c_{1}) = -\widehat{\ell} q_{1}.
\]
By \eqref{eq:N3-symmetric-root},
\[
 \widehat{\ell}_{0}(r) = \frac{2A}{j + \sqrt{j^{2} + 4Abr}},
 \qquad \widehat{\ell}_{0}(h^{-2}) = h\ell_{0}(h).
\]
Thus \(\eta_{1} = -H_{1}^{-1}(c_{1} + \widehat{\ell}_{0}(r)q_{1}/a_{1})\)
is bounded and \(\widehat{\ell}_{0}\) is bounded away from
zero on \([0, Q_{0}^{-2}]\). Since
\((j + 2br\widehat{\ell}_{0})\det(a_{1}H_{1}) \neq 0\),
\eqref{eq:N3-strong-map-expansion} and the four-dimensional degree
argument give a symmetric solution with
\(\widehat{\ell} = \widehat{\ell}_{0}(h^{-2}) + o_{B}(1)\). Hence
\[
 \frac{\rho_{i}}{t\ell_{0}(h)^{2}}
 = \left(\frac{\widehat{\ell}}{\widehat{\ell}_{0}(h^{-2})}\right)^{2}
 = 1 + o_{B}(1)
\]
uniformly for \(h \geq Q_{0}\). Taking the smaller of the two
thresholds for \(t\) proves \eqref{eq:N3-symmetric-all-ratios}
throughout \(-B \leq \beta \leq 0\). In both ranges \(\eta_{i}\) stays
bounded, so \(\xi_{i} = \bar{\xi}_{i} + O_{B}(t)\), and the corrections tend to
zero uniformly in \(H_{0}^{1}\) by \eqref{eq:N3-correction-two-norms}.
\end{proof}

\begin{proof}[Proof of Corollary~\ref{cor:N3-local-profile}]
Fix \(K \subset \mathbb{R}^{3}\) compact and choose \(R\) with
\(K \subset B_{R}(0)\). Since the centers stay away from the boundary,
\(\xi_{i} + \rho_{i}B_{2R}(0) \subset \Omega\) for small \(t\).
We evaluate both components at \(x = \xi_{i} + \rho_{i}z\).
For \(m = 1, 2\), since \(\rho_{i} \leq \delta\) and \(\varpi \leq 2\),
\eqref{eq:N3-star-norm}, \eqref{eq:N3-eta-orders} and
\eqref{eq:N3-correction-two-norms} give
\[
 \|\rho_{i}^{1/2}\phi_{m}(\xi_{i} + \rho_{i}\,\cdot)\|_{C^{1}(K)}
 \leq \delta^{1/2}\|\phi_{m}\|_{\infty} + \delta^{3/2}\|\nabla\phi_{m}\|_{\infty}
 \leq Ce_{\rm W} = o(1)
\]
uniformly in both boxes. For the projection error
\(\pi_{\rho, \xi} = P_{\varepsilon} W_{\rho, \xi} - W_{\rho, \xi}\),
\eqref{eq:N3-second-projection} and \eqref{eq:N3-pi-equation} give
\[
 \|\rho^{1/2}\pi_{\rho, \xi}\|_{\infty} \leq C\rho, \qquad
 (-\Delta_{z} - \varepsilon\rho^{2})
 [\rho^{1/2}\pi_{\rho, \xi}(\xi + \rho z)] = \varepsilon\rho^{2}U(z).
\]
The interior gradient estimate on \(B_{R}\) applied to the equation
on \(B_{2R}\) gives
\(\rho_{i}^{1/2}P_{\varepsilon} W_{\rho_{i}, \xi_{i}}(\xi_{i} + \rho_{i} z)
= U(z) + O_{C^{1}(K)}(\rho_{i})\).
The other center stays a fixed distance away, so by
\eqref{eq:N3-P-tail-detailed}
\[
 \|\rho_{i}^{1/2}P_{\varepsilon} W_{\rho_{l}, \xi_{l}}(\xi_{i} + \rho_{i}\,\cdot)\|_{C^{1}(K)}
 \leq C_{K}(\rho_{i}\rho_{l})^{1/2}.
\]
Substituting in \(w_{m} = \mu_{m}^{-1/4}P_{\varepsilon} W_{\rho_{m}, \xi_{m}}
+\phi_{m}\) proves \eqref{eq:N3-local-profile}.
\end{proof}

\appendix

\section{A concrete admissible domain and the first-eigenvalue pole}
\label{app:N3-first-eigenvalue}

\subsection{A symmetric dumbbell domain}

The condition in Proposition~\ref{prop:N3-dumbbell-example} is
\((g_{\varepsilon}, \nabla g_{\varepsilon}) = 0\). To continue a
zero from a ball to a domain with a thin tube, we need
\(C^{1}\) convergence of this pair in \((\varepsilon,x)\).
For spectral
convergence under thin-handle attachment see
\cite{AbatangeloFelliTerracini14}, and for local and global uniform
convergence on varying domains see \cite{BiegertDaners06}.

\begin{Lem}\label{lem:N3-dumbbell-regular-part}
Let \(L > R > 0\) and \(D = B_{R}(Le_{1}) \cup B_{R}(-Le_{1})\).
Let \(\Omega_{\tau}\) be smooth
domains obtained by joining the two balls by a tube whose radius tends to
zero.  Assume that \(D \subset \Omega_{\tau}\), that the domains lie in one
fixed bounded domain, and that they converge in the Mosco sense to \(D\).  Let
\[
 I \Subset (0, \lambda_{1}(B_{R})),
 \qquad K_{\pm} \Subset B_{R}( \pm Le_{1}).
\]
For \(\varepsilon \in I\), set
\[
 S_{\varepsilon, \tau}(x, y)
 = \frac{\cos(\sqrt\varepsilon|x - y|)}{4\pi|x - y|}
  -G_{\varepsilon}^{\Omega_{\tau}}(x, y).
\]
We identify each ball with \(B_{R}(0)\) by translation. In the first
two estimates \(S_{\varepsilon}^{B_{R}}\) is evaluated at the translated pair
\((x\mp Le_{1}, y\mp Le_{1})\). Then
\begin{align}
 \sup_{\varepsilon \in I}
 \|S_{\varepsilon, \tau} - S_{\varepsilon}^{B_{R}}\|_{C^{2}(K_{\pm} \times K_{\pm})}
 &\longrightarrow 0,
 \label{eq:N3-dumbbell-regular-part-C2}\\
 \sup_{\varepsilon \in I}
 \|\partial_{\varepsilon} S_{\varepsilon, \tau}
       -\partial_{\varepsilon} S_{\varepsilon}^{B_{R}}\|_{C^{1}(K_{\pm} \times K_{\pm})}
 &\longrightarrow 0.
 \label{eq:N3-dumbbell-regular-part-eps}
\end{align}
Consequently,
\begin{align}
 \sup_{\varepsilon \in I}
 \|g_{\varepsilon}^{\Omega_{\tau}}
       -g_{\varepsilon}^{B_{R}}(\,\cdot\mp Le_{1})\|_{C^{2}(K_{\pm})}
 &\longrightarrow 0,
 \label{eq:N3-dumbbell-robin-C2}\\
 \sup_{\varepsilon \in I}
 \|\partial_{\varepsilon} g_{\varepsilon}^{\Omega_{\tau}}
       -\partial_{\varepsilon} g_{\varepsilon}^{B_{R}}(\,\cdot\mp Le_{1})\|_{C^{1}(K_{\pm})}
 &\longrightarrow 0.
 \label{eq:N3-dumbbell-robin-eps-C1}
\end{align}
\end{Lem}

\begin{proof}
We give the proof on \(K_+\). Extend each Dirichlet solution by zero
to a fixed bounded ambient domain. In this space write
\[
 R_{\varepsilon, \tau} = (-\Delta_{\Omega_{\tau}} - \varepsilon)^{-1},
 \qquad R_{\varepsilon, 0} = (-\Delta_{D} - \varepsilon)^{-1},
\]
where the second inverse is the direct sum of the two ball inverses
and each source is restricted to the corresponding domain.
Mosco convergence and the compact Sobolev embedding on the ambient
domain give \(\lambda_{1}(\Omega_{\tau}) \rightarrow \lambda_{1}(B_{R})\).
Thus the distance from \(I\) to both spectra is bounded below
independently of small \(\tau\). By
\cite[Corollary~4.7, p.~602]{Daners03} we have norm convergence of
the resolvents on \(L^{2}\) at each \(\varepsilon \in I\). Since
\[
 \|R_{\varepsilon, \tau} - R_{\varepsilon', \tau}\|_{L^{2} \rightarrow L^{2}}
 \leq |\varepsilon - \varepsilon'|\,
 \|R_{\varepsilon, \tau}\|_{L^{2} \rightarrow L^{2}}\,
 \|R_{\varepsilon', \tau}\|_{L^{2} \rightarrow L^{2}}
 \leq C|\varepsilon - \varepsilon'|,
\]
a finite covering of \(I\) gives uniform convergence.

Since \(\delta_{y} \notin L^{2}\), we subtract the same singular
function in both domains. Choose \(a > 0\) such that \(B_{2a}(y)\) lies in the
ball \(B_{R}(Le_{1})\) for every \(y\) in a fixed neighborhood of \(K_+\).
Let \(\chi \in C_{c}^{\infty}(B_{2a}(0))\) equal one on \(B_{a}(0)\), and set
\[
 \Phi_{\varepsilon}(z) = \frac{\cos(\sqrt\varepsilon|z|)}{4\pi|z|}, \qquad
 f_{\varepsilon, y}(x) = -(\Delta\chi)(x - y)\Phi_{\varepsilon}(x - y)
       -2\nabla\chi(x - y)\cdot\nabla\Phi_{\varepsilon}(x - y).
\]
The function \(f_{\varepsilon, y}\) is supported in the fixed-width annulus
\(a \leq |x - y| \leq 2a\).  It and all of its required parameter derivatives
form compact families of smooth \(L^{2}\)-sources.  Since
\[
 (-\Delta_{x} - \varepsilon)\bigl[\chi(x - y)\Phi_{\varepsilon}(x - y)\bigr]
       = \delta_{y} + f_{\varepsilon, y},
\]
uniqueness of the Dirichlet inverse gives the exact formula
\begin{equation}\label{eq:N3-dumbbell-cutoff-Green}
 G_{\varepsilon}^{\Omega_{\tau}}(x, y)
 = \chi(x - y)\Phi_{\varepsilon}(x - y)
       -(R_{\varepsilon, \tau}f_{\varepsilon, y})(x).
\end{equation}
It follows that
\[
 S_{\varepsilon, \tau}(x, y)
 = (1 - \chi(x - y))\Phi_{\varepsilon}(x - y)
       +(R_{\varepsilon, \tau}f_{\varepsilon, y})(x).
\]
Only the last term depends on \(\tau\). For \(|\alpha| \leq 2\), put
\[
 v_{\alpha} =
 (R_{\varepsilon, \tau} - R_{\varepsilon, 0})\partial_{y}^{\alpha} f_{\varepsilon, y}.
\]
The \(L^{2}\) norm of \(v_{\alpha}\) tends to zero uniformly in \(y\)
and \(\varepsilon\), since the differentiated sources are bounded in
\(L^{2}\). Both resolvents have the same source in \(B_{R}(Le_{1})\),
so \((-\Delta - \varepsilon)v_{\alpha} = 0\) there. For
\(K_+ \Subset O \Subset B_{R}(Le_{1})\), interior estimates give
\[
 \sup_{x \in K_+} |\partial_{x}^{\mu} v_{\alpha}(x)|
 \leq C\|v_{\alpha}\|_{L^{2}(O)}, \qquad |\mu| + |\alpha| \leq 2.
\]
This proves \eqref{eq:N3-dumbbell-regular-part-C2}, including at \(x = y\).

For the parameter derivative use
\[
 \partial_{\varepsilon}(R_{\varepsilon, \tau}f_{\varepsilon, y})
 = R_{\varepsilon, \tau}^{\,2}f_{\varepsilon, y}
       +R_{\varepsilon, \tau}\partial_{\varepsilon} f_{\varepsilon, y}.
\]
Since
\(R_{\varepsilon, \tau}^{2} - R_{\varepsilon, 0}^{2}
= R_{\varepsilon, \tau}(R_{\varepsilon, \tau} - R_{\varepsilon, 0})
 +(R_{\varepsilon, \tau} - R_{\varepsilon, 0})R_{\varepsilon, 0}\),
the squares converge uniformly in operator norm. Hence
\(\|\partial_{\varepsilon}v_{\alpha}\|_{2} = o(1)\) for \(|\alpha| \leq 1\).
Differentiating the homogeneous equation, we find
\[
 (-\Delta - \varepsilon)\partial_{\varepsilon}v_{\alpha}
 = v_{\alpha} \quad\hbox{in } B_{R}(Le_{1}).
\]
The preceding interior estimates also hold on any fixed compact
neighborhood of \(K_+\) in the ball. Applying them there to the
right-hand side and then to \(\partial_{\varepsilon}v_{\alpha}\)
gives \eqref{eq:N3-dumbbell-regular-part-eps}.
Since \((1 - \cos(\sqrt\varepsilon\,r))/r \rightarrow 0\) as \(r \rightarrow 0\), we have
\(g_{\varepsilon}(x) = S_{\varepsilon}(x, x)\) in each domain. Restricting the two joint
estimates to the diagonal proves the assertions for \(g_{\varepsilon}\).
\end{proof}

\begin{proof}[Proof of Proposition~\ref{prop:N3-dumbbell-example}]
First compute the relevant scalar data in the ball \(B_{R} = B_{R}(0)\).  Put
\(k = \sqrt\varepsilon\).  The radial Green function with pole at the origin is
\[
 G_{\varepsilon}^{B_{R}}(0, x)
 = \frac{\cos(k|x|) - \cot(kR)\sin(k|x|)}{4\pi|x|}.
\]
Consequently,
\begin{equation}\label{eq:N3-ball-robin-center}
 g_{\varepsilon}^{B_{R}}(0) = \frac{k\cot(kR)}{4\pi}.
\end{equation}
It follows that
\[
 \varepsilon_{B} := \frac{\pi^{2}}{4R^{2}}
 \quad\text{satisfies}\quad
 g_{\varepsilon_{B}}^{B_{R}}(0) = 0,
 \qquad
 0 < \varepsilon_{B} < \lambda_{1}(B_{R}) = \frac{\pi^{2}}{R^{2}}.
\]

By radial symmetry the gradient of the Robin function vanishes
at the origin. To compute its Hessian, put
\[
 k_{B} = \frac{\pi}{2R}, \qquad
 \Phi_{\varepsilon_{B}}(x - y) = \frac{\cos(k_{B}|x - y|)}{4\pi|x - y|}, \qquad
 S(x, y) = \Phi_{\varepsilon_{B}}(x - y) - G_{\varepsilon_{B}}^{B_{R}}(x, y).
\]
The function \(S\) is smooth across the diagonal, symmetric in its
variables, and solves \(( -\Delta_{x} - k_{B}^{2})S = 0\) in the ball with
boundary value \(\Phi_{\varepsilon_{B}}(x - y)\).  Since \(k_{B}R = \pi/2\), uniqueness
gives \(S(x, 0) = 0\).  For \(a = 1, 2, 3\), the function
\(v_{a}(x) = \partial_{y_{a}}S(x, 0)\) therefore solves
\[
 (-\Delta - k_{B}^{2})v_{a} = 0\quad\hbox{in }B_{R},
 \qquad
 v_{a}(x) = \frac{k_{B}}{4\pi R^{2}}x_{a}\quad\hbox{on }\partial B_{R}.
\]
An explicit solution is
\[
 v_{a}(x) = \frac{k_{B}}{4\pi R}
       \frac{f(k_{B}|x|)}{f(k_{B}R)}\frac{x_{a}}{|x|},
 \qquad
 f(t) = \frac{\sin t - t\cos t}{t^{2}},
\]
with its smooth extension at zero.  Using
\(f(t) = t/3 + O(t^{3})\) and \(f(k_{B}R) = (k_{B}R)^{-2}\), we obtain
\[
 \partial_{x_{b}}\partial_{y_{a}}S(0, 0)
 = \frac{k_{B}^{4}R}{12\pi}\delta_{ab}
 = \frac{k_{B}^{3}}{24}\delta_{ab}.
\]
The pure second derivatives of \(S\) at \((0, 0)\) vanish because
\(S(x, 0) = S(0, y) = 0\).  Since \(g_{\varepsilon_{B}}^{B_{R}}(x) = S(x, x)\),
and the Robin function is smooth and radial, it follows that
\begin{equation}\label{eq:N3-ball-robin-hessian-expansion}
 g_{\varepsilon_{B}}^{B_{R}}(x) = \frac{k_{B}^{3}}{24}|x|^{2} + O(|x|^{4}),
 \qquad D^{2}g_{\varepsilon_{B}}^{B_{R}}(0) = \frac{k_{B}^{3}}{12}I_{3}.
\end{equation}
Differentiating \eqref{eq:N3-ball-robin-center} yields
\begin{equation}\label{eq:N3-ball-robin-epsilon-derivative}
 \left.\partial_{\varepsilon} g_{\varepsilon}^{B_{R}}(0)\right|_{\varepsilon = \varepsilon_{B}}
 = -\frac{R}{8\pi} < 0.
\end{equation}
For the function \(\varepsilon_*^{B_{R}}\) in
Remark~\ref{rem:N3-configuration-scope}, differentiate
\(g_{\varepsilon_*^{B_{R}}(x)}^{B_{R}}(x) = 0\) twice at zero.
The first derivative of \(\varepsilon_*^{B_{R}}\) vanishes there.
Dividing the negative of the spatial Hessian in
\eqref{eq:N3-ball-robin-hessian-expansion} by the derivative in
\eqref{eq:N3-ball-robin-epsilon-derivative} gives
\begin{equation}\label{eq:N3-ball-epsilon-star-hessian}
 D^{2}\varepsilon_*^{B_{R}}(0) = \frac{4}{3} k_{B}^{4} I_{3}.
\end{equation}

Let \(D = B_{R}(Le_{1}) \cup B_{R}(-Le_{1})\), and let \(\Gamma\) be the
closed line segment joining the two balls.  Choose the smooth symmetric
domains so that
\[
 D \subset \Omega_{\tau} \subset
 \{x:\dist(x, \overline{D} \cup \Gamma) < C\tau\}.
\]
Such domains are obtained by smoothing the two junctions of a tube of
radius \(\tau\), preserving the inclusion of the balls and central
symmetry.

To apply Lemma~\ref{lem:N3-dumbbell-regular-part} we verify Mosco
convergence to \(D\). Extend all functions by zero to a fixed
smooth ambient domain.
For \(u \in H^{1}_{0}(D)\), we may take \(u_{\tau} = u\) since
\(D \subset \Omega_{\tau}\). Conversely, suppose that
\(u_{\tau} \in H^{1}_{0}(\Omega_{\tau})\) and
\(u_{\tau} \rightharpoonup u\) in \(H^{1}\). For each compact
\(K \subset \mathbb{R}^{3} \setminus (\overline{D} \cup \Gamma)\)
we have
\[
 K \cap \Omega_{\tau} = \varnothing
 \quad\hbox{for }C\tau < \dist(K, \overline{D} \cup \Gamma).
\]
Hence \(u = 0\) almost everywhere on \(K\). Since
\(|\partial D \cup \Gamma| = 0\), it follows by exhaustion that
\(u = 0\) almost everywhere outside \(D\). By the zero extension
characterization for Lipschitz domains, \(u|_{D} \in H^{1}_{0}(D)\).

Fix a compact interval
\(I \Subset (0, \lambda_{1}(B_{R}))\) with \(\varepsilon_{B}\) in its interior, and small compact
neighborhoods \(K_{\pm} \Subset B_{R}( \pm Le_{1})\) of the centers.
Lemma~\ref{lem:N3-dumbbell-regular-part} applies.

Consider the four-dimensional map
\[
 F_{\tau}(\varepsilon, x) =
 \bigl(g_{\varepsilon}^{\Omega_{\tau}}(x), \nabla g_{\varepsilon}^{\Omega_{\tau}}(x)\bigr).
\]
Let \(F_{0}\) denote the corresponding map for the ball centered
at \(Le_{1}\). By \eqref{eq:N3-dumbbell-robin-C2} and
\eqref{eq:N3-dumbbell-robin-eps-C1},
\[
 \|F_{\tau} - F_{0}\|_{C^{1}(I \times K_+)} \rightarrow 0.
\]
By radial symmetry, \(\nabla g_{\varepsilon}^{B_{R}}(0) = 0\) for
every \(\varepsilon \in I\). Thus \(F_{0}(\varepsilon_{B}, Le_{1}) = 0\)
and
\[
 DF_{0}(\varepsilon_{B}, Le_{1}) =
 \begin{pmatrix}
 -R/(8\pi)&0\\
 0&(k_{B}^{3}/12)I_{3}
 \end{pmatrix}.
\]
Write \(M = DF_{0}(\varepsilon_{B},Le_{1})\).
By \(C^{1}\) convergence, \(z \mapsto z - M^{-1}F_{\tau}(z)\)
has Lipschitz constant at most \(1/2\) on a sufficiently small
fixed closed ball centered at \((\varepsilon_{B},Le_{1})\).
The image of the center tends to the center, so for small \(\tau\)
this map takes the ball into itself. Thus \(F_{\tau}\) has a unique zero
\((\varepsilon_{0, \tau}, \xi_{\tau,+})\) in that ball. The zero tends
to \((\varepsilon_{B}, Le_{1})\), and the spatial Hessian there tends
to \((k_{B}^{3}/12)I_{3}\).
Since \(\Omega_{\tau} = -\Omega_{\tau}\), the Robin function is even.
This gives a second zero at the same parameter,
\[
 \xi_{\tau,-} = -\xi_{\tau,+}, \qquad
 g_{\varepsilon_{0, \tau}}^{\Omega_{\tau}}(\xi_{\tau, \pm}) = 0,
 \qquad \nabla g_{\varepsilon_{0, \tau}}^{\Omega_{\tau}}(\xi_{\tau, \pm}) = 0.
\]
Since \(\lambda_{1}(\Omega_{\tau}) \rightarrow \lambda_{1}(B_{R}) > \varepsilon_{B}\), we have
\(0 < \varepsilon_{0, \tau} < \lambda_{1}(\Omega_{\tau})\) for small \(\tau\).
\end{proof}

\subsection{The first-eigenvalue pole}

We determine the coefficient of the pole underlying the pointwise limit
\(g_{\varepsilon}(x) \rightarrow -\infty\) in Remark~\ref{rem:N3-configuration-scope}.

\begin{Prop}
\label{prop:N3-robin-first-pole}
Let
\[
 A = -\Delta, \qquad D(A) = H^{2}(\Omega) \cap H^{1}_{0}(\Omega),
\]
and let \(\{(\lambda_{k}, \varphi_{k})\}_{k \geq 1}\) be a real
\(L^{2}(\Omega)\)-orthonormal basis of Dirichlet eigenfunctions, with
\(\varphi_{1} > 0\) and \(\|\varphi_{1}\|_{L^{2}(\Omega)} = 1\).  For every
\(0 < \varepsilon < \lambda_{1}\) and fixed \(x \in \Omega\),
\begin{equation}\label{eq:app-Green-L2-series}
 G_{\varepsilon}(x, \cdot)
 = \sum_{k = 1}^{\infty}
 \frac{\varphi_{k}(x)}{\lambda_{k} - \varepsilon}\,\varphi_{k}
 \quad\text{in }L^{2}(\Omega).
\end{equation}
Equivalently, the series
\begin{equation}\label{eq:app-Green-two-variable-series}
 \sum_{k = 1}^{\infty}
 \frac{\varphi_{k}(x)\varphi_{k}(y)}{\lambda_{k} - \varepsilon}
\end{equation}
represents the Schwartz kernel of \((A - \varepsilon I)^{-1}\) in the
\(L^{2}\)-sense in the second variable for each fixed \(x\).  The kernel
identity also holds in the distributional sense.  Its kernel representative is the classical Green function,
which is smooth away from the diagonal.  Moreover, for every compact set
\(K \Subset \Omega\), there are
\(\delta > 0\) and \(C_{K} > 0\) such that
\begin{equation}\label{eq:app-robin-first-pole}
 \left|
 g_{\varepsilon}(x) + \frac{\varphi_{1}(x)^{2}}{\lambda_{1} - \varepsilon}
 \right| \leq C_{K}
 \qquad
 \text{for }x \in K,
 \quad \lambda_{1} - \delta < \varepsilon < \lambda_{1}.
\end{equation}
\end{Prop}

\begin{proof}
For \(f \in L^{2}(\Omega)\), the spectral theorem gives
\begin{equation}\label{eq:app-resolvent-spectral-theorem}
 (A - \varepsilon I)^{-1}f
 = \sum_{k = 1}^{\infty}
 \frac{\langle f, \varphi_{k}\rangle_{L^{2}(\Omega)}}
 {\lambda_{k} - \varepsilon}\,\varphi_{k}
 \quad\text{in }L^{2}(\Omega).
\end{equation}
On the other hand, the Green representation formula is
\begin{equation}\label{eq:app-resolvent-Green-representation}
 \bigl((A - \varepsilon I)^{-1}f\bigr)(x)
 = \int_{\Omega} G_{\varepsilon}(x, y)f(y)\,\dd y.
\end{equation}
For fixed \(x \in \Omega\), the singularity at \(x\) is square
integrable, since \(\int_{B(x, r)}|x - y|^{-2}\,\dd y = 4\pi r\).
To find the Fourier coefficients of \(G_{\varepsilon}(x, \cdot)\),
take \(f = \varphi_{k}\) in \eqref{eq:app-resolvent-Green-representation}.
As \((A - \varepsilon I)^{-1}\varphi_{k} = (\lambda_{k} - \varepsilon)^{-1}\varphi_{k}\),
we obtain
\begin{equation}\label{eq:app-Green-Fourier-coefficient}
 \int_{\Omega} G_{\varepsilon}(x, y)\varphi_{k}(y)\,\dd y
 = \frac{\varphi_{k}(x)}{\lambda_{k} - \varepsilon}.
\end{equation}
This proves \eqref{eq:app-Green-L2-series} by completeness. To pass to
\eqref{eq:app-Green-two-variable-series}, take
\(\zeta \in C_{c}^{\infty}(\Omega \times \Omega)\) and let \(K\) be the
projection of its support onto the first factor. By Parseval, the
pairing of each partial sum in \(y\) with \(\zeta(x, \cdot)\) is bounded by
\[
 \|G_{\varepsilon}(x, \cdot)\|_{2}\,\|\zeta(x, \cdot)\|_{2}
 \leq C_{\varepsilon, K}\|\zeta(x, \cdot)\|_{2}, \qquad x \in K.
\]
Here we used the local Green estimate at fixed \(\varepsilon\).
Dominated convergence in \(x\) gives the distributional expansion.

The \(L^{2}\) expansion in \(y\) does not permit substitution of \(y=x\).
To recover the Robin function we first isolate the term with
\(k = 1\), then use the identity for the difference of two Robin
functions. Set
\begin{equation}\label{eq:app-reduced-Green-definition}
 \widetilde{G}_{\varepsilon}(x, y)
 = G_{\varepsilon}(x, y)
  -\frac{\varphi_{1}(x)\varphi_{1}(y)}{\lambda_{1} - \varepsilon}.
\end{equation}
Fix \(\varepsilon_{b} \in (0, \lambda_{1})\).  For
\(\varepsilon_{b} \leq \varepsilon < \lambda_{1}\) and \(k \geq 2\),
\[
 \frac{1}{\lambda_{k} - \varepsilon}
 \leq
 \frac{\lambda_{2} - \varepsilon_{b}}{\lambda_{2} - \lambda_{1}}
 \frac{1}{\lambda_{k} - \varepsilon_{b}}.
\]
Consequently, Parseval's identity and
\eqref{eq:app-Green-L2-series} give
\begin{equation}\label{eq:app-reduced-Green-L2-bound}
 \|\widetilde{G}_{\varepsilon}(x, \cdot)\|_{L^{2}(\Omega)}
 \leq C
 \|\widetilde{G}_{\varepsilon_{b}}(x, \cdot)\|_{L^{2}(\Omega)}.
\end{equation}
The standard local Green estimate
\[
 |G_{\varepsilon_{b}}(x, y)| \leq C_{K}\bigl(|x - y|^{-1} + 1\bigr),
 \qquad x \in K,
\]
shows that the right-hand side of
\eqref{eq:app-reduced-Green-L2-bound} is uniformly bounded for
\(x \in K\).  The same estimate gives
\begin{equation}\label{eq:app-fixed-Green-L2-bound}
 \sup_{x \in K}\|G_{\varepsilon_{b}}(x, \cdot)\|_{L^{2}(\Omega)} < \infty.
\end{equation}

The two \(L^{2}\) estimates control the integral in the following
calculation. The diagonal finite-difference identity \eqref{eq:N3-robin-finite-difference} with \(\varepsilon_{1} = \varepsilon\) and \(\varepsilon_{2} = \varepsilon_{b}\) gives
\begin{equation}\label{eq:app-robin-finite-difference-used}
 g_{\varepsilon}(x) - g_{\varepsilon_{b}}(x)
 = -(\varepsilon - \varepsilon_{b})
 \int_{\Omega} G_{\varepsilon}(x, z)G_{\varepsilon_{b}}(x, z)\,\dd z.
\end{equation}
By the Green representation of the first eigenfunction,
\begin{equation}\label{eq:app-first-mode-Green-action}
 \int_{\Omega} G_{\varepsilon_{b}}(x, z)\varphi_{1}(z)\,\dd z
 = \bigl((A - \varepsilon_{b} I)^{-1}\varphi_{1}\bigr)(x)
 = \frac{\varphi_{1}(x)}{\lambda_{1} - \varepsilon_{b}}.
\end{equation}
Substituting \eqref{eq:app-reduced-Green-definition} and
\eqref{eq:app-first-mode-Green-action} into
\eqref{eq:app-robin-finite-difference-used}, and using
\[
 \frac{\varepsilon - \varepsilon_{b}}
 {(\lambda_{1} - \varepsilon)(\lambda_{1} - \varepsilon_{b})}
 = \frac{1}{\lambda_{1} - \varepsilon} - \frac{1}{\lambda_{1} - \varepsilon_{b}},
\]
we obtain the exact decomposition
\begin{equation}\label{eq:app-robin-pole-exact-decomposition}
\begin{aligned}
 g_{\varepsilon}(x)
 = {}&-\frac{\varphi_{1}(x)^{2}}{\lambda_{1} - \varepsilon}
 +g_{\varepsilon_{b}}(x)
 +\frac{\varphi_{1}(x)^{2}}{\lambda_{1} - \varepsilon_{b}}\\
 &-(\varepsilon - \varepsilon_{b})
 \int_{\Omega}
 \widetilde{G}_{\varepsilon}(x, z)G_{\varepsilon_{b}}(x, z)\,\dd z.
\end{aligned}
\end{equation}
The last integral is uniformly bounded for \(x \in K\) and
\(\varepsilon_{b} \leq \varepsilon < \lambda_{1}\), by
\eqref{eq:app-reduced-Green-L2-bound}--
\eqref{eq:app-fixed-Green-L2-bound} and the Cauchy--Schwarz inequality.
The other two remainder terms in
\eqref{eq:app-robin-pole-exact-decomposition} are bounded on \(K\).
This proves \eqref{eq:app-robin-first-pole}.
\end{proof}

\section{Radial integrals and estimates for differentiated scalar remainders}
\label{app:N3-scalar-remainders}

The constants in the width and center equations come from the
radial integrals in \eqref{eq:N3-Gram-explicit} and
\eqref{eq:N3-A0}--\eqref{eq:N3-A3}. We also verify the error bounds
in Proposition~\ref{prop:N3-scalar-energy} after differentiating
the energy. In particular, a center derivative at fixed \(x\) differs
from one at fixed \(z = (x - \xi)/\rho\) by a spatial derivative.

\subsection{The radial corrector}

In \eqref{eq:N3-D-explicit} write \(D(r) = D_{\varepsilon}(z)\) for \(r = |z| > 0\). By \eqref{eq:N3-D-decay},
\begin{equation}\label{eq:app-D-sharp-bounds}
 |D'(r)| \leq C\frac{1 + \log(2 + r)}{(1 + r)^{2}},
 \qquad
 |D(r)| \leq C\frac{1 + \log(2 + r)}{1 + r}.
\end{equation}
Applying \(\rho\partial_{\rho}\) to \(\rho D(|x - \xi|/\rho)\) at fixed \(x\)
replaces \(D\) by \(D - rD'\). Differentiating
\eqref{eq:N3-D-radial-representation} gives
\[
 (D - rD')' = -rD''
 = 2D' - \varepsilon\alpha_{3}\left(1 - \frac{r}{\sqrt{1 + r^{2}}}\right).
\]
The right-hand side is \(O(r)\) at zero since \(D' = \varepsilon\alpha_{3}/2 + O(r)\).
For \(r \geq 1\) the parentheses are \(O(r^{-2})\).
Hence \eqref{eq:app-D-sharp-bounds} yields
\begin{equation}\label{eq:app-D-logscale-bounds}
 |D(r) - rD'(r)| \leq C\frac{1 + \log(2 + r)}{1 + r},
 \qquad
 |(D - rD')'(r)| \leq C\frac{1 + \log(2 + r)}{(1 + r)^{2}}.
\end{equation}

\subsection{Radial integral identities}

For \(q > 0\) and \(m > -3\) let
\[
 M_{q, m}(R) = \int_{|z| \leq R}|z|^{m}U(z)^{q}\,dz,
 \qquad U(z) = \alpha_{3}(1 + |z|^{2})^{-1/2}.
\]
Since \(m > -3\), the integral over the unit ball is finite.
For \(R \geq 2\), polar coordinates give
\[
 M_{q, m}(R) - M_{q, m}(1)
 = 4\pi\alpha_{3}^{q}\int_{1}^{R}\frac{r^{m + 2}}{(1 + r^{2})^{q/2}}\,dr
 \leq C\int_{1}^{R} r^{m + 2 - q}\,dr.
\]
Integrating, we find
\begin{equation}\label{eq:app-moment-dictionary}
 M_{q, m}(R) \leq C
 \begin{cases}
  1,&q > m + 3, \\
  1 + \log R,&q = m + 3, \\
  R^{m + 3 - q},&q < m + 3.
 \end{cases}
\end{equation}
Integrating the same bound from \(R\) to infinity for \(q > m + 3\) gives
\begin{equation}\label{eq:app-tail-dictionary}
 \int_{|z| > R}|z|^{m}U(z)^{q}\,dz
 \leq CR^{m + 3 - q}.
\end{equation}
In particular,
\begin{align}
 &\int_{\mathbb{R}^{3}}
 \bigl(U^{6} + U^{5} + |z|U^{5} + U^{4}\bigr)\,dz < \infty,
 \label{eq:app-basic-finite-moments}\\
 &\int_{|z| \leq R}|z|^{2}U^{5}\,dz
 +\int_{|z| \leq R}|z|U^{4}\,dz
 \leq C(1 + \log R),
 \label{eq:app-log-moments}\\
 &\int_{|z| > R}U^{6}\,dz \leq CR^{-3},
 \quad
 \int_{|z| > R}U^{5}\,dz \leq CR^{-2},
 \quad
 \int_{|z| > R}U^{4}\,dz \leq CR^{-1}.
 \label{eq:app-specific-tails}
\end{align}
For the exact constants, the substitution \(r = \tan\theta\) gives
\[
 \int_{0}^{\infty}\frac{r^{a}}{(1 + r^{2})^{b}}\,dr
 = \int_{0}^{\pi/2}\sin^{a}\theta\cos^{2b - 2 - a}\theta\,d\theta
 \quad(-1 < a < 2b - 1).
\]
For \(a = 2\) and \(b = 2, 5/2, 3\), the three radial integrals
equal \(\pi/4, 1/3, \pi/16\), respectively. Thus
\begin{equation}\label{eq:app-exact-U-integrals}
 \int_{\mathbb{R}^{3}}U^{4}\,dz = 3\pi^{2}, \qquad
 \int_{\mathbb{R}^{3}}U^{5}\,dz = 4\pi\alpha_{3}, \qquad
 \int_{\mathbb{R}^{3}}U^{6}\,dz = \frac{3\sqrt3\,\pi^{2}}{4}.
\end{equation}
In \eqref{eq:N3-A2} each of the two radial integrands in the
following difference tends to one. We subtract before passing
to infinity,
\[
 \int_{0}^{R}\left(\frac{r}{\sqrt{1 + r^{2}}}
                   -\frac{r^{2}}{1 + r^{2}}\right)\,dr
 = \sqrt{1 + R^{2}} - 1 - R + \arctan R
 \longrightarrow \frac{\pi}{2} - 1.
\]
Using also \(\int_{0}^{\infty} r^{3}(1 + r^{2})^{-5/2}\,dr = 2/3\)
and \(\alpha_{3}^{4} = 3\), we get
\begin{equation}\label{eq:app-exact-A2-integrals}
\begin{aligned}
 \int_{\mathbb{R}^{3}}U(z)
 \left(\frac{1}{|z|} - \frac{1}{\sqrt{1 + |z|^{2}}}\right)\,dz
 &= 2\pi\alpha_{3}(\pi - 2), \\
 \int_{\mathbb{R}^{3}}|z|U(z)^{5}\,dz&= 8\pi\alpha_{3}.
\end{aligned}
\end{equation}
For \(j = 1, 2, 3\), the spherical average of \(z_{j}^{2}\)
at radius \(r\) is \(r^{2}/3\). Using the formulas for \(\Psi^{k}\)
and again substituting \(r = \tan\theta\), we obtain
\[
 \begin{aligned}
 5\int_{\mathbb{R}^{3}}U^{4}(\Psi^{0})^{2}
 &= 5\pi\alpha_{3}^{6}\int_{0}^{\infty}\frac{r^{2}(r^{2} - 1)^{2}}{(1 + r^{2})^{5}}\,dr
 = \frac{15\sqrt3\,\pi^{2}}{64}, \\
 5\int_{\mathbb{R}^{3}}U^{4}(\Psi^{j})^{2}
 &= \frac{20\pi\alpha_{3}^{6}}{3}\int_{0}^{\infty}\frac{r^{4}}{(1 + r^{2})^{5}}\,dr
 = \frac{15\sqrt3\,\pi^{2}}{64}.
 \end{aligned}
\]
Substituting in \eqref{eq:N3-A0}--\eqref{eq:N3-A3} gives in particular
\(\mathcal{A}_{2} = \sqrt{3}\,\pi^{2}\).
Since \(\mathcal{A}_{1} = 8\mathcal{A}_{2}\) and \(m_{0} = m_{j}\)
by \eqref{eq:N3-Gram-explicit}, we get
\(2\mathcal{A}_{2}/m_{0} = \mathcal{A}_{1}/(4m_{j})\).
This gives the factor \(1/4\) in \eqref{eq:N3-scalar-constants-explicit}. The same profiles satisfy
\begin{equation}\label{eq:app-Psi-bounds}
 |\Psi^{0}(z)| \leq C(1 + |z|)^{-1},
 \qquad
 |\Psi^{j}(z)| \leq C(1 + |z|)^{-2}, \quad j = 1, 2, 3.
\end{equation}
Thus \(|\rho\partial_{\rho}W_{\rho, \xi}| \leq CW_{\rho, \xi}\).

\subsection{Parameter derivatives in the projection expansion}
\label{app:N3-projection-parameter-derivatives}

Recall
\[
 D_{1, \rho, \xi}(x) = \rho D_{\varepsilon}\left(\frac{x - \xi}{\rho}\right),
 \qquad
 S_{\rho, \xi} = \rho^{-1/2}(P_{\varepsilon} W_{\rho, \xi} - W_{\rho, \xi})
 +\gamma_{3}H_{\varepsilon}(\cdot, \xi) - D_{1, \rho, \xi}.
\]
With \(x\) and \(\xi\) fixed we have \(\rho\partial_{\rho}z = -z\).
Thus each application of \(\mathcal{L}_{\rho} = \rho\partial_{\rho}\)
to \(\rho D_{\varepsilon}(z)\) differentiates both factors. Put
\[
 D_{\varepsilon, 0}(z) = D_{\varepsilon}(z),
 \qquad
 D_{\varepsilon, m + 1}(z) = D_{\varepsilon, m}(z) - z\cdot\nabla D_{\varepsilon, m}(z),
 \quad m = 0, 1.
\]
At the origin we set \(D_{\varepsilon, m}(0) = D_{\varepsilon}(0)\)
by continuity, since \(rD_{\varepsilon}'(r)\) and
\(r(D_{\varepsilon} - rD_{\varepsilon}')'(r)\) both tend to zero.
Then
\[
 \mathcal{L}_{\rho}^{m}D_{1, \rho, \xi}(x) = \rho D_{\varepsilon, m}(z),
 \qquad m = 0, 1, 2,
 \qquad z = \frac{x - \xi}{\rho},
\]
and, for \(m = 0, 1\),
\[
 \partial_{\xi_{k}}\mathcal{L}_{\rho}^{m}D_{1, \rho, \xi}(x)
 = -\partial_{k}D_{\varepsilon, m}(z)
 \quad\hbox{for a.e. }x \in \Omega.
\]
By \eqref{eq:app-D-sharp-bounds}--\eqref{eq:app-D-logscale-bounds},
\(D_{\varepsilon, 1} = D - rD'\) and \(D_{\varepsilon, 2} = D - rD' - r(D - rD')'\)
satisfy
\[
 |D_{\varepsilon, m}(z)| \leq C\frac{1 + \log(2 + |z|)}{1 + |z|},
 \qquad m = 0, 1, 2,
\]
and
\[
 |\nabla D_{\varepsilon, m}(z)| \leq C\frac{1 + \log(2 + |z|)}{(1 + |z|)^{2}},
 \qquad m = 0, 1,
\]
with gradients taken off the origin. For the scale derivatives,
\[
 \|\mathcal{L}_{\rho}^{m}D_{1, \rho, \xi}\|_{L^{p}(\Omega)}^{p}
 \leq C_{p}\rho^{p + 3}
 \left(1 + \int_{1}^{\operatorname{diam}(\Omega)/\rho}
             r^{2 - p}(1 + \log r)^{p}\,dr\right).
\]
At \(p = 3\) the integrand has primitive \((1 + \log r)^{4}/4\).
For center derivatives, \(\nabla D_{\varepsilon, m} \in L^{p}(\mathbb{R}^{3})\)
when \(m = 0, 1\) and \(2p > 3\).
Taking \(p\)-th roots, we find
\begin{align}
 \|\mathcal{L}_{\rho}^{m}D_{1, \rho, \xi}\|_{L^{p}(\Omega)}
 &\leq C_{p}
 \begin{cases}
  \rho^{1 + 3/p},&p > 3, \\
  \rho^{2}(1 + |\log\rho|)^{4/3},&p = 3, \\
  \rho^{2}(1 + |\log\rho|),&1 \leq p < 3,
 \end{cases}
 &&m = 0, 1, 2,
 \label{eq:app-D1-rho-Lp}\\
 \|\partial_{\xi_{k}}\mathcal{L}_{\rho}^{m}D_{1, \rho, \xi}\|_{L^{p}(\Omega)}
 &\leq C_{p}\rho^{3/p},
 &&m = 0, 1, \quad p > \frac{3}{2}.
 \label{eq:app-D1-xi-Lp-full}
\end{align}

On \(\partial\Omega\), the exact identity
\[
 S_{\rho, \xi}(x)
 = \alpha_{3}\left(
  |x - \xi|^{-1} - (|x - \xi|^{2} + \rho^{2})^{-1/2}
 \right)
 -\rho D_{\varepsilon}\left(\frac{x - \xi}{\rho}\right)
\]
shows directly that
\begin{equation}\label{eq:app-S-boundary-derivatives}
 \|\partial_{\xi}^{\alpha}\mathcal{L}_{\rho}^{j}S_{\rho, \xi}\|_{L^{\infty}(\partial\Omega)}
 \leq C\rho^{2}(1 + |\log\rho|),
 \qquad j + |\alpha| \leq 2, \quad |\alpha| \leq 1.
\end{equation}
Indeed, the difference of reciprocal distances and its derivatives
are \(O(\rho^{2})\) on \(\partial\Omega\), where \(|x - \xi| \geq d_{0}\).
At \(r = |x - \xi|/\rho\), both \(\rho D_{\varepsilon, m}\) and, for \(m \leq 1\),
\(\nabla D_{\varepsilon, m}\) are \(O(\rho^{2}(1 + |\log\rho|))\).

Apply the Dirichlet estimate
\[
 \|v\|_{L^{\infty}(\Omega)}
 \leq C_{p}\bigl(\|(-\Delta - \varepsilon)v\|_{L^{p}(\Omega)}
              +\|v\|_{L^{\infty}(\partial\Omega)}\bigr),
 \qquad p > \frac{3}{2},
\]
to \(v = \partial_{\xi}^{\alpha}\mathcal{L}_{\rho}^{j} S_{\rho, \xi}\).
As in the proof of Lemma~\ref{lem:N3-second-projection}, difference
quotients in \eqref{eq:N3-S-equation} give
\((-\Delta - \varepsilon)v = \varepsilon\partial_{\xi}^{\alpha}\mathcal{L}_{\rho}^{j}D_{1, \rho, \xi}\).
In \eqref{eq:app-D1-rho-Lp}--\eqref{eq:app-S-boundary-derivatives}
take \(3 < p < 3/(1 - \vartheta)\) if \(|\alpha| = 0\)
and \(3/2 < p < 3/(2 - \vartheta)\) if \(|\alpha| = 1\).
The respective powers \(1 + 3/p\) and \(3/p\) both exceed \(2 - \vartheta\), so
\begin{equation}\label{eq:app-S-derivatives-full}
 \|\partial_{\xi}^{\alpha}\mathcal{L}_{\rho}^{j}S_{\rho, \xi}\|_{\infty}
 \leq C_\vartheta\rho^{2 - \vartheta},
 \qquad j + |\alpha| \leq 2,
 \quad |\alpha| \leq 1.
\end{equation}
If \(\Omega_{1} \Subset \Omega\) contains the fixed center set \(\Omega_{0}\),
interior \(W^{2, p}\)-estimates applied to the equations for
\(\mathcal{L}_{\rho}^{j}S_{\rho, \xi}\), with \(j = 0, 1\) and \(p > 3\)
chosen sufficiently close to \(3\), give
\begin{equation}\label{eq:app-S-interior-gradient}
 \|\nabla_{x}\mathcal{L}_{\rho}^{j}S_{\rho, \xi}\|_{L^{\infty}(\Omega_{1})}
 \leq C_\vartheta\rho^{2 - \vartheta},
 \qquad j = 0, 1.
\end{equation}
With \(\rho\) and \(z\) fixed we therefore have, for \(j = 0, 1\),
\[
 \nabla_{\xi}\bigl[(\mathcal{L}_{\rho}^{j}S_{\rho, \xi})(\xi + \rho z)\bigr]
 = \bigl[(\nabla_{x} + \nabla_{\xi})\mathcal{L}_{\rho}^{j} S_{\rho, \xi}\bigr](\xi + \rho z)
 = O(\rho^{2 - \vartheta})
\]
whenever \(\xi + \rho z \in \Omega_{1}\).
On compact sets separated from \(\xi\), the source and boundary data
are \(O(\rho^{2}(1 + |\log\rho|))\), even after a parameter derivative.
Local estimates up to the boundary and \eqref{eq:app-S-derivatives-full}
give the \(C^{1}\) bounds in \eqref{eq:N3-P-tail-detailed}--\eqref{eq:N3-Zj-tail-detailed}.

\subsection{The three energy remainders}

In Proposition~\ref{prop:N3-scalar-energy}, let
\(W = W_{\rho, \xi}\), \(\pi = P_{\varepsilon} W - W\) and \(x = \xi + \rho z\).
Lemmas~\ref{lem:N3-second-projection}
and~\ref{lem:N3-H-diagonal} give
\begin{equation}\label{eq:app-pi-core-bound}
 |\pi(\xi + \rho z)| \leq C\rho^{1/2}
 \bigl(|g_{\varepsilon}(\xi)| + \rho(1 + |z|)\bigr)
\end{equation}
for \(|z| \leq r_{0}/\rho\). Indeed, \(D_{\varepsilon}\) is bounded,
\(\rho^{2}|z|^{2} \leq r_{0}\rho|z|\) and \(S_{\rho, \xi} = O(\rho^{2 - \vartheta})\).
On \(\Omega \setminus B(\xi,r_{0})\), both \(P_{\varepsilon}W\) and
\(W\) are \(O(\rho^{1/2})\) by \eqref{eq:N3-P-tail-detailed} and
\eqref{eq:N3-bubble-definition}. Hence
\begin{equation}\label{eq:app-pi-global-bound}
 |\pi(x)| \leq C\rho^{1/2}, \qquad x \in \Omega.
\end{equation}
The same two bounds hold for \(\mathcal{L}_{\rho}^{j}\pi\), \(j = 1, 2\),
with \(x\) fixed in taking the derivatives. For a center derivative at
fixed \(x\), the boundedness of \(\nabla_{\xi} H_{\varepsilon}\) and
\(\nabla D_{\varepsilon, j}\) off the diagonal, together with
\eqref{eq:app-S-derivatives-full}, gives
\[
 \|\partial_{\xi_{k}}\mathcal{L}_{\rho}^{j}\pi\|_{\infty}
 \leq C\rho^{1/2}, \qquad j = 0, 1.
\]
The remainders \(\mathcal{R}_{1}, \mathcal{R}_{2}, \mathcal{R}_{3}\)
arise, respectively, from powers of \(\pi\) of degree at least
three, the integral of \(W^{5}\pi\) and the integral of \(W^{4}\pi^{2}\).
For \(\mathcal{R}_{1}\) the binomial formula gives
\begin{equation}\label{eq:app-sixth-Taylor}
 \left|(W + \pi)^{6} - W^{6} - 6W^{5}\pi - 15W^{4}\pi^{2}\right|
 \leq C(W^{3}|\pi|^{3} + |\pi|^{6}).
\end{equation}
The integral of \(W^{3}|\pi|^{3}\) in the ball is bounded by
\[
 C\rho^{3}\int_{|z| \leq r_{0}/\rho}(1 + |z|)^{-3}\,dz
 \leq C\rho^{3}(1 + |\log\rho|),
\]
and \(\int_{\Omega}|\pi|^{6} = O(\rho^{3})\) by \eqref{eq:app-pi-global-bound}.
Outside the ball \(W^{3}|\pi|^{3} = O(\rho^{3})\) in \(\Omega\), while
\eqref{eq:app-specific-tails} gives
\[
  \int_{\mathbb{R}^{3} \setminus \Omega}W^{6} = O(\rho^{3}).
\]

For \(\mathcal{R}_{2}\), insert \eqref{eq:N3-H-local-Taylor} in
\(-\gamma_{3}\rho\int_{|z| \leq r_{0}/\rho} U^{5}(z)H_{\varepsilon}(\xi + \rho z, \xi)\,dz\).
The term involving \(\nabla g_{\varepsilon}(\xi)\) vanishes by oddness.
Since \(|R_{\varepsilon}(\xi + \rho z, \xi)| \leq C\rho^{2}|z|^{2}\),
the contribution of \(R_{\varepsilon}\) is bounded by
\begin{equation}\label{eq:app-H-quadratic-remainder}
 C\rho^{3}\int_{|z| \leq r_{0}/\rho}|z|^{2}U^{5}\,dz
 \leq C\rho^{3}(1 + |\log\rho|).
\end{equation}
By \eqref{eq:app-tail-dictionary} the tails of \(U^{5}\) and
\((1 + |z|)U^{5}\) beyond \(r_{0}/\rho\) contribute \(O(\rho^{3})\)
after multiplication by \(\rho\) and \(\rho^{2}\), respectively.
This also controls the tail with \(D_{\varepsilon}\), which is bounded.
The contribution of \(S_{\rho, \xi}\) is at most
\(C\rho\|S_{\rho, \xi}\|_{\infty}\int_{\mathbb{R}^{3}}U^{5} = O(\rho^{3 - \vartheta})\).

For \(\mathcal{R}_{3}\), define
\(\pi_{1} = \pi + \gamma_{3}\rho^{1/2}g_{\varepsilon}(\xi)\). Subtracting the
constant term of \(H_{\varepsilon}\) in the ball gives
\[
 |\pi_{1}(\xi + \rho z)| \leq C\rho^{3/2}(1 + |z|),
 \qquad |z| \leq r_{0}/\rho.
\]
Then
\begin{align*}
 \int_{\Omega} W^{4}\pi^{2}
 = {}&\gamma_{3}^{2}\rho^{2}g_{\varepsilon}(\xi)^{2}\int_{\mathbb{R}^{3}}U^{4}
 -2\gamma_{3}\rho^{1/2}g_{\varepsilon}(\xi)\int_{\Omega} W^{4}\pi_{1}\\
 &+\int_{\Omega} W^{4}\pi_{1}^{2} + \mathcal{T}_{\rho, \xi}, \\
 \mathcal{T}_{\rho, \xi}
 := {}&-\gamma_{3}^{2}\rho^{2}g_{\varepsilon}(\xi)^{2}
       \int_{\mathbb{R}^{3} \setminus \Omega_{\rho}}U^{4}.
\end{align*}
In the original variables the tail is
\(-\gamma_{3}^{2}\rho g_{\varepsilon}(\xi)^{2}\int_{\mathbb{R}^{3} \setminus \Omega}W^{4}\),
which is \(O_*(\rho^{3})\) since \(W^{4}\) and its indicated derivatives
are bounded there by \(C\rho^{2}|x - \xi|^{-4}\).
The two integrals involving \(\pi_{1}\) also contribute \(O_*(\rho^{3})\)
outside the ball. Inside, their absolute contributions sum to at most
\[
 \begin{aligned}
 &C\rho^{3}\int_{|z| \leq r_{0}/\rho}(1 + |z|)U^{4}\,dz
 +C\rho^{4}\int_{|z| \leq r_{0}/\rho}(1 + |z|)^{2}U^{4}\,dz\\
 &\qquad \leq C\rho^{3}(1 + |\log\rho|),
 \end{aligned}
\]
by \eqref{eq:app-moment-dictionary}.

We next estimate \(T\mathcal{R}_{m}\) for
\[
 T \in \{1, \rho\partial_{\rho},
 (\rho\partial_{\rho})^{2}, \partial_{\xi_{k}},
 \rho\partial_{\rho}\partial_{\xi_{k}}\}.
\]
For mixed derivatives we first differentiate in \(\rho\) at fixed
\(x, \xi\), then set \(x = \xi + \rho z\) and differentiate in \(\xi\)
at fixed \(z, \rho\). By \eqref{eq:N3-bubble-definition},
\(|\mathcal{L}_{\rho}^{j} W| \leq CW\) for \(j \leq 2\).
The subtracted constant in \(\pi_{1}\) scales with the same factor
\(\rho^{1/2}\) as the term involving \(H_{\varepsilon}\) in \(\pi\).
Hence \eqref{eq:app-S-derivatives-full} and the bounds on \(D_{\varepsilon, j}\)
give \(|\mathcal{L}_{\rho}^{j}\pi_{1}| \leq C\rho^{3/2}(1 + |z|)\)
in the ball, still for \(j \leq 2\).

For a center derivative at fixed \(\rho\), the ball
\(|z| \leq r_{0}/\rho\) stays fixed while the rescaled domain
translates with velocity \(-e_{k}/\rho\) in the \(\xi_{k}\) derivative.
Let \(F = F(z, \xi, \rho)\) be integrable on
\(\Omega_{\rho} = \rho^{-1}(\Omega - \xi)\), smooth near its moving boundary,
and continuously differentiable in \(\xi\), with a locally uniform
integrable bound on its center derivatives.  Then
\begin{equation}\label{eq:app-moving-domain-formula}
 \partial_{\xi_{k}}\int_{\Omega_{\rho}}F(z, \xi, \rho)\,dz
 = \int_{\Omega_{\rho}}\partial_{\xi_{k}}F(z, \xi, \rho)\,dz
 -\frac{1}{\rho}\int_{\partial\Omega_{\rho}}F(z, \xi, \rho)n_{k}(z)\,dS_{z}.
\end{equation}
Because \(\xi \in \Omega_{0} \Subset \Omega\), there are constants
\(d_*, D_* > 0\), independent of \(\rho\) and \(\xi\),
such that
\[
 \frac{d_*}{\rho} \leq |z| \leq \frac{D_*}{\rho}
 \qquad\hbox{for }z \in \partial\Omega_{\rho}.
\]
On this boundary \(U = O(\rho)\) and the surface area is
\(O(\rho^{-2})\). After including the prefactors, every integrand
from the three energy terms has size \(O(\rho^{6})\) there, also
after the scale derivatives at fixed \(x\). For instance,
\[
 U^{6} + \rho U^{5} + \rho^{2}|z|U^{5} + \rho^{2}U^{4} = O(\rho^{6})
 \qquad(z \in \partial\Omega_{\rho}).
\]
Thus the boundary term in \eqref{eq:app-moving-domain-formula} is bounded by
\(C\rho^{-1}\rho^{-2}\rho^{6} = C\rho^{3}\).

In the ball, keeping \(z\) fixed while varying \(\xi\) leaves
\(U(z)\) and \(D_{\varepsilon, j}(z)\) unchanged. By
\eqref{eq:N3-H-Taylor-parameter-remainder},
\begin{align}
 &\nabla_{\xi}[H_{\varepsilon}(\xi + \rho z, \xi)]
 = \nabla g_{\varepsilon}(\xi) + O(\rho|z|),
 \label{eq:app-total-H-derivative}\\
 &\nabla_{\xi}[\rho^{-1/2}\pi(\xi + \rho z)]
 = -\gamma_{3}\nabla g_{\varepsilon}(\xi) + O(\rho|z| + \rho^{2 - \vartheta}).
 \label{eq:app-total-pi-derivative}
\end{align}
Indeed, in the second identity the derivative of \(S_{\rho, \xi}\)
is bounded by \eqref{eq:app-S-derivatives-full} and
\eqref{eq:app-S-interior-gradient}. In \(\pi_{1}\) the terms containing
\(\nabla g_{\varepsilon}(\xi)\) cancel. The cancellation persists after one
scale derivative at fixed \(x\), since both terms acquire the factor
\(1/2\). Thus for \(j = 0, 1\) and \(|z| \leq r_{0}/\rho\),
\[
 \begin{aligned}
 \left|\nabla_{\xi}[(\mathcal{L}_{\rho}^{j}\pi)(\xi + \rho z)]\right|
 &\leq C\rho^{1/2}, \\
 \left|\nabla_{\xi}[(\mathcal{L}_{\rho}^{j}\pi_{1})(\xi + \rho z)]\right|
 &\leq C\rho^{3/2}(1 + |z|).
 \end{aligned}
\]

In \(\mathcal{R}_{1}\), differentiate each \(W^{6 - k}\pi^{k}\),
\(3 \leq k \leq 6\). The integral is still bounded by
\(C\int_{B(\xi, r_{0})}(\rho^{3/2}W^{3} + \rho^{3})\).
In \(\mathcal{R}_{2}\), the differentiated first moment is odd in
\(z\) and integrates to zero in the centered ball. This also holds
after a scale derivative since \(\mathcal{L}_{\rho} W\) is radial.
By \eqref{eq:N3-H-Taylor-parameter-remainder} the differentiated
quadratic remainder has the same bound as in
\eqref{eq:app-H-quadratic-remainder}. Finally, in \(\mathcal{R}_{3}\)
the cancellation in \eqref{eq:app-total-pi-derivative} for \(\pi_{1}\)
preserves the two \(U^{4}\) moment estimates. Together these estimates
give
\begin{equation}\label{eq:app-all-energy-derivatives}
 |T\mathcal{R}_{m}| \leq C_\vartheta\rho^{3 - \vartheta},
 \qquad m = 1, 2, 3.
\end{equation}

\section{Weighted Green estimates and the multiplier system}
\label{app:N3-weighted-convolution}

In Lemma~\ref{lem:N3-weighted-inverse} we used two estimates on
\(\Omega_{\delta}\), whose diameter grows like \(\delta^{-1}\).
The factor \(|y - z|^{-1}\) makes the Green integral converge
even on \(\mathbb{R}^{3}\). The integral of the weight
\(\varpi^{2 + \nu}\) alone diverges there. In the multiplier equations
we therefore keep the upper limit of order \(\delta^{-1}\).

\begin{Lem}
\label{lem:app-one-pole-convolution}
Let \(0 < \nu < 1\), \(a, y \in \mathbb{R}^{3}\), and \(\alpha \in \{1, 2\}\).  Then
\begin{equation}\label{eq:app-one-pole-convolution}
 \int_{\mathbb{R}^{3}}
 \frac{dz}{|y - z|^{\alpha}(1 + |z - a|)^{2 + \nu}}
 \leq C_{\nu}(1 + |y - a|)^{-(\alpha - 1 + \nu)}.
\end{equation}
\end{Lem}

\begin{proof}
Put \(R = |y - a|\). For \(R \leq 4\), the singularity at \(y\) is
integrable on \(B(a, 8)\). Outside this ball the integrand is bounded
by \(C|z - a|^{-\alpha - 2 - \nu}\), which is integrable since
\(\alpha + \nu > 1\). Suppose \(R > 4\). On
\(E_{1} = \{|z - a| \leq R/2\}\), we have \(|y - z| \geq R/2\), and hence
\[
 \int_{E_{1}}\frac{dz}{|y - z|^{\alpha}(1 + |z - a|)^{2 + \nu}}
 \leq CR^{-\alpha}\int_{0}^{R}\frac{r^{2}}{(1 + r)^{2 + \nu}}\,dr
 \leq CR^{1 - \alpha - \nu}.
\]
On \(E_{2} = \{|y - z| \leq R/2\}\), one has
\(|z - a| \geq R/2\), so
\[
 \int_{E_{2}}\frac{dz}{|y - z|^{\alpha}(1 + |z - a|)^{2 + \nu}}
 \leq CR^{-2 - \nu}\int_{0}^{R/2}r^{2 - \alpha}\,dr
 \leq CR^{1 - \alpha - \nu}.
\]
On the remaining set with \(|z - a| < 4R\), both distances are at least
\(R/2\) and the volume is \(O(R^{3})\). This part contributes at most
\(CR^{1 - \alpha - \nu}\). Finally, if \(|z - a| \geq 4R\), then
\(|y - z| \geq 3|z - a|/4\). The integral over this region is bounded by
\[
 C\int_{4R}^{\infty}r^{-\alpha - \nu}\,dr
 \leq C_{\nu}R^{1 - \alpha - \nu}
\]
since \(\alpha + \nu > 1\). This proves \eqref{eq:app-one-pole-convolution}.
\end{proof}

\begin{Cor}
\label{cor:app-two-pole-convolution}
For \(0 < \nu < 1\), let
\(\varpi_{i}(y) = (1 + |y - \zeta_{i}|)^{-1}\) and
\(\varpi = \varpi_{1} + \varpi_{2}\).  Then, uniformly in the locations of the two centers,
\begin{align}
 \int_{\mathbb{R}^{3}}\frac{\varpi(z)^{2 + \nu}}{|y - z|}\,dz
 &\leq C\varpi(y)^{\nu},
 \label{eq:app-two-pole-alpha1}\\
 \int_{\mathbb{R}^{3}}\frac{\varpi(z)^{2 + \nu}}{|y - z|^{2}}\,dz
 &\leq C\varpi(y)^{1 + \nu}.
 \label{eq:app-two-pole-alpha2}
\end{align}
\end{Cor}

\begin{proof}
Using \(\varpi^{2 + \nu} \leq C(\varpi_{1}^{2 + \nu} + \varpi_{2}^{2 + \nu})\)
and applying Lemma~\ref{lem:app-one-pole-convolution} at each center gives
\[
 \int_{\mathbb{R}^{3}}\frac{\varpi(z)^{2 + \nu}}{|y - z|^{\alpha}}\,dz
 \leq C_{\nu}\sum_{i = 1}^{2}\varpi_{i}(y)^{\alpha - 1 + \nu}
 \leq 2C_{\nu}\varpi(y)^{\alpha - 1 + \nu},
 \qquad \alpha = 1, 2.
\]
\end{proof}

For the scaled Green function
\[
 G_{\varepsilon, \delta}(y, z) = \delta G_{\varepsilon}(\delta y, \delta z),
 \qquad y, z \in \Omega_{\delta},
\]
the fixed-domain Green estimates in
Lemma~\ref{lem:N3-Green-bounds} imply
\begin{equation}\label{eq:app-scaled-Green-bounds}
 0 < G_{\varepsilon, \delta}(y, z) \leq C|y - z|^{-1},
 \qquad
 |\nabla_{y}G_{\varepsilon, \delta}(y, z)| \leq C|y - z|^{-2}.
\end{equation}
Restricting the integrals in
\eqref{eq:app-two-pole-alpha1}--\eqref{eq:app-two-pole-alpha2} to
\(\Omega_{\delta}\) proves
\eqref{eq:N3-weighted-Green-convolution}.

We next bound the coefficients \(c_{i}^{h}\) of the four kernel
directions in each equation. Recall that
\(\mathcal{Z}_{i}^{k}(y) = \delta^{1/2}Z_{i}^{k}(\delta y)\).
The pointwise estimates in Lemma~\ref{lem:N3-integral-estimates} give
\begin{equation}\label{eq:app-rescaled-Z-bounds}
 |\mathcal{Z}_{i}^{0}(y)| \leq C\varpi_{i}(y),
 \qquad
 |\mathcal{Z}_{i}^{j}(y)| \leq C\varpi_{i}(y)^{2} + C\delta^{2},
 \quad j = 1, 2, 3.
\end{equation}
Since \(\varpi_{i} \geq c\delta\) on \(\Omega_{\delta}\), we have
\(|\mathcal{Z}_{i}^{j}| \leq C\varpi_{i}^{2}\).
The orthogonality condition on \(\phi_{i}\) reads
\[
 \int_{\Omega_{\delta}}\psi_{i}Y_{i}^{k}
 = (\phi_{i}, Z_{i}^{k})_{\varepsilon} = 0.
\]
Testing \eqref{eq:N3-rescaled-linear-PDE} against \(\mathcal{Z}_{i}^{k}\)
therefore gives
\begin{equation}\label{eq:app-multiplier-system}
 \sum_{h = 0}^{3}M_{i, kh}c_{i}^{h}
 = -\int_{\Omega_{\delta}}\widetilde{f}_{i}\mathcal{Z}_{i}^{k}
 +r_{i, k},
 \qquad
 M_{i, kh} = m_{h}\delta_{kh} + o(1).
\end{equation}
Indeed, a change of variables gives
\(M_{i, kh} = \int_{\Omega_{\delta}}Y_{i}^{h}\mathcal{Z}_{i}^{k}
= (Z_{i}^{h}, Z_{i}^{k})_{\varepsilon}\), so the matrix estimate follows
from \eqref{eq:N3-Gram-detailed}. By orthogonality we can write the error as
\[
\begin{aligned}
 r_{i, k} = {}&-\int_{\Omega_{\delta}}
   (5\mu_{i}V_{i}^{4}\mathcal{Z}_{i}^{k} - Y_{i}^{k})\psi_{i}\\
 &-\beta\delta^{3/2}\int_{\Omega_{\delta}}
   (V_{l}\psi_{i} + V_{i}\psi_{l})\mathcal{Z}_{i}^{k}.
\end{aligned}
\]
By \eqref{eq:app-rescaled-Z-bounds} and the equation
\((-\Delta - \varepsilon)Z_{i}^{k} = 5W_{i}^{4}\psi_{i}^{k}\),
\[
 |5\mu_{i}V_{i}^{4}\mathcal{Z}_{i}^{k} - Y_{i}^{k}| \leq C\varpi_{i}^{5}.
\]
On each fixed ball about \(\zeta_{i}\), this difference converges uniformly
to zero after translation, by the projection expansions.  Since
\(\varpi \leq 2\) and
\(\int_{|y - \zeta_{i}| > R}\varpi_{i}^{5}\varpi^{\nu}\,dy \leq CR^{-2}\),
first letting the scales tend to zero and then \(R \rightarrow \infty\) gives
\[
 \int_{\Omega_{\delta}}
 |5\mu_{i}V_{i}^{4}\mathcal{Z}_{i}^{k} - Y_{i}^{k}|\varpi^{\nu}\,dy = o(1).
\]
For the second integral in \(r_{i, k}\), we use
\(|V_{i}| + |\mathcal{Z}_{i}^{k}| \leq C\varpi\) and integrate about each center up to
\(\operatorname{diam}(\Omega_{\delta}) \leq C/\delta\). This gives
\[
 |\beta|\delta^{3/2}\int_{\Omega_{\delta}}\varpi^{2 + \nu}\,dy
 \leq C|\beta|\delta^{3/2}\int_{0}^{C/\delta}\frac{r^{2}}{(1 + r)^{2 + \nu}}\,dr
 \leq C|\beta|\delta^{1/2 + \nu} = o(1).
\]
Using \(|\psi_{i}| + |\psi_{l}| \leq \|\psi\|_*\varpi^{\nu}\) in the two
integrals yields, uniformly on \(\mathcal{P}_{1}\) and on
each fixed \(\mathcal{P}_{2}(B,Q)\),
\begin{equation}\label{eq:app-multiplier-error}
 |r_{i, k}| \leq o(1)\|\psi\|_*.
\end{equation}
Moreover,
\begin{align*}
 \left|\int_{\Omega_{\delta}}\widetilde{f}_{i}\mathcal{Z}_{i}^{k}\right|
 &\leq \|\widetilde{f}\|_{**}
 \int_{\Omega_{\delta}}\varpi^{2 + \nu}|\mathcal{Z}_{i}^{k}|\,dy
 \leq C\|\widetilde{f}\|_{**},
\end{align*}
since \(\varpi^{2 + \nu}|\mathcal{Z}_{i}^{k}| \leq C\varpi^{3 + \nu}\)
and \(\int_{\mathbb{R}^{3}}\varpi^{3 + \nu} \leq C_{\nu}\). The matrices in
\eqref{eq:app-multiplier-system} converge to positive diagonal matrices
and thus have uniformly bounded inverses. Equations
\eqref{eq:app-multiplier-system}--\eqref{eq:app-multiplier-error} prove
\eqref{eq:N3-weighted-multiplier-estimate}.

\section{Kernel norms and normalized correction estimates}
\label{app:N3-kernel-feedback}

In the projections of Sections~\ref{sec:projection-aux}
and~\ref{sec:reduced-equations}, the faster decay of \(Z_{i}^{j}\)
for \(j \geq 1\) compensates for the extra division by \(\rho_{i}\)
in the translation equations.

\subsection{Kernel and product norms}

As in Lemma~\ref{lem:N3-integral-estimates}, let
\(c_{0}\rho \leq \rho_{m} \leq C_{0}\rho\) for \(m = 1, 2\), and put
\(L_{\rho} = 1 + |\log\rho|\). Write \(U_{i} = P_{\varepsilon} W_{\rho_{i}, \xi_{i}}\)
and \(r = |x - \xi_{i}|\). From \eqref{eq:N3-basic-pointwise},
\begin{align}
 |U_{i}(x)| + |Z_{i}^{0}(x)|&\leq C\frac{\rho^{1/2}}{\rho + r},
 \label{eq:app-U-Z0-pointwise}\\
 |Z_{i}^{j}(x)|&\leq C\frac{\rho^{3/2}}{(\rho + r)^{2}} + C\rho^{3/2}.
 \label{eq:app-Zj-pointwise}
\end{align}
Fix \(r_{0} > 0\) so that the balls \(B(\xi_{i}, r_{0})\) are disjoint
and contained in \(\Omega\). For \(|U_{i}|^{3} + |Z_{i}^{0}|^{3}\),
\(|Z_{i}^{j}|^{3/2}\), \(|Z_{i}^{j}|^{6/5}\) and \(|U_{i} Z_{i}^{j}|\),
respectively, splitting the radial integrals at \(r = \rho\) gives
\begin{align}
 \int_{0}^{r_{0}}\frac{\rho^{3/2}r^{2}}{(\rho + r)^{3}}\,dr
 &\leq C\rho^{3/2}L_{\rho},
 \label{eq:app-Z0-L3-radial}\\
 \int_{0}^{r_{0}}\frac{\rho^{9/4}r^{2}}{(\rho + r)^{3}}\,dr
 &\leq C\rho^{9/4}L_{\rho},
 \label{eq:app-Zj-L32-radial}\\
 \int_{0}^{r_{0}}\frac{\rho^{9/5}r^{2}}{(\rho + r)^{12/5}}\,dr
 &\leq C\rho^{9/5},
 \label{eq:app-Zj-L65-radial}\\
 \int_{0}^{r_{0}}\frac{\rho^{2}r^{2}}{(\rho + r)^{3}}\,dr
 &\leq C\rho^{2}L_{\rho}.
 \label{eq:app-WZj-L1-radial}
\end{align}
The logarithm comes from integrating \(r^{-1}\) on \((\rho, r_{0})\).
In the third integral the corresponding power is \(r^{-2/5}\), which
is integrable at zero. Outside the ball,
\(|U_{i}| + |Z_{i}^{0}| \leq C\rho^{1/2}\) and
\(|Z_{i}^{j}| \leq C\rho^{3/2}\). Taking the indicated norms gives
\eqref{eq:N3-L3-estimates},
\eqref{eq:N3-translation-Lp-sharp}, and
\eqref{eq:N3-product-trans-L1}.  For \(1 \leq q < 3\),
\[
 \int_{0}^{r_{0}}\frac{\rho^{q/2}r^{2}}{(\rho + r)^{q}}\,dr
 \leq C_{q}\rho^{q/2},
\]
which gives \eqref{eq:N3-Lq-below3}.

Now let \(l \neq i\) and write \(B_{m} = B(\xi_{m}, r_{0})\) for \(m = i, l\).
Since \(|U_{l}| \leq C\rho^{1/2}\) in \(B_{i}\),
\begin{align*}
 |U_{l}Z_{i}^{0}|&\leq C\frac{\rho}{\rho + |x - \xi_{i}|}
 &&\text{in }B_{i}, \\
 |U_{l}Z_{i}^{j}|&\leq C\frac{\rho^{2}}{(\rho + |x - \xi_{i}|)^{2}}
 &&\text{in }B_{i}.
\end{align*}
Both \((\rho + r)^{-1}\) and \((\rho + r)^{-2}\) are uniformly bounded
in \(L^{6/5}(B_{i})\) since \(12/5 < 3\).
Throughout \(\Omega \setminus B_{i}\), including \(B_{l}\), we have
\(|Z_{i}^{0}| \leq C\rho^{1/2}\) and \(|Z_{i}^{j}| \leq C\rho^{3/2}\).
Multiplying these bounds by \(\|U_{l}\|_{6/5} \leq C\rho^{1/2}\) and
adding the contribution from \(B_{i}\), we obtain
\begin{equation}\label{eq:app-separated-products-full}
 \|U_{l}Z_{i}^{0}\|_{6/5} \leq C\rho,
 \qquad
 \|U_{l}Z_{i}^{j}\|_{6/5} \leq C\rho^{2}.
\end{equation}
When both factors have center \(\xi_{i}\),
\(|U_{i}Z_{i}^{0}| \leq C\rho(\rho + r)^{-2}\) still gives
\(\|U_{i}Z_{i}^{0}\|_{6/5} \leq C\rho\), since \(12/5 < 3\). For \(j \geq 1\),
the bound \(|U_{i}Z_{i}^{j}| \leq C\rho^{2}(\rho + r)^{-3}\) gives
the local \(L^{1}\) bound in \eqref{eq:app-WZj-L1-radial} and, since
\(r \geq r_{0}\) outside \(B_{i}\), the exterior \(L^{6/5}\) bound of
Lemma~\ref{lem:N3-integral-estimates}.

For one bubble, we separate the change in the fourth power
from that in the test function,
\begin{equation}\label{eq:app-kernel-defect-decomposition}
 (P_{\varepsilon} W)^{4}Z^{k} - W^{4}\psi^{k}
 = \bigl[(P_{\varepsilon} W)^{4} - W^{4}\bigr]\psi^{k}
 +(P_{\varepsilon} W)^{4}(Z^{k} - \psi^{k}).
\end{equation}
In the core \(x = \xi + \rho z\), \(|z| \leq r_{0}/\rho\), we have
\[
 \rho^{1/2}\bigl(|P_{\varepsilon} W| + W + |\psi^{k}|\bigr) \leq C(1 + |z|)^{-1}.
\]
We use \eqref{eq:N3-second-projection} on this expanding ball.
There \(|H_{\varepsilon}(\xi + \rho z, \xi) - g_{\varepsilon}(\xi)|
\leq C\rho|z|\), and hence
\[
 \begin{aligned}
 \rho^{1/2}\bigl(|P_{\varepsilon} W - W| + |Z^{0} - \psi^{0}|\bigr)
 &\leq C\bigl(\rho|g_{\varepsilon}(\xi)| + \rho^{2}(1 + |z|)\bigr), \\
 \rho^{1/2}|Z^{j} - \psi^{j}|&\leq C\rho^{2}, \qquad j = 1, 2, 3.
 \end{aligned}
\]
Indeed, applying \(\rho\partial_{\rho}\) at fixed \(x\) to
\(\rho^{3/2}D_{\varepsilon}(z)\) gives
\(\rho^{3/2}(\tfrac{3}{2}D_{\varepsilon}(z) - z\cdot\nabla D_{\varepsilon}(z))\).
The bracket is bounded by \eqref{eq:N3-D-decay}. In the translation
derivative, the combination
\(\gamma_{3}\partial_{\xi_{j}}H_{\varepsilon}(x, \xi) + \partial_{j}D_{\varepsilon}(z)\)
is bounded, with the singular radial terms canceling at the center
as in \eqref{eq:N3-core-Zj-expansion}. By \eqref{eq:N3-Theta-derivatives}
the rescaled errors from \(\Theta_{\rho, \xi, \varepsilon}\) are
\(O(\rho^{3 - \vartheta})\) or smaller.

In the first term of \eqref{eq:app-kernel-defect-decomposition}, factor
the difference of fourth powers. The three profile factors and
\(\psi^{k}\) give the same decay as the four factors of \(P_{\varepsilon} W\)
in the second term. Thus, after multiplication by \(\rho^{5/2}\),
each term is bounded by
\[
 C\bigl(\rho|g_{\varepsilon}(\xi)| + \rho^{2}(1 + |z|)\bigr)(1 + |z|)^{-4}.
\]
Both \((1 + |z|)^{-4}\) and \((1 + |z|)^{-3}\) belong to
\(L^{6/5}(\mathbb{R}^{3})\). The factor \(\rho^{-5/2}\) cancels \((\rho^{3})^{5/6}\)
when we return to the \(L^{6/5}\) norm in \(x\).
Outside the ball each term is \(O(\rho^{5/2})\).
This proves \eqref{eq:N3-kernel-defect-o1}. In the identity
\[
 (Z^{h}, Z^{k})_{\varepsilon} = 5\int_{\Omega} W^{4}\psi^{h}Z^{k}
\]
the rescaled integrand is dominated by \(C(1 + |z|)^{-6}\).
The limit is \(5\int_{\mathbb{R}^{3}}U^{4}\Psi^{h}\Psi^{k}\), which vanishes by
parity for \(h \neq k\). This gives \eqref{eq:N3-Gram-detailed}.

\subsection{The diagonal term in the normalized equations}

Fix \(0 < r \leq r_{0}\) so that the balls \(B(\xi_{i}, 2r)\) are disjoint and
contained in \(\Omega\), and put \(B_{i} = B(\xi_{i}, r)\).
First apply \eqref{eq:N3-diagonal-cancellation} on all of \(\Omega\).
We split the resulting integral of the kernel difference into \(B_{i}\)
and its complement. On \(B_{i}\) the separation of the centers gives
\(\varpi(x/\delta) \leq C\varpi_{i}(x/\delta)\).
Since \(c_*\delta \leq \rho_{i} \leq \delta\),
\eqref{eq:N3-correction-two-norms} yields
\begin{equation}\label{eq:app-core-phi-bound}
 |\phi_{i}(\xi_{i} + \rho_{i} z)|
 \leq C\rho_{i}^{-1/2}e_{\rm W}(1 + |z|)^{-\nu},
 \qquad |z| \leq r/\rho_{i}.
\end{equation}

For the exterior estimate in Lemma~\ref{lem:N3-diagonal-feedback},
write \((\rho, \xi) = (\rho_{i}, \xi_{i})\). On \(\Omega \setminus B_{i}\),
\[
 |P_{\varepsilon} W| + |W| + |Z^{0}| + |\psi^{0}| \leq C\rho^{1/2},
 \qquad
 |Z^{j}| + |\psi^{j}| \leq C\rho^{3/2}.
\]
Consequently
\begin{align}
 \left\|(P_{\varepsilon} W)^{4}Z^{0} - W^{4}\psi^{0}\right\|_{6/5;
       \Omega \setminus B(\xi, r)}
 &\leq C\rho^{5/2},
 \label{eq:app-diagonal-exterior-scale}\\
 \left\|(P_{\varepsilon} W)^{4}Z^{j} - W^{4}\psi^{j}\right\|_{6/5;
       \Omega \setminus B(\xi, r)}
 &\leq C\rho^{7/2}.
 \label{eq:app-diagonal-exterior-position}
\end{align}
By \(\|\phi_{i}\|_{6} \leq Ce_{\rm E}\), division by \(\rho_{i}\) for the
scale mode and by \(\rho_{i}^{2}\) for the translations gives the same
exterior bound \(C\rho_{i}^{3/2}e_{\rm E}\).
On \(B_{i}\), the factor \(\rho_{i}^{3}\) in \(dx = \rho_{i}^{3}\,dz\)
cancels the powers \(\rho_{i}^{-5/2}\) from the kernel difference and
\(\rho_{i}^{-1/2}\) from \eqref{eq:app-core-phi-bound}. The integrand
in \(z\) is therefore bounded in absolute value by
\[
 Ce_{\rm W}\bigl(\rho_{i}|g_{\varepsilon}(\xi_{i})|(1 + |z|)^{-4 - \nu}
                  +\rho_{i}^{2}(1 + |z|)^{-3 - \nu}\bigr).
\]
The slower decay \((1 + |z|)^{-3 - \nu}\) is integrable in dimension
three precisely because \(\nu > 0\). Integrating and normalizing gives
\begin{align}
 \rho_{i}^{-1}|\mathcal{D}_{i, 0}(B_{i})|
 &\leq C\bigl(|g_{\varepsilon}(\xi_{i})| + \rho_{i}\bigr)e_{\rm W},
 \label{eq:app-diagonal-core-scale}\\
 \rho_{i}^{-2}|\mathcal{D}_{i, j}(B_{i})|
 &\leq C\left(\frac{|g_{\varepsilon}(\xi_{i})|}{\rho_{i}} + 1\right)e_{\rm W}.
 \label{eq:app-diagonal-core-position}
\end{align}
The factor \(1/\rho_{i}\) in \eqref{eq:app-diagonal-core-position}
can grow as fast as \(t^{-2}\). To check that the right-hand side
is still \(o(t)\), we use, in both parameter ranges, \(|g_{\varepsilon}(\xi_{i})| \leq Ct\),
\(e_{\rm W} \leq Ct\delta^{1 - \nu}\) and
\(c t^{2} \leq \rho_{i} \leq \delta \leq C\rho_{i} \leq C't\). Hence
\[
 \left(\frac{|g_{\varepsilon}(\xi_{i})|}{\rho_{i}} + 1\right)e_{\rm W}
 \leq C(t^{2}\delta^{-\nu} + t\delta^{1 - \nu})
 \leq C(t^{2 - 2\nu} + t^{2 - \nu}) = o(t).
\]
Here \(2 - 2\nu > 1\) by \eqref{eq:N3-nu-range}.
The bound for the width equation is smaller by a factor \(\rho_{i}\).
Since \(e_{\rm E} = o(t)\), adding the exterior contributions proves
\eqref{eq:N3-diagonal-feedback-small}.

The remaining correction terms are estimated in
Lemmas~\ref{lem:N3-linear-coupling-feedback} and~\ref{lem:N3-nonlinear-feedback}.
Together with the diagonal estimates above, they give the normalized
orders in Table~\ref{tab:N3-feedback-orders}.  Each is \(o(|\sigma|)\)
on \(\mathcal{P}_{1}\) and on each fixed \(\mathcal{P}_{2}(B,Q)\).

\section{Differentiated Green-function interaction}
\label{app:N3-differentiated-overlap}

In Lemma~\ref{lem:N3-triple-overlap} the limiting integrand
contains \(G_{\varepsilon}(x,\xi_{i})^{2}\).
At fixed \(x\), differentiating this square in \(\xi_{i}\) gives a singularity
of order \(|x-\xi_{i}|^{-3}\), which is not locally integrable
in dimension three. We translate the integral near \(\xi_{i}\)
before differentiating. For the width equation we must also
differentiate the normalizing factor. Write
\begin{equation}\label{eq:app-normalized-overlap}
 \widetilde{\mathcal{I}}_{il}
 := \frac{1}{\rho_{i}\rho_{l}^{1/2}}
 \int_{\Omega} U_{i}(x)^{2}U_{l}(x)\,dx
 = \frac{\mathcal{I}_{il}}{\rho_{i}\rho_{l}^{1/2}},
 \qquad U_{m} = P_{\varepsilon} W_{\rho_{m}, \xi_{m}}.
\end{equation}
Fix constants \(0 < c_{0} < C_{0}\), a compact interval
\(I \Subset (0, \lambda_{1}(\Omega))\), and a compact set
\(\Omega_{0} \Subset \Omega\).  We prove uniformly for \(\varepsilon \in I\),
\(\xi_{i}, \xi_{l} \in \Omega_{0}\), and
\[
 c_{0}\rho_{i} \leq \rho_{l} \leq C_{0}\rho_{i},
 \qquad |\xi_{i} - \xi_{l}| \geq d_{0},
\]
that as \(\rho_{i} \rightarrow 0\),
\begin{align}
 \widetilde{\mathcal{I}}_{il}
 &\longrightarrow \gamma_{3}^{3}\mathcal{K}_{\varepsilon}(\xi_{i}, \xi_{l}),
 \label{eq:app-overlap-C0}\\
 \nabla_{\xi_{i}}\widetilde{\mathcal{I}}_{il}
 &\longrightarrow \gamma_{3}^{3}\nabla_{a}
 \mathcal{K}_{\varepsilon}(\xi_{i}, \xi_{l}),
 \label{eq:app-overlap-C1}\\
 \rho_{i}\partial_{\rho_{i}}\widetilde{\mathcal{I}}_{il}&\longrightarrow 0.
 \label{eq:app-overlap-rho}
\end{align}
The last limit accounts for the derivative of the normalization.
Indeed,
\[
 \rho_{i}\partial_{\rho_{i}}\mathcal{I}_{il}
 = \rho_{i}\rho_{l}^{1/2}\bigl(\widetilde{\mathcal{I}}_{il}
       +\rho_{i}\partial_{\rho_{i}}\widetilde{\mathcal{I}}_{il}\bigr).
\]

Choose \(r > 0\), uniformly under these restrictions, so small that the balls
\(B(\xi_{i}, 4r)\) and \(B(\xi_{l}, 4r)\) are disjoint and contained in
\(\Omega\).  Let \(\chi \in C_{c}^{\infty}(B_{2r}(0))\) be radial and equal to
one on \(B_{r}(0)\).  Decompose
\begin{equation}\label{eq:app-overlap-decomposition}
 \widetilde{\mathcal{I}}_{il} = I_{i} + I_{l} + I_{0},
\end{equation}
where \(I_{m}\) contains \(\chi_{m}(x) = \chi(x - \xi_{m})\) for
\(m = i, l\), and \(I_{0}\) contains \(1 - \chi_{i} - \chi_{l}\).

At fixed \(x\), \(\nabla_{\xi_{i}}(1 - \chi_{i} - \chi_{l})
= \nabla\chi(x - \xi_{i})\). Both this derivative and the cutoff
itself are supported at distance at least \(r\) from both centers.
By \eqref{eq:N3-P-tail-detailed}--\eqref{eq:N3-Zj-tail-detailed},
\begin{equation}\label{eq:app-overlap-outer-limit}
 I_{0} \longrightarrow \gamma_{3}^{3}
 \int_{\Omega}(1 - \chi_{i} - \chi_{l})
 G_{\varepsilon}(x, \xi_{i})^{2}G_{\varepsilon}(x, \xi_{l})\,dx
\end{equation}
with one \(\xi_{i}\)-derivative, including the term containing
\(\nabla\chi(x - \xi_{i})\).

For \(I_{i}\) we translate by \(\xi_{i}\) without rescaling.
Put \(x = \xi_{i} + z\) and write, on \(B_{2r}(0)\),
\begin{align*}
 A(z)
 &= \rho_{i}^{-1/2}U_{i}(\xi_{i} + z), \\
 B(z)
 &= \rho_{l}^{-1/2}U_{l}(\xi_{i} + z).
\end{align*}
At fixed \(z\), the chain rule gives
\begin{align*}
 \nabla_{\xi_{i}}A(z)
 &= \rho_{i}^{-1/2}
   \left[(\nabla_{x} + \nabla_{\xi_{i}})U_{i}(x)\right]_{x = \xi_{i} + z}, \\
 \nabla_{\xi_{i}}B(z)
 &= \rho_{l}^{-1/2}\nabla_{x}U_{l}(\xi_{i} + z).
\end{align*}
In these coordinates the cutoff stays fixed and
\begin{equation}\label{eq:app-overlap-i-ball}
 I_{i} = \int_{B_{2r}(0)}\chi(z)A(z)^{2}
 B(z)\,dz.
\end{equation}
We use the bounds
\begin{align}
 |A(z)|&\leq \frac{C}{\rho_{i} + |z|},
 \label{eq:app-Ai-bound}\\
 |\nabla_{\xi_{i}}A(z)|&\leq C,
 \label{eq:app-Ai-total-derivative}\\
 |B(z)| + |\nabla_{\xi_{i}}B(z)|&\leq C.
 \label{eq:app-Bl-smooth}
\end{align}
The first and third follow from \eqref{eq:N3-basic-pointwise}
and \eqref{eq:N3-P-tail-detailed}, since \(|\xi_{i} + z - \xi_{l}| > 2r\).
For \eqref{eq:app-Ai-total-derivative}, the leading term of
\(A\) is
\[
 \rho_{i}^{-1/2}W_{\rho_{i}, \xi_{i}}(\xi_{i} + z)
 = \frac{\alpha_{3}}{(\rho_{i}^{2} + |z|^{2})^{1/2}}
\]
and its \(\xi_{i}\)-derivative vanishes. The same is true of
\(\rho_{i}D_{\varepsilon}(z/\rho_{i})\) and of the radial part in
\eqref{eq:N3-H-decomposition},
\[
 H_{\varepsilon}(\xi_{i} + z, \xi_{i}) =
 \frac{\varepsilon}{8\pi}|z| + K_{\varepsilon}(\xi_{i} + z, \xi_{i}).
\]
Thus only \(K_{\varepsilon}\) and the projection remainder contribute
to \(\nabla_{\xi_{i}}A\). Lemma~\ref{lem:N3-H-diagonal}
bounds the derivative of \(K_{\varepsilon}\), while
\eqref{eq:app-S-derivatives-full} and \eqref{eq:app-S-interior-gradient}
bound the two derivatives of \(S_{\rho_{i}, \xi_{i}}\). This proves
\eqref{eq:app-Ai-total-derivative}.

In particular the two terms obtained by differentiating the product
in \eqref{eq:app-overlap-i-ball} satisfy
\begin{align*}
 2|A|\,|\nabla_{\xi_{i}}A|\,|B|
 &\leq C|z|^{-1}, \\
 |A|^{2}|\nabla_{\xi_{i}}B|
 &\leq C|z|^{-2}.
\end{align*}
The second bound also holds for the undifferentiated product.
Both bounds are integrable at \(z = 0\).

For fixed \(z \neq 0\),
\begin{align*}
 A(z)&\longrightarrow
 \gamma_{3}G_{\varepsilon}(\xi_{i} + z, \xi_{i}), \\
 B(z)&\longrightarrow
 \gamma_{3}G_{\varepsilon}(\xi_{i} + z, \xi_{l}).
\end{align*}
By \eqref{eq:N3-P-tail-detailed}--\eqref{eq:N3-Zj-tail-detailed},
convergence is uniform on \(a \leq |z| \leq 2r\) for each
\(0 < a < r\), also for the
derivatives \(\rho_{i}^{-1/2}(\nabla_{x} + \nabla_{\xi_{i}})U_{i}\)
and \(\rho_{l}^{-1/2}\nabla_{x} U_{l}\) at \(x = \xi_{i} + z\).
The integral of the majorant over \(|z| < a\) is \(O(a)\). Letting
\(a\downarrow0\) after taking the limits on the annulus gives uniform
convergence of \(I_{i}\) and \(\nabla_{\xi_{i}} I_{i}\) to
\[
 \gamma_{3}^{3}\int_{B_{2r}(0)}\chi(z)
 G_{\varepsilon}(\xi_{i} + z, \xi_{i})^{2}G_{\varepsilon}(\xi_{i} + z, \xi_{l})\,dz
\]
and its derivative, respectively.

In \(I_{l}\), put \(x = \xi_{l} + z\). Differentiation in \(\xi_{i}\) acts only
on the smooth factor \(U_{i}^{2}\). The bound \(C|z|^{-1}\) thus applies
to both the normalized integrand and its derivative, giving an
integral \(O(a^{2})\) over \(|z| < a\). The same argument on the
annulus proves uniform convergence here. Adding the three limits
gives \eqref{eq:app-overlap-C0}--\eqref{eq:app-overlap-C1}.

Finally, keep \(\rho_{l}\) and both centers fixed.
The derivative \(\rho_{i}\partial_{\rho_{i}}\) then acts only on
\(\rho_{i}^{-1/2}U_{i}\) in the normalized product. On the support of \(\chi_{i}\),
\begin{equation}\label{eq:app-rho-normalized-profile}
 \rho_{i}\partial_{\rho_{i}}A(z)
 = \rho_{i}^{-1/2}Z_{i}^{0}(\xi_{i} + z) - \frac{1}{2}A(z).
\end{equation}
For fixed \(z \neq 0\), the right-hand side tends to zero by
\eqref{eq:N3-P-tail-detailed}--\eqref{eq:N3-Z0-tail-detailed}.
To obtain a bound near the pole, observe that the contribution
of the bubble in \eqref{eq:N3-second-projection} satisfies
\[
 \left|\rho_{i}\partial_{\rho_{i}}
 \frac{\alpha_{3}}{(\rho_{i}^{2} + |z|^{2})^{1/2}}\right|
 = \frac{\alpha_{3}\rho_{i}^{2}}{(\rho_{i}^{2} + |z|^{2})^{3/2}}
 \leq C\frac{\rho_{i}}{(\rho_{i} + |z|)^{2}}.
\]
The normalized \(H_{\varepsilon}\) term is independent of \(\rho_{i}\).
The other derivatives are bounded by \eqref{eq:N3-D-decay} and
\eqref{eq:N3-S-parameter-derivatives}. Hence
\begin{equation}\label{eq:app-rho-profile-domination}
 \left|\rho_{i}\partial_{\rho_{i}}A(z)\right|
 \leq C\frac{\rho_{i}}{(\rho_{i} + |z|)^{2}} + C.
\end{equation}
Since \(\rho_{i}/(\rho_{i} + |z|) \leq 1\), multiplication by
\(2|AB|\) gives the integrable bound
\(C(|z|^{-2} + |z|^{-1})\). The annulus argument therefore gives
\(\rho_{i}\partial_{\rho_{i}}I_{i} \rightarrow 0\) uniformly. In
\(I_{0}\) and \(I_{l}\), the derivative
\(\rho_{i}\partial_{\rho_{i}}(\rho_{i}^{-1/2}U_{i})\) tends uniformly
to zero and \(\rho_{l}^{-1/2}U_{l} \leq C|x - \xi_{l}|^{-1}\).
Integrating yields \eqref{eq:app-overlap-rho}.

\section*{Acknowledgments}
The author thanks Angela Pistoia for her comments on an earlier version of
this paper. This research was supported by the National Natural Science
Foundation of China (Grant No. 12271539).

\section*{AI Declaration}
The authors used AI tools for exploratory discussions, literature searches and
language editing. The authors take full responsibility for the mathematical
validation, the final proof choices, and the final text.

\end{document}